\pdfoutput=1
\documentclass[11pt,letterpaper]{article}
\pdfinterwordspaceon   
\usepackage{folio}
\usepackage{bm}
\usepackage{tikz}
\usetikzlibrary{arrows.meta,calc}

\newcommand{\R}{\mathbb{R}}

\newcommand{\Q}{\mathbb{Q}}
\newcommand{\E}{\mathbb{E}}                       
\renewcommand{\P}{\mathbb{P}}                     

\newcommand{\eps}{\varepsilon}

\newcommand{\defeq}{\coloneqq}                    

\DeclareMathOperator{\diag}{diag}
\DeclareMathOperator{\tr}{tr}

\DeclareMathOperator{\Var}{Var}

\DeclarePairedDelimiter{\abs}{\lvert}{\rvert}
\DeclarePairedDelimiter{\norm}{\lVert}{\rVert}
\DeclarePairedDelimiter{\set}{\{}{\}}
\DeclarePairedDelimiter{\ceil}{\lceil}{\rceil}
\DeclarePairedDelimiter{\floor}{\lfloor}{\rfloor}
\DeclarePairedDelimiterX{\inner}[2]{\langle}{\rangle}{#1,#2}   

\newcommand{\opnorm}[1]{\norm{#1}_{\mathrm{op}}}  
\newcommand{\fnorm}[1]{\norm{#1}_{F}}             

\newcommand{\T}{^{\top}}                          
\newcommand{\inv}{^{-1}}                          

\newcommand{\K}{\mathcal{K}}                      
\newcommand{\Khat}{\widehat{\mathcal{K}}}         
\newcommand{\Cum}{\mathcal{C}}                    
\newcommand{\Sym}{\mathcal{S}}                    
\newcommand{\G}{\mathsf{G}}                       
\newcommand{\mfour}{m_4}                          
\newcommand{\mhat}{\widehat{m}}                   
\newcommand{\Bhat}{\widehat{B}}                   
\newcommand{\Sig}{\Sigma}
\newcommand{\Sphere}{\mathbb{S}^{n-1}}            
\newcommand{\Pcl}{\mathcal{P}_n(\mu)}             
\newcommand{\Qcl}{\mathcal{Q}_n(\mu)}             
\newcommand{\KL}{\mathrm{KL}}
\newcommand{\He}{\mathrm{He}}
\newcommand{\ot}{\otimes}

\DeclareMathOperator{\dist}{dist}                 
\newcommand{\Ctr}{\Xi}                            
\newcommand{\Hr}{\mathcal{H}_r}                   
\newcommand{\Nr}{\mathcal{N}_r}                   
\newcommand{\Orth}{\mathrm{O}}                    
\newcommand{\ind}{\mathbf{1}}                     
\newcommand{\Adg}{A_{\mathrm{dg}}}                
\newcommand{\Aoff}{A_{\mathrm{off}}}              

\usepackage[capitalise,noabbrev,sort&compress]{cleveref}
\crefname{theorem}{Theorem}{Theorems}          \Crefname{theorem}{Theorem}{Theorems}
\crefname{proposition}{Proposition}{Propositions}
\Crefname{proposition}{Proposition}{Propositions}
\crefname{lemma}{Lemma}{Lemmas}                \Crefname{lemma}{Lemma}{Lemmas}
\crefname{corollary}{Corollary}{Corollaries}   \Crefname{corollary}{Corollary}{Corollaries}
\crefname{conjecture}{Conjecture}{Conjectures} \Crefname{conjecture}{Conjecture}{Conjectures}
\crefname{fact}{Fact}{Facts}                   \Crefname{fact}{Fact}{Facts}
\crefname{definition}{Definition}{Definitions} \Crefname{definition}{Definition}{Definitions}
\crefname{assumption}{Assumption}{Assumptions} \Crefname{assumption}{Assumption}{Assumptions}
\crefname{example}{Example}{Examples}          \Crefname{example}{Example}{Examples}
\crefname{problem}{Problem}{Problems}          \Crefname{problem}{Problem}{Problems}
\crefname{remark}{Remark}{Remarks}             \Crefname{remark}{Remark}{Remarks}
\crefname{claim}{Claim}{Claims}                \Crefname{claim}{Claim}{Claims}
\crefname{algorithm}{Algorithm}{Algorithms}    \Crefname{algorithm}{Algorithm}{Algorithms}

\renewcommand{\foliotitlesize}{\fontsize{23}{28}\selectfont}   
\title{Uniform Estimation of Portfolio Fourth\\ Moments in a Basis of Sign Symmetry}
\shorttitle{Portfolio Fourth Moments in a Basis of Sign Symmetry}
\addauthor{Xiaoyu Li}{University of New South Wales}{xiaoyu.li2@unsw.edu.au}
\addauthor{Zhizhou Sha}{University of Texas at Austin}{zhizhousha@utexas.edu}
\addauthor{Shuozhe Li}{University of Texas at Austin}{shuozhe.li@utexas.edu}
\date{November 2026}

\begin{document}
\hypersetup{pdftitle={Uniform Estimation of Portfolio Fourth Moments in a Basis of Sign Symmetry},
            pdfauthor={Xiaoyu Li, Zhizhou Sha, Shuozhe Li}}
\maketitle

\begin{abstract}
We study uniform estimation of the portfolio fourth moment $\mfour(w) = \E\inner{w}{x}^4$ over weights $w\in\R^n$ of
$n$ assets from $T$ i.i.d.\ observations. Without structure, the minimax rate $\sqrt{n/T}$ is attained only by
exponential-time estimators, the sample cokurtosis tensor needs $T\asymp n^2$ (sub-Gaussian case), and no
polynomial-time procedure is known to succeed at $T\asymp n$. Motivated by even-core estimators, we analyze laws
sign-symmetric in an orthogonal basis. In a known basis, normalizing $\mfour(w)$ by the squared variance gives a
quadratic form on the probability simplex, reducing uniform tensor control to entrywise matrix control: an $O(n^2T)$
median-of-means estimator attains uniform relative error $\sqrt{\mu\log n/T}$ under eighth moments bounded by $\mu$,
matched by minimax lower bounds in $(n,T)$ for fixed $\mu$ and jointly in $(n,\mu,T)$ for $T\ge\mu\log n$. For an
eigenbasis of an independent covariance estimate $\widehat\Sigma$ in a factor model with $r$ sign-symmetric factors and
a rotation-invariant bulk, only the $r$ factor directions matter, adding error
$\sqrt{\mu_*r}\,\opnorm{\widehat\Sigma - \Sig}/g$ on the scale $\opnorm{\Sig}^2\norm{w}^4$ ($g$ the eigengap). A
one-factor Gaussian lower bound of order $\sqrt{n\sigma^2/(\theta T)}$ ($T\gtrsim n\sigma^2\theta/g^2$) links the rate
to effective rank. We also derive the exact expectation of the HOSVD Gram matrix. Simulations confirm the contrast
between relative and absolute scales and the bias floor without bulk rotation invariance, while studies on $49$ daily
industry portfolios show how non-stationarity and extreme-day concentration keep Gaussian and elliptical baselines
competitive at moderate $T$.

\end{abstract}

\foliodeepcontents   
\foliocontents
\clearpage

\section{Introduction}
\label{sec:intro}

Let $x\in\R^n$ denote the vector of single-period returns of $n$ assets, observed independently over $T$ periods.
Evaluating tail risk, kurtosis, or higher-moment portfolio criteria requires the fourth moment of a portfolio return,
\[
  \mfour(w) = \E\inner{w}{x}^4 = \inner{\K}{w^{\ot 4}}, \qquad \K = \E[x^{\ot 4}],
\]
where $\K$ is the fourth-moment (cokurtosis) tensor. Because portfolio weights $w$ are selected from the data across a
wide universe of candidates, pointwise accuracy at a single fixed $w$ is insufficient: estimation error must be controlled
\emph{uniformly} over all portfolios, and measured relative to the natural variance scale $\Var(\inner{w}{x})^2$
(\cref{def:loss}). In financial applications the sample size $T$ is typically comparable to the dimension $n$---for
instance, rolling windows of $100$ or $500$ trading days across $n = 50$ assets \citep{ruelloux2026nonlinear}. This
regime sits directly inside a sharp statistical--computational barrier.

\paragraph{The unstructured barrier.}
Measuring uniform estimation error of a symmetric approximation to $\K$ is equivalent to measuring error in the tensor
spectral norm, recently analyzed in detail by \citet{tang2026cumulant}. Over a sub-Gaussian class, the minimax rate for
estimating the fourth-moment tensor is $\sqrt{n/T}\wedge 1$ \citep[Theorem~9; Theorem~1 for the fourth
cumulant]{tang2026cumulant}. This rate is statistically attainable by fitting directional fourth moments across an
exponentially large net on the sphere \citep[Theorems~6 and~13]{tang2026cumulant}, whereas the plug-in sample tensor
$\Khat = \frac1T\sum_{t=1}^T x_t^{\ot 4}$ suffers error of order $\max\set{n^2/T,\sqrt{n/T}}$
\citep[Theorem~11; Theorems~3--5 for the sample cumulant]{tang2026cumulant}. The $T\asymp n^{p/2}$ sample-size
threshold for $p$-th marginal moments is classical \citep{guedon2007lp,adamczak2010quantitative,vershynin2011marginals},
and analogous minimax rates appear in independent component analysis \citep{auddy2025ica}. Computational lower bounds
point to the same quadratic threshold: low-degree polynomial tests cannot distinguish a planted fourth-cumulant
direction from Gaussian noise when $T\ll n^2$ \citep[Theorem~5]{szekely2024higher},
\citep[Lemma~1 and Theorem~7]{tang2026cumulant}, while a simple $U$-statistic succeeds once $T\gg n^2$
\citep[Theorem~8]{tang2026cumulant}. \citet[Conjecture~2]{tang2026cumulant} further conjecture that over their
sub-Gaussian class, no polynomial-time algorithm can consistently estimate the fourth-cumulant tensor in spectral norm
when $T = o(n^2)$; the corresponding question for the fourth-moment form remains open.

\paragraph{Even-core regularization in practice.}
To make cokurtosis estimation tractable when $T$ is comparable to $n$, \citet{ruelloux2026nonlinear} work in an
orthogonal basis $U$ and retain, in rotated coordinates $y = U\T x$, only the $n\times n$ \emph{even core}
$B_{ab} = \E[y_a^2y_b^2]$, approximating the quartic form by
$\mfour(w) \approx 3\sum_{a\ne b} B_{ab}v_a^2v_b^2 + \sum_a B_{aa}v_a^4$ with $v = U\T w$ (their Eqs.~(16)--(17)).
Their basis is the symmetric HOSVD basis of the sample cokurtosis tensor of standardized returns---equivalently, the
eigenbasis of its mode-$1$ Gram matrix. To curb overfitting, their cross-validated estimator splits the in-sample window
ten times at random into $65\%$ and $35\%$ parts, extracts the basis from the larger part and the even core from the
smaller, averages the ten cores, and attaches the resulting core to the HOSVD basis of the full window (their Sec.~4.1).
Evaluated by squared Frobenius error relative to the realized out-of-sample tensor (where the zero forecast scores $1$)
at $n = 50$ and $T = 100$ (their Table~1), the sample tensor scores $3.048$, the uncalibrated even-core estimator (basis
and core from the same window) scores $2.961$, the cross-validated estimator improves substantially to $1.685$, and a
further time-averaged shrinkage estimator reaches $0.783$. This empirical progression raises a clear theoretical
question: \emph{why does restricting to an even core in an orthogonal basis circumvent the $n^2$ barrier, how does
estimating the basis affect the rate, and where do the underlying structural assumptions cease to hold?}

\paragraph{Two geometric mechanisms.}
Our analysis isolates two structural principles that govern even-core estimation.

The first is a \emph{simplex reduction}. When $y = U\T x$ is \emph{sign-symmetric} (\cref{def:signsym})---invariant in
law under arbitrary coordinate sign flips---every monomial containing an odd power of any coordinate vanishes in
expectation, and the even-core representation is exact. Setting $\lambda_a = \E y_a^2$, $s(v) = \sum_a \lambda_a v_a^2$,
and $p_a = \lambda_a v_a^2 / s(v)$, the vector $p$ lies in the probability simplex and the normalized quartic form
$\mfour(w)/s(v)^2$ becomes a quadratic form in $p$. Uniform relative error over the entire unit sphere is therefore
controlled, up to a factor of three, by the \emph{entrywise} maximum error of an $n\times n$ matrix rather than by an
operator or tensor norm. A union bound over $n^2$ entries costs only $\log n$, and the extremal portfolios are the
simplex vertices (single basis assets). An $n^4$-entry tensor estimation problem thus collapses to $n^2$ scalar
kurtosis-type averages computable in $O(n^2T)$ time.

The second mechanism governs a \emph{learned basis} and exploits symmetry in factor models. Suppose $x$ follows a factor
model with $r$ sign-symmetric factors and an $(n-r)$-dimensional bulk whose distribution is rotation-invariant. Because
the normalizer of this symmetry group contains all orthogonal transformations of the bulk, the law of $x$ is
sign-symmetric in \emph{every} orthonormal basis that recovers the $r$ factor directions (up to signs and permutations),
regardless of how the remaining $n-r$ bulk vectors are oriented. Consequently, an eigenbasis of a covariance estimate
need not resolve the degenerate bulk at all: its odd-part bias is governed linearly by the alignment error of the $r$
factor eigenvectors alone.

\paragraph{Main contributions.}
We establish a complete statistical picture across known, unknown, and learned bases:
\begin{itemize}
  \item \emph{Minimax polynomial-time estimation in a known basis.} For sign-symmetric distributions with standardized
  eighth moments bounded by $\mu$, an entrywise median-of-means even-core estimator running in $O(n^2T)$ operations
  achieves uniform relative error at most $36\sqrt{\mu\log(n/\delta)/T}$ with probability at least $1-\delta$ whenever
  $T\ge\ceil{8\log(n^2/\delta)}$ (\cref{thm:known}). Matching lower bounds over $\Pcl$ ($\mu\ge 525$, $n\ge 16$) show
  that no estimator improves upon $\frac{\sqrt6}{2}\sqrt{\log n/T}$ for $T\ge\frac32\log n$ (\cref{thm:lower}), and that
  once $T\ge\mu\log n$ no deterministic estimator improves upon $\frac1{13}\sqrt{\mu\log n/T}$ (\cref{thm:lower-mu}).
  Thus $\sqrt{\log n/T}$ is minimax optimal for fixed $\mu$, and $\sqrt{\mu\log n/T}$ is jointly optimal in $(n,\mu,T)$
  for $T\ge\mu\log n$ up to a factor bounded in terms of $\delta$.

  \item \emph{Oracle and PCA-learned basis guarantees.} In any working basis $V$ independent of the core sample, the
  uniform error decomposes into the known-basis estimation rate plus an explicit odd-part bias $\beta_V(w)$
  (\cref{thm:oracle}), which grows at most linearly with the basis misalignment: $\beta_V(w) \le 8M_4\dist(V,U)\norm{w}^4$
  (\cref{prop:misalign}). In a factor model with $r$ sign-symmetric factors and a rotation-invariant bulk, the bias
  depends only on the quotient distance $\dist_r(V,U)$ modulo bulk rotations (\cref{prop:bulk}). Taking $V$ to be an
  eigenbasis of an independent covariance estimate $\widehat\Sigma$ (chosen as a measurable function of $\widehat\Sigma$),
  we obtain conditionally on $\widehat\Sigma$, with probability at least $1-\delta$ simultaneously for all $w\in\R^n$,
  \[
    \abs{m^{\Bhat}(V\T w) - \mfour(w)} \le \Bigl[6\sqrt{\mu_*/\floor{T/k}} + 48\sqrt2\sqrt{\mu_*r}\,
    \frac{\opnorm{\widehat\Sigma - \Sig}}{g}\Bigr]\opnorm{\Sig}^2\norm{w}^4,
  \]
  where $g$ is the factor eigengap and $\mu_*$ is the directional standardized eighth-moment bound (\cref{thm:pca}).

  \item \emph{Spiked-PCA lower bound for the quartic form.} In the one-factor Gaussian model
  $\Sig_u = \sigma^2 I_n + guu\T$ with $g = \theta - \sigma^2 > 0$, once $T\ge (n-1)\sigma^2\theta/(92g^2)$, no
  estimator achieves uniform error below $\frac1{21}\sqrt{(n-1)\sigma^2/(\theta T)}$ relative to $\theta^2$ with
  probability exceeding $1/2$ uniformly over $u$ (\cref{thm:factor-lower}). Adapting the spiked-PCA Fano construction of
  \citet{vu2013minimax} and \citet{cai2015optimal} to the quartic functional, this bound ties the learned-basis rate
  directly to the effective rank $r_e = 1 + (n-1)\sigma^2/\theta$.

  \item \emph{Anatomy of the HOSVD Gram matrix.} We derive the exact finite-sample expectation and population
  decomposition of the mode-$1$ Gram matrix $\G(\Khat)$ behind the tensor basis of \citet{ruelloux2026nonlinear}
  (\cref{prop:gram}), showing that $\E[\G(\Khat)]$ is diagonalized by $U$ under sign symmetry and identifying the
  $O(1/T)$ norm-weighted diagonal term $\frac1T\E[\norm{x}^6 xx\T]$ removed by the $U$-statistic $\widetilde{\G}$.

  \item \emph{Unified comparison.} \Cref{thm:map} and \cref{tab:rates} bring together the known-basis, unknown-basis,
  sample-tensor, and learned-basis rates under a single set of definitions. To make the comparison fully self-contained
  with explicit constants, \cref{app:nobasis} provides companion proofs in our classes of the unstructured benchmarks due
  to \citet{vershynin2011marginals}, \citet{szekely2024higher}, \citet{auddy2025ica}, and \citet{tang2026cumulant}.
\end{itemize}

\begin{table}[t]
\centering
\footnotesize
\renewcommand{\arraystretch}{1.2}
\begin{tabular}{@{}>{\raggedright\arraybackslash}p{0.18\linewidth}>{\raggedright\arraybackslash}p{0.23\linewidth}>{\raggedright\arraybackslash}p{0.15\linewidth}>{\raggedright\arraybackslash}p{0.115\linewidth}>{\raggedright\arraybackslash}p{0.21\linewidth}@{}}
\toprule
Setting & Uniform error & $T$ for small error & Time & Source \\
\midrule
Sample cokurtosis, unstructured (sub-Gaussian) & $n^2/T + \sqrt{n/T}$ & $T\gtrsim n^2$ & polynomial &
  \citet[Thm.~11]{tang2026cumulant}; lower bound: \cref{prop:sample}, \citet[Sec.~1.3]{vershynin2011marginals} \\
Unstructured, statistically optimal & $\sqrt{n/T}\wedge1$ (minimax) & $T\gtrsim n$ & exponential (net) &
  \citet[Thms.~9,~13]{tang2026cumulant}; \citet{auddy2025ica} (ICA); \cref{prop:unknown-lower,prop:unknown-upper} \\
Hidden kurtosis direction, low-degree tests & detection only & $T\gtrsim n^2$ (degree $\le D$, up to factors in $D$) & degree-$4$ test, $O(nT)$ &
  \citet[Thm.~5]{szekely2024higher}; \citet[Lemma~1, Thm.~7]{tang2026cumulant}; \cref{prop:lowdegree} \\
Even core, known basis ($\Pcl$) & $\sqrt{\mu\log n/T}$; lower bound $\sqrt{\log n/T}$, and
  $\sqrt{\mu\log n/T}$ for $T\ge\mu\log n$ & $T\gtrsim\mu\log n$ & $O(n^2T)$ & \cref{thm:known,thm:lower,thm:lower-mu} \\
Even core, factor basis learned by PCA on an independent sample &
  $\sqrt{\mu_*\log(n/\delta)/T} + \sqrt{\mu_*r}\,\opnorm{\widehat\Sigma - \Sig}/g$, on the scale
  $\opnorm{\Sig}^2\norm{w}^4$ & $T\gtrsim\mu_*\log(n/\delta)$ and $\opnorm{\widehat\Sigma -
  \Sig}\ll g/\sqrt{\mu_*r}$ & $O(n^2T)$ plus one PCA & \cref{thm:pca}; for $r = 1$, lower bound
  $\sqrt{(n-1)\sigma^2/(\theta T)}$ ($T\gtrsim n\sigma^2\theta/g^2$): \cref{thm:factor-lower} \\
\bottomrule
\end{tabular}
\caption{Uniform error rates for estimating the portfolio fourth moment, up to constants and in the normalization of
each source (rows~1--2: the sub-Gaussian class of \citealp{tang2026cumulant}; identity covariance in rows~3--4 and in
\cref{app:nobasis}). Converting row~5 to the variance-relative scale $(w\T\Sig w)^2$ multiplies the right-hand side by
$(\opnorm{\Sig}/\lambda_{\min}(\Sig))^2$ (\cref{rem:relative}). Under an additional sub-Gaussian condition, an
independent covariance sample of size $T_1$ yields
$\E\opnorm{\widehat\Sigma - \Sig}\le CK^4(\sqrt{r_e/T_1} + r_e/T_1)\opnorm{\Sig}$, where
$r_e = \tr(\Sig)/\opnorm{\Sig}$ is the effective rank \citep[Theorem~9.2.4]{vershynin2018hdp} (\cref{rem:effrank}).}
\label{tab:rates}
\end{table}

\paragraph{Scope and empirical perspective.}
Our theoretical bounds characterize the asymptotic scaling of uniform fourth-moment error in $(n,T,\mu,r,g)$ under eight
finite moments and i.i.d.\ sampling; their explicit constants are designed for clarity of proof rather than tight
finite-sample calibration. For a learned basis, we analyze a single independent split using a covariance eigenbasis on
the operator-norm scale $\opnorm{\Sig}^2\norm{w}^4$, rather than the multi-split cross-validated HOSVD estimator used in
practice, and our bulk-invariance reduction relies on rotational symmetry of the bulk distribution rather than merely
equal bulk variances. Synthetic experiments (\cref{sec:experiments}) and two empirical studies on $49$ daily industry
portfolios (\cref{app:realdata}) probe these boundaries directly: they confirm both the sharp separation between
variance-relative and absolute normalizations and the relative-error floor that appears when bulk rotation invariance
fails, while revealing how volatility non-stationarity and extreme-day concentration dominate finite-sample accuracy on
real equity returns.

\paragraph{Related work.}
Regularized estimators of higher-order comoments for portfolio allocation were developed by
\citet{martellini2010improved}, \citet{boudt2020coskewness}, and \citet{lu2025nonlinear}, the last plugging nonlinearly
shrunk residual covariances into factor-model comoment formulas. On the covariance side, well-conditioned shrinkage and
eigenvector asymptotics \citep{ledoit2004well,ledoit2011eigenvectors}, rotational filtering
\citep{bongiorno2023filtering}, and holdout cross-validation \citep{lamrani2025holdout} provide the second-order
counterparts to even-core regularization. For structured higher-order tensors, \citet{tang2026bandable} study bandable
cumulants and \citet{jonnalagadda2023cokurtosis} extract principal components of the cokurtosis \emph{cumulant} tensor,
whereas \cref{prop:gram} analyzes the \emph{moment} tensor. Our proof tools combine entrywise median-of-means
\citep{lugosi2019survey}, Fano's inequality \citep{tsybakov2009}, single-eigenvector perturbation bounds
\citep{yu2015useful}, and the low-degree polynomial framework surveyed by \citet{kunisky2022notes}.

\paragraph{Organization.}
\Cref{sec:prelim} fixes notation, classes, and estimators. \Cref{sec:results} presents the main theorems across known,
learned, tensor, and unstructured regimes, culminating in \cref{thm:map}. \Cref{sec:experiments} reports numerical
experiments, and \Cref{sec:discussion} discusses implications and open problems. Complete proofs appear in
\cref{app:proofs,app:nobasis}, and the real-data experiments in \cref{app:realdata}.

\section{Preliminaries}
\label{sec:prelim}

We collect the notation, distributional classes, and estimator definitions used throughout the paper; \cref{tab:notation}
summarizes the recurring parameters.

\paragraph{Notation.}
For $u, v\in\R^n$, $\inner{u}{v}$ denotes the Euclidean inner product and $\norm{u}$ the Euclidean norm;
$\Sphere = \set{u\in\R^n : \norm{u} = 1}$ is the unit sphere. For a matrix $A$, $\opnorm{A}$ denotes the operator
(spectral) norm and $\fnorm{\cdot}$ the Frobenius norm (applied equally to matrices and to tensors viewed as vectors).
Let $\Orth(n)$ denote the orthogonal group of $n\times n$ matrices. A \emph{sign matrix} is a diagonal matrix with
entries in $\set{-1,+1}$, and a \emph{signed permutation matrix} is a product $P = \Pi D$ of a permutation matrix $\Pi$
and a sign matrix $D$; the signed permutation matrices of size $n$ form a finite group $\mathfrak{S}_n$. For a
$4$-tensor $A\in(\R^n)^{\ot 4}$ and $w\in\R^n$, we write
$\inner{A}{w^{\ot 4}} = \sum_{i,j,k,l} A_{ijkl}w_iw_jw_kw_l$. Throughout, $\log$ is the natural logarithm,
``measurable'' means Borel measurable, $T$ denotes the number of i.i.d.\ observations, $n$ denotes the dimension (the
number of assets), and $\ceil{z}$, $\floor{z}$ denote the usual ceiling and floor functions.

\paragraph{Fourth moments and the mode-$1$ Gram matrix.}
Let $x$ be a random vector in $\R^n$ with $\E\norm{x}^4 < \infty$. Its \emph{fourth-moment (cokurtosis) tensor} is
$\K = \E[x^{\ot 4}]$, with entries $\K_{ijkl} = \E[x_ix_jx_kx_l]$, and its associated \emph{quartic form} is
\begin{equation}\label{eq:mfour}
  \mfour(w) \defeq \E\inner{w}{x}^4 = \inner{\K}{w^{\ot 4}}, \qquad w\in\R^n .
\end{equation}
When the underlying law $P$ needs emphasis we write $m_{4,P}(w) = \E_P\inner{w}{x}^4$. Given i.i.d.\ copies
$x_1,\dots,x_T$ of $x$, the \emph{sample tensor} is $\Khat = \frac1T\sum_{t=1}^T x_t^{\ot 4}$ and the \emph{sample
form} is $\mhat_4(w) = \inner{\Khat}{w^{\ot 4}} = \frac1T\sum_{t=1}^T\inner{w}{x_t}^4$. We write $\Sig = \E[xx\T]$ for
the second-moment matrix (the covariance matrix when $\E x = 0$). For any $4$-tensor $A$, its \emph{mode-$1$ Gram
matrix} is $\G(A)\in\R^{n\times n}$ with entries $\G(A)_{ii'} = \sum_{j,k,l} A_{ijkl}A_{i'jkl}$, or equivalently
$\G(A) = A_{(1)}A_{(1)}\T$ for the mode-$1$ unfolding $A_{(1)}\in\R^{n\times n^3}$. For a symmetric tensor $A$, the
eigenvectors of $\G(A)$ coincide with the left singular vectors of $A_{(1)}$ and form its symmetric HOSVD basis.

\paragraph{Loss functions.}
Because $\mfour(w)$ scales with $\Var(\inner{w}{x})^2$, uniform accuracy is naturally expressed relative to the squared
portfolio variance.

\begin{definition}[Uniform relative loss]\label{def:loss}
\leavevmode
\begin{enumerate}[label=(\roman*)]
  \item \emph{Identity covariance.} For a law with $\E x = 0$ and $\E[xx\T] = I_n$ (as in the classes of
  \cref{def:classes}), the loss of an estimator $\mhat$ on $\Sphere$ is
  \[
    \ell(\mhat) \defeq \sup_{\norm{u}=1}\abs{\mhat(u) - \mfour(u)} .
  \]
  Since $\Var(\inner{u}{x}) = \norm{u}^2$, extending $\mhat$ to $\R^n$ by $4$-homogeneity identifies $\ell(\mhat)$ with
  the uniform relative error $\sup_{u\ne0}\abs{\mhat(u) - \mfour(u)}/\allowbreak\Var(\inner{u}{x})^2$.
  \item \emph{General covariance.} In a working basis with coordinate variances $\lambda_a$, errors at $v$ are
  normalized by $s(v)^2$ (\cref{def:evencore}, where $s(v) = \Var(\inner{v}{y})$ under sign symmetry); without a basis,
  errors are normalized by $(w\T\Sig w)^2 = \Var(\inner{w}{x})^2$ (\cref{prop:sample}). In our learned-basis bounds we
  also use the operator-norm scale $\opnorm{\Sig}^2\norm{w}^4$ (and the absolute scale $\norm{w}^4$); the normalization
  is stated explicitly in each result.
\end{enumerate}
\end{definition}

\paragraph{Sign symmetry and the even core.}

\begin{definition}[Sign-symmetric law]\label{def:signsym}
A random vector $y\in\R^n$ is \emph{sign-symmetric} if $Dy$ has the same law as $y$ for every sign matrix $D$. A random
vector $x\in\R^n$ is \emph{sign-symmetric in the basis $U$} ($U\in\Orth(n)$) if $U\T x$ is sign-symmetric, that is,
$x = Uy$ with $y$ sign-symmetric.
\end{definition}

Sign symmetry imposes no independence across coordinates: for example, any scale mixture $y = \rho z$ where $z$ has
independent symmetric coordinates and $\rho$ is a positive random scale is sign-symmetric, even though its squared
coordinates $y_a^2$ are strongly dependent.

\begin{definition}[Even core and even-core form]\label{def:evencore}
Let $y$ be a random vector in $\R^n$ with finite fourth moments and coordinate variances
$\lambda_a \defeq \E y_a^2\in(0,\infty)$. Its \emph{even core} is the symmetric matrix $B\in\R^{n\times n}$ with entries
$B_{ab} = \E[y_a^2y_b^2]$. For any symmetric matrix $B'\in\R^{n\times n}$, the associated \emph{even-core quartic form}
is
\begin{equation}\label{eq:evencore}
  m^{B'}(v) \defeq 3\sum_{a\ne b}B'_{ab}v_a^2v_b^2 + \sum_a B'_{aa}v_a^4, \qquad v\in\R^n .
\end{equation}
We write $s(v) \defeq \sum_a \lambda_a v_a^2$ and $\mu_8 \defeq \max_a \E y_a^8/\lambda_a^4$ for the largest
standardized eighth moment among the coordinates.
\end{definition}

The geometry behind \eqref{eq:evencore} is immediate. Expanding
$\inner{v}{y}^4 = \sum_{a,b,c,d} v_av_bv_cv_d\, y_ay_by_cy_d$, sign symmetry forces the expectation of every monomial in
which any coordinate appears an odd number of times to vanish. Only the diagonal terms $y_a^4$ and the
$\binom42 = 6$ permutations of $y_a^2y_b^2$ ($a\ne b$) survive, giving $\E\inner{v}{y}^4 = m^{B}(v)$
(\cref{thm:known}(a)). Passing to the simplex coordinates $p_a = \lambda_a v_a^2 / s(v)$ (for $s(v)>0$) turns the
normalized quartic form into a quadratic form on the probability simplex:
\[
  \frac{m^{B'}(v)}{s(v)^2} = 3\sum_{a\ne b}\frac{B'_{ab}}{\lambda_a\lambda_b}\,p_ap_b + \sum_a\frac{B'_{aa}}{\lambda_a^2}\,p_a^2 .
\]
Uniform control over all portfolios therefore reduces to entrywise control of $B'$, with the vertices of the simplex
(single basis coordinates) serving as the extremal directions. Parametrizing the fourth moment through an $n\times n$
even core in a chosen basis is the representation introduced by \citet[Eqs.~(16)--(17)]{ruelloux2026nonlinear}.

\paragraph{Elliptical-type laws.}
For a symmetric matrix $S\in\R^{n\times n}$, let $\Sym(S)$ denote the Isserlis $4$-tensor
\[
  \Sym(S)_{ijkl} = S_{ij}S_{kl} + S_{ik}S_{jl} + S_{il}S_{jk},
\]
so that $\E[x^{\ot 4}] = \Sym(\Sig)$ when $x\sim N(0,\Sig)$. For a centred vector $x$ with covariance $\Sig$, the
\emph{fourth-cumulant tensor} is $\Cum = \K - \Sym(\Sig)$. We say that $x$ is of \emph{elliptical type} if
$\Cum = \zeta\,\Sym(\Sig)$ for some real scalar $\zeta$, equivalently $\K = (1+\zeta)\Sym(\Sig)$. The Gaussian case
corresponds to $\zeta = 0$, and every elliptical distribution $x = \rho As$ with $s$ uniform on a sphere and $\rho\ge0$
independent of $s$ ($0<\E\rho^8<\infty$) has this structure (\cref{prop:gram}(d); see
\citealp[Ch.~2]{fang1990symmetric}). The symbol $\Sym$ always appears with its matrix argument.

\paragraph{Distributional classes.}

\begin{definition}[The classes $\Pcl$ and $\Qcl$]\label{def:classes}
Let $n\ge1$ and $\mu>0$.
\begin{enumerate}[label=(\arabic*)]
  \item $\Pcl$ is the class of laws $P$ of random vectors $y\in\R^n$ such that (i) $y$ is sign-symmetric, (ii)
  $\E y_a^2 = 1$ for all $a$, and (iii) $\E y_a^8\le\mu$ for all $a$. Here the basis of sign symmetry is the canonical
  basis and is \emph{known}.
  \item $\Qcl$ is the class of laws $Q$ of random vectors $x = Uy\in\R^n$, where $U\in\Orth(n)$ and $y\in\R^n$ satisfies
  (i) $y$ is sign-symmetric, (ii) $\E[yy\T] = I_n$, and (iii) $\sup_{\norm{u}=1}\E\inner{u}{x}^8\le\mu$. Here
  $\E[xx\T] = I_n$ and the basis $U$ of sign symmetry is \emph{unknown}.
\end{enumerate}
Every law in $\Pcl$ or $\Qcl$ is centred with identity covariance. An \emph{estimator} for either class is any map
$\mhat$ taking a sample of size $T$ to a bounded function on $\Sphere$ such that, for every law in the class, the loss
$\ell(\mhat) = \sup_{\norm{u}=1}\abs{\mhat(u) - \mfour(u)}$ of \cref{def:loss} is a Borel function of the sample.
\end{definition}

The Borel measurability condition simply ensures that tail probabilities and expectations of $\ell(\mhat)$ are well
defined. The two classes isolate the statistical value of knowing the basis of sign symmetry: the eighth-moment
constraint is imposed coordinatewise in $\Pcl$ and across all directions in $\Qcl$.

\paragraph{The estimator.}

\begin{definition}[Median-of-means even-core estimator]\label{def:estimator}
Let $\delta\in(0,1)$ and $k = \ceil{8\log(n^2/\delta)}$. Given observations $z_1,\dots,z_T\in\R^n$ with $T\ge k$, set
$m = \floor{T/k}$ and partition the first $km$ indices deterministically into $k$ disjoint blocks
$I_j = \set{(j-1)m+1,\dots,jm}$, $j = 1,\dots,k$ (discarding the remaining $T - km$ indices). Let
$\Bhat = \Bhat(z_1,\dots,z_T;\delta)\in\R^{n\times n}$ be the symmetric matrix whose $(a,b)$ entry is the lower median
(the $\ceil{k/2}$-th smallest value) of the $k$ block means
\[
  \frac1m\sum_{t\in I_j} z_{ta}^2z_{tb}^2, \qquad j = 1,\dots,k .
\]
The estimator of the quartic form in the coordinates of $z_t$ is the even-core form $m^{\Bhat}$ of \eqref{eq:evencore}.
\end{definition}

This estimator requires only the sample and $(n,\delta)$---neither the coordinate variances $\lambda_a$ nor any moment
bound---and executes in $O(n^2T)$ arithmetic operations plus $n^2$ scalar medians of length $k$. In an arbitrary working
basis $V\in\Orth(n)$, it is applied to the rotated observations $z_t = V\T x_t$ to produce $m^{\Bhat}(V\T w)$. Replacing
empirical averages by block medians is a concentration mechanism that delivers sub-Gaussian tails under only eight
finite moments; in finite samples with light-tailed data, where short blocks induce a downward median bias on skewed
products $z_{ta}^2z_{tb}^2$, the plain empirical mean is typically sharper (\cref{sec:experiments}).

\paragraph{Symmetry groups and basis misalignment.}
A learned orthogonal basis $V$ can only be identified up to the symmetries of the model. For $U, V\in\Orth(n)$, define
\[
  \dist(V,U) \defeq \min_{P\in\mathfrak{S}_n}\opnorm{V - UP},
\]
the spectral distance from $V$ to the orbit of bases equivalent to $U$ under coordinate sign flips and permutations. For
a factor model with $r$ sign-symmetric factors and an $(n-r)$-dimensional rotation-invariant bulk ($0\le r\le n$),
introduce the subgroups
\begin{align*}
  \Hr &= \set{\operatorname{blockdiag}(D,Q) : D \text{ an } r\times r \text{ sign matrix},\ Q\in\Orth(n-r)},\\
  \Nr &= \set{\operatorname{blockdiag}(P,Q) : P \text{ an } r\times r \text{ signed permutation matrix},\ Q\in\Orth(n-r)},
\end{align*}
where $\operatorname{blockdiag}(A,B)$ has diagonal blocks of sizes $r\times r$ and $(n-r)\times(n-r)$ (with one block
vacuous when $r = 0$ or $r = n$), and set $\dist_r(V,U) \defeq \min_{h\in\Nr}\opnorm{V - Uh}$, so that $\dist_n = \dist$.
Here $\Hr$ is the symmetry group of the data-generating law and $\Nr$ is its normalizer, preserving sign symmetry across
every basis $Uh$ with $h\in\Nr$ (\cref{prop:bulk}). We denote elements of these groups by $\gamma$ or $h$, reserving $g$
for the factor eigengap (except in \cref{prop:lowdegree} and selected proofs, where $g$ denotes a standard Gaussian
vector).

\begin{table}[t]
\centering\small
\caption{Recurring parameters and notation.}
\label{tab:notation}
\begin{tabular}{@{}l>{\raggedright\arraybackslash}p{0.70\linewidth}@{}}
\toprule
Symbol & Meaning \\
\midrule
$\mu$ & bound on $\E y_a^8$ in $\Pcl$ and on $\sup_{\norm{u}=1}\E\inner{u}{x}^8$ in $\Qcl$ (\cref{def:classes}) \\
$\mu_8$ & $\max_a\E y_a^8/\lambda_a^4$: largest standardized coordinate eighth moment (\cref{def:evencore}) \\
$\mu_8(V)$ & $\mu_8$ of $y = V\T x$ in the working basis $V$ (\cref{thm:oracle}) \\
$\mu_*$ & $\sup_{u\ne0}\E\inner{u}{x}^8/(u\T\Sig u)^4$: standardized directional eighth-moment bound (\cref{thm:pca}) \\
$\mu_8^*$ & $\sup_{\norm{u}=1}\E\inner{u}{x}^8$: unstandardized directional eighth-moment bound (\cref{prop:unknown-upper}) \\
$M_4$ & $\sup_{\norm{u}=1}\E\inner{u}{x}^4$: largest directional fourth moment (\cref{prop:misalign}) \\
$\lambda_a$, $s(v)$ & $\E y_a^2$ and $\sum_a\lambda_av_a^2$ in the working basis (\cref{def:evencore}) \\
$k$, $m$ & number of blocks $\ceil{8\log(n^2/\delta)}$ and block length $\floor{T/k}$ (\cref{def:estimator}) \\
$k$ (in \cref{prop:gram}(d)) & ambient dimension of the sphere $\mathbb S^{k-1}\subset\R^k$ in $x = \rho As$ \\
$\Sig$ & second-moment matrix $\E[xx\T]$ (covariance when $\E x = 0$) \\
$\theta_a$, $\sigma^2$ & factor variances and bulk variance in the factor model (\cref{thm:pca}) \\
$g$ & factor eigengap (\cref{thm:pca}) \\
$\zeta$ & excess-kurtosis parameter of an elliptical-type law, $\Cum = \zeta\Sym(\Sig)$ \\
$\gamma$, $h$ & elements of the symmetry groups $\Hr$, $\Nr$ \\
\bottomrule
\end{tabular}
\end{table}

\section{Main results}
\label{sec:results}

The theory develops around the two mechanisms introduced in \cref{sec:intro}. \Cref{sec:known} establishes the
known-basis theory: under sign symmetry, the simplex reduction compresses uniform tensor estimation to entrywise
estimation of an $n\times n$ matrix, yielding an $O(n^2T)$ estimator with matching minimax lower bounds.
\Cref{sec:learned} turns to a learned basis, proving an oracle decomposition, a linear misalignment bound, a
bulk-invariance reduction for factor models, an end-to-end guarantee for principal-components bases, and a complementary
spiked-PCA lower bound. \Cref{sec:tensorbasis} analyzes the mode-$1$ Gram matrix underlying the HOSVD basis used in
practice, \cref{sec:nobasis} summarizes the unstructured landscape for comparison, and \cref{sec:map} synthesizes all
regimes in \cref{thm:map}. Complete proofs appear in \cref{app:proofs,app:nobasis}.

\subsection{A known basis}
\label{sec:known}

Our first theorem establishes the simplex reduction and the uniform convergence rate of the median-of-means even-core
estimator. Remarkably, only part~(a) invokes sign symmetry; parts~(b)--(d) hold for arbitrary distributions with eight
finite moments.

\begin{theorem}[Even-core estimation in a known basis]\label{thm:known}
Let $n\ge2$ and let $y$ be a random vector in $\R^n$ with $\lambda_a = \E y_a^2\in(0,\infty)$ for every $a$ and
$\mu_8 = \max_a\E y_a^8/\lambda_a^4 < \infty$. Let $B$ ($B_{ab} = \E[y_a^2y_b^2]$) be its even core, and let
$m^{B'}$ and $s(v) = \sum_a\lambda_av_a^2$ be as in \cref{def:evencore}.
\begin{enumerate}[label=(\alph*)]
  \item \emph{Even-core representation.} If $Dy$ has the same law as $y$ for every sign matrix $D$, then for all
  $v\in\R^n$, $\E\inner{v}{y}^4 = m^{B}(v)$ and $\Var(\inner{v}{y}) = \E\inner{v}{y}^2 = s(v)$.
  \item \emph{Reduction to the entrywise norm (deterministic).} For any symmetric matrices $B', B''\in\R^{n\times n}$,
  \[
    \sup_{v:\,s(v)>0}\frac{\abs{m^{B'}(v) - m^{B''}(v)}}{s(v)^2}
    \le 3\max_{a,b}\frac{\abs{B'_{ab} - B''_{ab}}}{\lambda_a\lambda_b} .
  \]
  \item \emph{Median-of-means concentration.} Let $y_1,\dots,y_T$ be i.i.d.\ copies of $y$, $\delta\in(0,1)$,
  $k = \ceil{8\log(n^2/\delta)}$, and assume $T\ge k$. Let $m = \floor{T/k}$ and let
  $\Bhat = \Bhat(y_1,\dots,y_T;\delta)$ be the estimator of \cref{def:estimator}. Then, with probability at least
  $1-\delta$,
  \[
    \max_{a,b}\frac{\abs{\Bhat_{ab} - B_{ab}}}{\lambda_a\lambda_b} \le 2\sqrt{\frac{\mu_8}{m}} .
  \]
  \item \emph{Uniform rate.} Under the assumptions of~(c), on the same event of probability at least $1-\delta$,
  \[
    \sup_{v:\,s(v)>0}\frac{\abs{m^{\Bhat}(v) - m^{B}(v)}}{s(v)^2}
    \le 6\sqrt{\frac{\mu_8}{\floor{T/k}}} \le 36\sqrt{\frac{\mu_8\log(n/\delta)}{T}} .
  \]
  The estimator runs in $O(n^2T)$ arithmetic operations (plus $n^2$ scalar medians) without knowledge of $\lambda_a$ or
  $\mu_8$. When $y$ is sign-symmetric as in~(a), the left-hand side is the uniform relative error
  $\sup_{v\ne0}\abs{m^{\Bhat}(v) - \E\inner{v}{y}^4}/\Var(\inner{v}{y})^2$.
\end{enumerate}
\end{theorem}

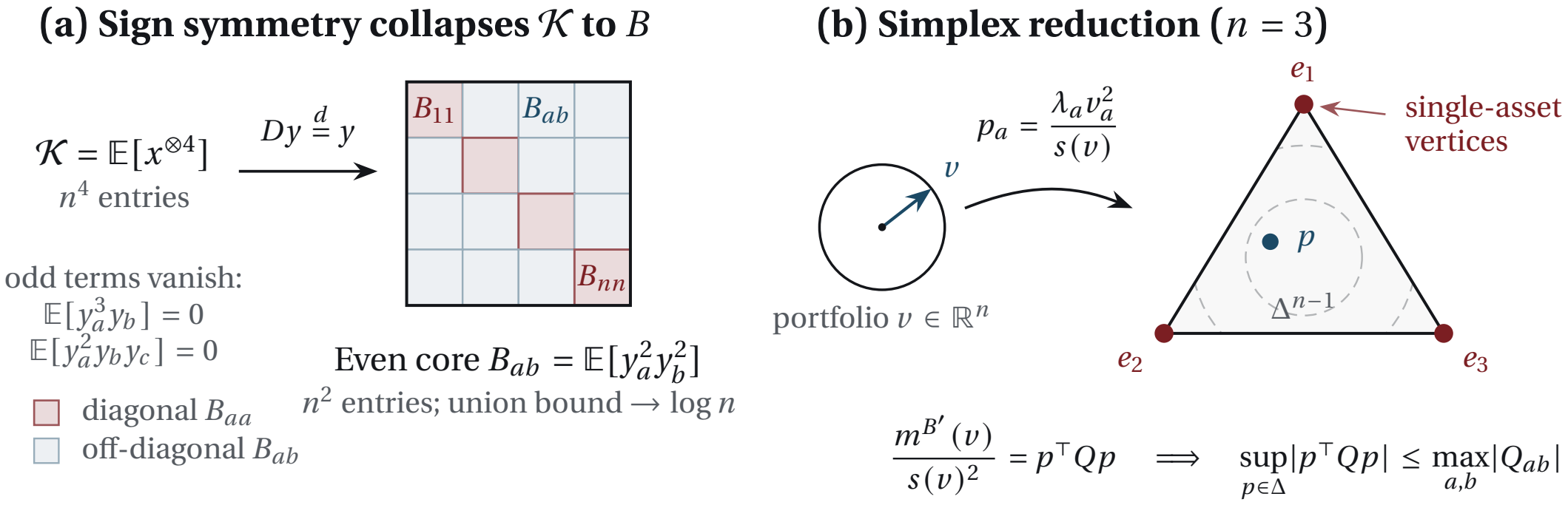
\begin{figure}[t]
\centering
\begin{tikzpicture}[
  >=Stealth,
  font=\footnotesize,
  every node/.style={text=folioink}
]
  \begin{scope}[shift={(0,0)}]
    \node[anchor=west, font=\small\bfseries] at (-0.25, 3.65) {(a) Sign symmetry collapses $\K$ to $B$};

    \node[align=center] (Knode) at (0.65, 2.35) {$\K = \E[x^{\ot 4}]$\\[-1pt]
      {\scriptsize\color{foliomuted}$n^4$ entries}};
    \node[align=center, font=\scriptsize, text=foliomuted] (odd) at (0.65, 1.05)
      {odd terms vanish:\\[-1pt] $\E[y_a^3 y_b] = 0$\\[-1pt] $\E[y_a^2 y_b y_c] = 0$};

    \draw[->, line width=0.7pt, folioink] (1.68, 2.35) -- (2.92, 2.35)
      node[midway, above=2pt, font=\scriptsize, text=folioink] {$Dy \stackrel{d}{=} y$};

    \def\cell{0.50}
    \begin{scope}[shift={(3.18, 1.15)}]
      \foreach \i in {0,1,2,3} {
        \foreach \j in {0,1,2,3} {
          \pgfmathsetmacro{\x}{\j*\cell}
          \pgfmathsetmacro{\y}{(3-\i)*\cell}
          \ifnum\i=\j
            \fill[folioaccent!16] (\x,\y) rectangle ++(\cell,\cell);
            \draw[folioaccent!75, line width=0.55pt] (\x,\y) rectangle ++(\cell,\cell);
          \else
            \fill[foliocite!8] (\x,\y) rectangle ++(\cell,\cell);
            \draw[foliocite!45, line width=0.45pt] (\x,\y) rectangle ++(\cell,\cell);
          \fi
        }
      }
      \draw[folioink, line width=0.75pt] (0,0) rectangle (4*\cell, 4*\cell);
      \node[font=\scriptsize, text=folioaccent] at (0.5*\cell, 3.5*\cell) {$B_{11}$};
      \node[font=\scriptsize, text=foliocite]   at (2.5*\cell, 3.5*\cell) {$B_{ab}$};
      \node[font=\scriptsize, text=folioaccent] at (3.5*\cell, 0.5*\cell) {$B_{nn}$};

      \node[align=center, anchor=north] at (2*\cell, -0.18)
        {Even core $B_{ab} = \E[y_a^2 y_b^2]$\\[-1pt]
         {\scriptsize\color{foliomuted}$n^2$ entries; union bound $\to \log n$}};
    \end{scope}

    \fill[folioaccent!16] (-0.15, 0.08) rectangle ++(0.22, 0.22);
    \draw[folioaccent!75, line width=0.5pt] (-0.15, 0.08) rectangle ++(0.22, 0.22);
    \node[anchor=west, font=\scriptsize, text=foliomuted] at (0.14, 0.19) {diagonal $B_{aa}$};
    \fill[foliocite!8] (-0.15, -0.26) rectangle ++(0.22, 0.22);
    \draw[foliocite!45, line width=0.45pt] (-0.15, -0.26) rectangle ++(0.22, 0.22);
    \node[anchor=west, font=\scriptsize, text=foliomuted] at (0.14, -0.15) {off-diagonal $B_{ab}$};
  \end{scope}

  \begin{scope}[shift={(6.85,0)}]
    \node[anchor=west, font=\small\bfseries] at (-0.15, 3.65) {(b) Simplex reduction ($n = 3$)};

    \draw[folioink, line width=0.65pt] (0.58, 1.85) circle (0.56);
    \draw[->, foliocite, line width=0.8pt] (0.58, 1.85) -- ++(38:0.56)
      node[above right=-1pt, font=\scriptsize, text=foliocite] {$v$};
    \fill[folioink] (0.58, 1.85) circle (1pt);
    \node[font=\scriptsize, text=foliomuted] at (0.58, 1.02) {portfolio $v\in\R^n$};

    \draw[->, line width=0.7pt, folioink] (1.32, 2.02) to[bend left=22]
      node[above=3pt, font=\scriptsize] {$p_a = \dfrac{\lambda_a v_a^2}{s(v)}$} (2.82, 2.02);

    \coordinate (E1) at (4.35, 2.95);
    \coordinate (E2) at (3.10, 0.90);
    \coordinate (E3) at (5.60, 0.90);

    \fill[folioink!3] (E1) -- (E2) -- (E3) -- cycle;

    \begin{scope}
      \clip (E1) -- (E2) -- (E3) -- cycle;
      \foreach \r in {0.52, 1.00, 1.48} {
        \draw[foliomuted!45, densely dashed, line width=0.45pt] (4.35, 1.58) circle (\r);
      }
    \end{scope}

    \draw[folioink, line width=0.75pt] (E1) -- (E2) -- (E3) -- cycle;

    \coordinate (P) at (4.05, 1.72);
    \fill[foliocite] (P) circle (2.1pt);
    \node[right=3pt, font=\scriptsize, text=foliocite] at (P) {$p$};
    \node[font=\scriptsize, text=foliomuted] at (4.35, 1.15) {$\Delta^{n-1}$};

    \fill[folioaccent] (E1) circle (2.4pt);
    \node[above=2pt, font=\scriptsize, text=folioaccent] at (E1) {$e_1$};
    \fill[folioaccent] (E2) circle (2.4pt);
    \node[below left=1pt, font=\scriptsize, text=folioaccent] at (E2) {$e_2$};
    \fill[folioaccent] (E3) circle (2.4pt);
    \node[below right=1pt, font=\scriptsize, text=folioaccent] at (E3) {$e_3$};

    \node[anchor=west, font=\scriptsize, text=folioaccent, align=left] at (5.12, 2.78)
      {single-asset\\[-1.5pt] vertices};
    \draw[->, folioaccent!75, line width=0.5pt] (5.08, 2.86) -- ($(E1)+(0.14,-0.02)$);

    \node[align=center, anchor=north, font=\scriptsize] at (3.65, 0.30)
      {$\dfrac{m^{B'}(v)}{s(v)^2} = p\T Q p$ \quad $\Longrightarrow$ \quad
       $\sup\limits_{p\in\Delta}\abs{p\T Qp} \le \max\limits_{a,b}\abs{Q_{ab}}$};
  \end{scope}
\end{tikzpicture}
\caption{The simplex reduction of \cref{thm:known}. (a)~In a basis of sign symmetry, flipping individual coordinates
annihilates all odd-parity entries of the $4$-tensor $\K$, leaving only the $n\times n$ even core $B$.
(b)~Normalizing by $s(v)^2$ maps every portfolio $v$ into the probability simplex $\Delta^{n-1}$, where uniform control
of the quadratic form $p\T Qp$ reduces to entrywise control of $B$ and the single-asset vertices $e_a$ (warm oxblood)
are the extremal portfolios witnessing both the upper bound and the Fano lower bounds (\cref{thm:lower,thm:lower-mu}).}
\label{fig:simplex}
\end{figure}

\paragraph{Proof sketch.}
Part~(a) follows from invariance under single-coordinate sign flips, as noted in \cref{sec:prelim}. In~(b), passing to
the simplex vector $p_a = \lambda_a v_a^2/s(v)$ when $\abs{B'_{ab} - B''_{ab}}\le\eps\lambda_a\lambda_b$ bounds the
normalized discrepancy by $3\eps(\sum_a p_a)^2 = 3\eps$ (\cref{fig:simplex}): on the simplex, a quadratic form is
controlled by its largest entry rather than its spectral norm. In~(c), Chebyshev's inequality ensures each block mean is
within $2\sqrt{\mu_8/m}$ with probability at least $3/4$, Hoeffding's inequality boosts the median failure probability
to $e^{-k/8}$, and a union bound over the $n(n+1)/2 \le n^2$ entries costs only $\log n$. Combining~(b) and~(c)
yields~(d) (\cref{app:L03}).

\paragraph{Interpretation.}
Sign symmetry transforms the geometry of uniform fourth-moment estimation completely: an $n^4$-entry tensor problem
collapses into $n^2$ scalar estimation problems, reducing the sample complexity from $T\asymp n^2$ (for the sample
tensor) and $T\asymp n$ (unstructured minimax) to $T\asymp \mu_8\log(n/\delta)$ in polynomial time. Intuitively, when
coordinates are independent with unit variance, the diagonal entries $B_{aa} = \E y_a^4$ form $n$ parallel scalar
kurtosis problems, each with error of order $T^{-1/2}$; their maximum is of order $\sqrt{\log n/T}$ and is attained at
the single-asset portfolios $v = e_a$.

The explicit constant $36$ and the block count $k = \ceil{8\log(n^2/\delta)}$ reflect the proof technique: they deliver
sub-Gaussian concentration under only eight finite moments, at the cost of conservative finite-sample constants (for
Gaussian data with $\mu_8 = 105$, the upper bound falls below $1$ only when $T$ reaches $10^5$--$10^6$). In light-tailed
finite samples, short blocks also introduce a downward bias in the lower median of skewed variables $y_a^2y_b^2$, so the
plain empirical mean is sharper under Gaussian data, while median-of-means protects the upper tail under heavy tails
(\cref{sec:experiments}).

The next two theorems show that the rate in \cref{thm:known}(d) is information-theoretically sharp: first in $(n,T)$
across all estimators, and then jointly in $(n,\mu,T)$ once $T\ge\mu\log n$.

\begin{theorem}[Minimax lower bound, known basis]\label{thm:lower}
Let $\mu\ge525$, let $\Pcl$ and the estimators be as in \cref{def:classes}, and write $m_{4,P}(v) = \E_P\inner{v}{y}^4$.
For all $n\ge16$, $T\ge\frac32\log n$, and every estimator $\mhat$ based on $T$ i.i.d.\ observations, there exists
$P\in\Pcl$ such that
\[
  \P_P\Bigl(\sup_{\norm{v}=1}\abs{\mhat(v) - m_{4,P}(v)} \ge \frac{\sqrt6}{2}\sqrt{\frac{\log n}{T}}\Bigr) \ge \frac12 .
\]
Consequently, $\inf_{\mhat}\sup_{P\in\Pcl}\E_P\sup_{\norm{v}=1}\abs{\mhat(v) - m_{4,P}(v)} \ge \frac{\sqrt6}{4}\sqrt{\frac{\log n}{T}}$.
\end{theorem}

\paragraph{Proof sketch.}
Under hypothesis $P_a$ ($a = 1,\dots,n$), the coordinates are independent: coordinate $a$ follows the Hermite-perturbed
density $\varphi(t)(1 + (d/24)\He_4(t))$ (which has mean zero, unit variance, and fourth moment $3+d$), while all other
coordinates are standard Gaussian. Then $m_{4,P_a}(v) = 3\norm{v}^4 + dv_a^4$, so any two hypotheses separate by $d$ at
a coordinate vector, while the Kullback--Leibler divergence of $T$ observations from the Gaussian reference is at most
$Td^2/24$. Applying Fano's inequality over the $n$ hypotheses with $d = \sqrt{6\log n/T}$ yields the bound
(\cref{app:L04}).

When $T\ge\mu\log n$, heavy-tailed sparse perturbations capture the exact dependence on the eighth-moment budget $\mu$
as well.

\begin{theorem}[Joint lower bound in $(n,\mu,T)$, known basis]\label{thm:lower-mu}
Let $\mu\ge525$, let $\Pcl$ be as in \cref{def:classes}, and write $m_{4,P}(v) = \E_P\inner{v}{y}^4$, with $\P_P$ and
$\E_P$ taken over $T$ i.i.d.\ observations from $P$. Consider deterministic estimators $\mhat$ in the sense of
\cref{def:classes}, which may depend on $n$, $\mu$, $T$, and any fixed confidence level $\delta$.
\begin{enumerate}[label=(\alph*)]
  \item \emph{Lower bound with eighth-moment scaling.} For all $n\ge16$, all integers $T\ge\mu\log n$, and every
  deterministic estimator $\mhat$, there exists $P\in\Pcl$ such that
  \[
    \P_P\Bigl(\sup_{\norm{v}=1}\abs{\mhat(v) - m_{4,P}(v)} \ge \frac1{13}\sqrt{\frac{\mu\log n}{T}}\Bigr) \ge \frac12 .
  \]
  Consequently,
  $\inf_{\mhat}\sup_{P\in\Pcl}\E_P\sup_{\norm{v}=1}\abs{\mhat(v) - m_{4,P}(v)} \ge \frac1{26}\sqrt{\frac{\mu\log n}{T}}$.
  \item \emph{Two-sided characterization.} Let $n\ge16$, $\delta\in(0,1/2)$, and let $T\ge\max\set{\mu\log n, k}$ where
  $k \defeq \ceil{8\log(n^2/\delta)}$. The estimator $m^{\Bhat}$ of \cref{def:estimator} (computed with parameter
  $\delta$, without knowledge of $\mu$) satisfies, for every $P\in\Pcl$,
  \[
    \P_P\Bigl(\sup_{\norm{v}=1}\abs{m^{\Bhat}(v) - m_{4,P}(v)} > 36\sqrt{\frac{\mu\log(n/\delta)}{T}}\Bigr) \le \delta,
  \]
  whereas for every deterministic estimator $\mhat$ there exists $P\in\Pcl$ with
  \[
    \P_P\Bigl(\sup_{\norm{v}=1}\abs{\mhat(v) - m_{4,P}(v)} \ge \frac1{13}\sqrt{\frac{\mu\log n}{T}}\Bigr) \ge \frac12 .
  \]
  In particular, the minimax high-probability radius
  $r^*(\delta) \defeq \inf_{\mhat}\inf\set{r\ge 0 : \sup_{P\in\Pcl}\P_P(\ell(\mhat)>r)\le\delta}$ satisfies
  \[
    \frac1{13}\sqrt{\frac{\mu\log n}{T}} \;\le\; r^*(\delta) \;\le\; 36\sqrt{\frac{\mu\log(n/\delta)}{T}},
  \]
  whose endpoints differ by the factor $468\sqrt{\log(n/\delta)/\log n}\in\bigl[468,\,468\sqrt{1+\log(1/\delta)/\log 16}\bigr]$,
  bounded solely in terms of $\delta$.
\end{enumerate}
\end{theorem}

\paragraph{Proof sketch.}
We construct a five-atom symmetric coordinate law supported on $\set{0,\pm\sqrt2,\pm L}$: the reference law $Q_0$ places
mass $p/2$ on each extreme atom $\pm L$, where $p = \log n/(8T)$ and $L^8 = \mu/(4p)$, allocating the remaining mass
between $0$ and $\pm\sqrt2$ to hold the variance identically equal to $1$. Under hypothesis $P_a$, coordinate $a$ follows
the perturbed law $Q_1$ with doubled extreme mass $p$ (and unit variance), while all other coordinates are i.i.d.\ $Q_0$.
Each product law belongs to $\Pcl$. Doubling the tail mass shifts the fourth moment of coordinate $a$ by
$\tau = pL^2(L^2-2)\approx\sqrt{\mu\log n/(32T)}$ while incurring chi-squared divergence
$\chi^2(Q_1\,\|\,Q_0)\le\frac{17}{14}p$, bounding the $T$-sample Kullback--Leibler divergence by $\frac{17}{112}\log n$.
Fano's inequality over the $n$ coordinates with witnesses $e_a$ yields~(a), and combining~(a) with \cref{thm:known}
yields~(b) (\cref{app:L14}).

\paragraph{Discussion and tightness.}
\Cref{thm:known,thm:lower,thm:lower-mu} pin down the minimax landscape in a known basis. For fixed $\mu\ge 525$ and
$\delta = 1/n$, the $O(n^2T)$ even-core estimator attains the minimax rate $\sqrt{\log n/T}$ for all
$T\ge\ceil{24\log n}$; in the regime $T\ge\max\set{\mu\log n,k}$ at fixed $\delta$, the joint rate
$\sqrt{\mu\log n/T}$ is optimal simultaneously in $(n,\mu,T)$. The proof adapts the classical heavy-tailed perturbation
for variance-constrained mean estimation \citep[Theorem~3.1]{devroye2016subgaussian},
\citep[Theorem~1]{lugosi2019survey} to the fourth moment at fixed variance, coupled with Fano's inequality across the
$n$ coordinates. Because the extreme atom $L = (2\mu T/\log n)^{1/8}$ grows with $\mu$ and $T$, the factor $\sqrt\mu$
specifically captures the statistical price of heavy tails within an eighth-moment budget (rather than sub-Gaussian
subclasses). Moreover, the witnesses are the single-asset vectors $e_a$ under product laws, confirming that the
diagonal entries of the even core---not the off-diagonal interactions---drive the minimax difficulty.

For $\frac32\log n\le T < \mu\log n$, only the $\mu$-free bound of \cref{thm:lower} is established; both lower bounds
apply to deterministic estimators, match \cref{thm:known}(d) in high probability rather than in expectation, and carry
a constant gap of at least $468$ without optimizing the dependence on $\delta$. (On $\Pcl$, Jensen's and
Cauchy--Schwarz inequalities confine $m_{4,P}(v)$ on $\Sphere$ to $[1,3\sqrt\mu]$, so the upper bound improves on a
trivial constant estimator once $T\gtrsim 576\log(n/\delta)$.) For comparison, \citet[Theorems~1 and~9]{tang2026cumulant}
establish minimax rates of order $\sqrt{n/T}\wedge 1$ over an unstructured sub-Gaussian class with no moment parameter,
while \citet{oliveira2026robust} study robust tensor estimation under heavy tails and adversarial contamination.

\subsection{A learned basis}
\label{sec:learned}

When the basis of sign symmetry is unknown and must be estimated from data, a second source of error enters: the
\emph{odd-part bias} induced by projecting onto a misaligned basis. We analyze this error in four steps---an oracle
decomposition for an arbitrary independent basis (\cref{thm:oracle}), a linear misalignment bound
(\cref{prop:misalign}), a bulk-invariance reduction for factor models (\cref{prop:bulk}), and an end-to-end guarantee
for principal-components bases (\cref{thm:pca})---followed by a spiked-PCA lower bound for the quartic form
(\cref{thm:factor-lower}). Throughout all upper bounds in this section, the working basis is independent of the sample
used to estimate the even core.

\begin{theorem}[Oracle inequality in a given basis]\label{thm:oracle}
Let $n\ge2$ and let $x\in\R^n$ be a random vector with $\E x = 0$, $\E\norm{x}^8 < \infty$, positive definite covariance
$\Sig = \E[xx\T]$, $\K = \E[x^{\ot 4}]$, and $\mfour(w) = \E\inner{w}{x}^4$. Fix an orthogonal matrix $U\in\Orth(n)$
(either deterministic, or random and independent of the estimation sample below, in which case all statements hold
conditionally on $U$). Set $y = U\T x$, $A = U\T\Sig U$, $\lambda_a = A_{aa}$, $B_{ab} = \E[y_a^2y_b^2]$, and
$\mu_8(U) = \max_a\E y_a^8/\lambda_a^4$, with $m^{B'}(v)$ and $s(v)$ as in \cref{def:evencore}. Define the
\emph{odd-part bias of the basis $U$} at $w\in\R^n$ ($v = U\T w$) by $\beta_U(w) = \abs{\mfour(w) - m^{B}(U\T w)}$.
\begin{enumerate}[label=(\alph*)]
  \item \emph{Even projection.} $m^{B}(U\T w) = \inner{\Pi_U\K}{w^{\ot 4}}$, where $\Pi_U\K$ is obtained by expressing
  $\K$ in the basis $U$, zeroing every core entry whose index tuple $(a,b,c,d)$ contains any index an odd number of
  times, and rotating back. In particular, $\beta_U\equiv 0$ whenever $U\T x$ is sign-symmetric.
  \item \emph{Oracle inequality.} Let $x_1,\dots,x_T$ be i.i.d.\ copies of $x$ independent of $U$, set $y_t = U\T x_t$,
  and let $\Bhat = \Bhat(y_1,\dots,y_T;\delta)$ be the estimator of \cref{def:estimator} with $\delta\in(0,1)$ and
  $k = \ceil{8\log(n^2/\delta)}\le T$. Then, with probability at least $1-\delta$, simultaneously for all $w\in\R^n$
  (with $v = U\T w$),
  \[
    \abs{m^{\Bhat}(v) - \mfour(w)} \le 6\sqrt{\frac{\mu_8(U)}{\floor{T/k}}}\; s(v)^2 + \beta_U(w) .
  \]
  \item \emph{Bias for elliptical-type laws.} If $\K = (1+\zeta)\Sym(\Sig)$ with $\zeta > -1$, let $\Adg = \diag(A)$
  and $\Aoff = A - \Adg$. Then for all $w\in\R^n$ ($v = U\T w$),
  \[
    m^{B}(v) = 3(1+\zeta)\Bigl[(v\T\Adg v)^2 + 2\sum_{a\ne b}(\Aoff)_{ab}^2v_a^2v_b^2\Bigr],
    \qquad \mfour(w) = 3(1+\zeta)(v\T Av)^2,
  \]
  and consequently
  $\beta_U(w)\le 3(1+\zeta)\bigl[2\opnorm{\Sig}\opnorm{\Aoff} + 2\max_{a\ne b}(\Aoff)_{ab}^2\bigr]\norm{w}^4$. In
  particular, $\beta_U\equiv 0$ whenever $U$ diagonalizes $\Sig$.
  \item \emph{Bias-free basis under sign symmetry.} If $x = U_0y_0$ with $U_0\in\Orth(n)$ and $y_0$ sign-symmetric, then
  $U = U_0$ satisfies $\beta_U\equiv 0$; moreover, $U_0$ simultaneously diagonalizes $\Sig$, the population Gram matrix
  $\G(\K)$, and the expected sample Gram matrix $\E[\G(\Khat)]$ for every $T\ge 1$ (\cref{prop:gram}(e)).
\end{enumerate}
\end{theorem}

\paragraph{Proof sketch and geometry.}
The even-core form retains precisely the even-parity entries of $\K$ in the basis $U$~(a), leaving $\beta_U$ as the
residual odd-parity contribution; part~(b) applies \cref{thm:known}(d) conditionally on $U$ together with the triangle
inequality, part~(c) follows from Isserlis's formula, and part~(d) invokes \cref{prop:gram}(e) (\cref{app:L05}). Notice
the asymmetry of scales in~(b): the stochastic term scales with $s(v)^2$---computed from the diagonal of $U\T\Sig U$,
which equals $\Var(\inner{w}{x})^2$ whenever $U$ diagonalizes $\Sig$---whereas the bias $\beta_U(w)$ is controlled on
the ambient Euclidean scale. Part~(c) also reveals a sharp fact about elliptical laws: even for a Gaussian distribution,
an even-core projection is unbiased if and only if the basis aligns with the covariance eigenstructure (up to its
eigenspaces).

To connect the odd-part bias directly to basis estimation error, we express $m^{B^V}$ as an average over random sign
flips in $V$.

\begin{proposition}[Bias of a misaligned basis]\label{prop:misalign}
Let $n\ge2$ and let $x\in\R^n$ satisfy $\E\norm{x}^8 < \infty$, with $\K = \E[x^{\ot 4}]$, $\mfour(w) = \E\inner{w}{x}^4$,
$\Sig = \E[xx\T]$, and $M_4 \defeq \sup_{\norm{u}=1}\E\inner{u}{x}^4$. For $V\in\Orth(n)$ with columns $v_1,\dots,v_n$,
let $B^V_{ab} = \E[\inner{v_a}{x}^2\inner{v_b}{x}^2]$, $m_V(w)\defeq m^{B^V}(V\T w)$, and
$\beta_V(w)\defeq\abs{\mfour(w) - m_V(w)}$ be the odd-part bias of \cref{thm:oracle} in the basis $V$. Let $\dist(V,U)$
be as in \cref{sec:prelim}.
\begin{enumerate}[label=(\alph*)]
  \item \emph{Sign-symmetrization identity (general laws).} For every $V\in\Orth(n)$ and $w\in\R^n$,
  \[
    m_V(w) = \E_D\bigl[\mfour(VDV\T w)\bigr],
  \]
  where $D$ is a uniformly random sign matrix (independent Rademacher diagonal entries).
  \item \emph{Linear misalignment bound.} If $x = Uy$ with $U\in\Orth(n)$ fixed and $y$ sign-symmetric, then for every
  $V\in\Orth(n)$ and every $w\in\R^n$,
  \[
    \beta_V(w) \le 8M_4\dist(V,U)\norm{w}^4 .
  \]
  \item \emph{Combined bound for an independent basis.} Under the assumptions of~(b) with $\Sig$ positive definite, let
  $V\in\Orth(n)$ be independent of an i.i.d.\ sample $x_1,\dots,x_T$ of $x$, let $\delta_0\in(0,1)$ with
  $k = \ceil{8\log(n^2/\delta_0)}\le T$, and let $\Bhat$ be the estimator of \cref{thm:oracle}(b) computed in the basis
  $V$ with parameter $\delta_0$. Then, conditionally on $V$, with probability at least $1-\delta_0$, simultaneously for
  all $w\in\R^n$ ($v = V\T w$),
  \[
    \abs{m^{\Bhat}(v) - \mfour(w)} \le 6\sqrt{\frac{\mu_8(V)}{\floor{T/k}}}\; s(v)^2 + 8M_4\dist(V,U)\norm{w}^4 .
  \]
\end{enumerate}
\end{proposition}

\paragraph{Proof sketch.}
Averaging $D_aD_bD_cD_d$ over independent Rademacher signs eliminates every odd-parity index tuple and preserves every
even-parity tuple, proving~(a). When $x$ is sign-symmetric in $U$, $\mfour(w) = \E_D[\mfour(UDU\T w)]$, so $\beta_V(w)$
averages differences $\mfour(UDU\T w) - \mfour(VDV\T w)$ whose arguments lie within distance $2\dist(V,U)\norm{w}$;
H\"older's inequality shows that $\mfour$ is $4M_4\norm{w}^3$-Lipschitz on the ball of radius $\norm{w}$, yielding~(b)
(\cref{app:L09}). Because both $m_V(w)$ and $\mfour(w)$ lie in $[0,M_4\norm{w}^4]$ by~(a), part~(b) acts as a
perturbation bound informative whenever $\dist(V,U) < 1/8$.

In high dimensions, recovering all $n$ eigenvectors of $U$ is impossible when $T \ll n$ or when the spectrum has a
degenerate bulk. The key observation of our learned-basis theory is that in a factor model with a rotation-invariant
bulk, recovering the bulk basis is completely unnecessary.

\begin{proposition}[Bias modulo bulk symmetry]\label{prop:bulk}
Let $n\ge2$ and $0\le r\le n$, using the notation of \cref{prop:misalign} and the groups $\Hr$, $\Nr$ and quotient
distance $\dist_r$ of \cref{sec:prelim}. Suppose $x = Uy$ with $U\in\Orth(n)$ fixed and $y\in\R^n$ satisfying
$\E\norm{y}^8 < \infty$ whose law is invariant under $\Hr$: $\gamma y$ has the same law as $y$ for every
$\gamma\in\Hr$ (for example, $r$ independent symmetric factors paired with an independent Gaussian or spherically
symmetric bulk; $r = n$ recovers \cref{prop:misalign}).
\begin{enumerate}[label=(\alph*)]
  \item \emph{Invariance of the bias under bulk rotations.} For every $V\in\Orth(n)$ and every $w\in\R^n$,
  \[
    \beta_V(w) \le 8M_4\dist_r(V,U)\norm{w}^4 .
  \]
  In particular, $\beta_V\equiv 0$ for every basis of the form $V = Uh$ with $h\in\Nr$: the orientation of the $n-r$
  bulk vectors is completely arbitrary.
  \item \emph{Sharpness of the linear scaling.} Let $n = 2$, $r = 2$, $U = I_2$, and let $y = (y_1,y_2)$ have
  independent coordinates with $y_1$ Rademacher ($\pm1$ with probability $1/2$) and $y_2\sim N(0,1)$. For
  $0 < \phi\le\pi/4$, let $V = R(\phi)$ be the rotation with columns $(\cos\phi,\sin\phi)$ and $(-\sin\phi,\cos\phi)$.
  Then $\dist_2(V,U) = 2\sin(\phi/2)$, $M_4 = 3$, and
  \[
    \sup_{\norm{w}=1}\beta_V(w) \ge \sin(2\phi) \ge \frac{13}{10}\,\dist_2(V,U) .
  \]
\end{enumerate}
\end{proposition}

\paragraph{Proof sketch and necessity of bulk rotation invariance.}
Because $\Nr$ normalizes $\Hr$, the vector $(Uh)\T x = h\T y$ remains sign-symmetric for every $h\in\Nr$; applying
\cref{prop:misalign}(b) with $Uh$ in place of $U$ and minimizing over the compact group $\Nr$ yields~(a). Part~(b) is a
direct two-dimensional calculation over the eight signed permutations of $\mathfrak{S}_2$ (\cref{app:L10}), confirming
that the linear dependence of the odd-part bias on basis misalignment cannot be improved to quadratic in general.

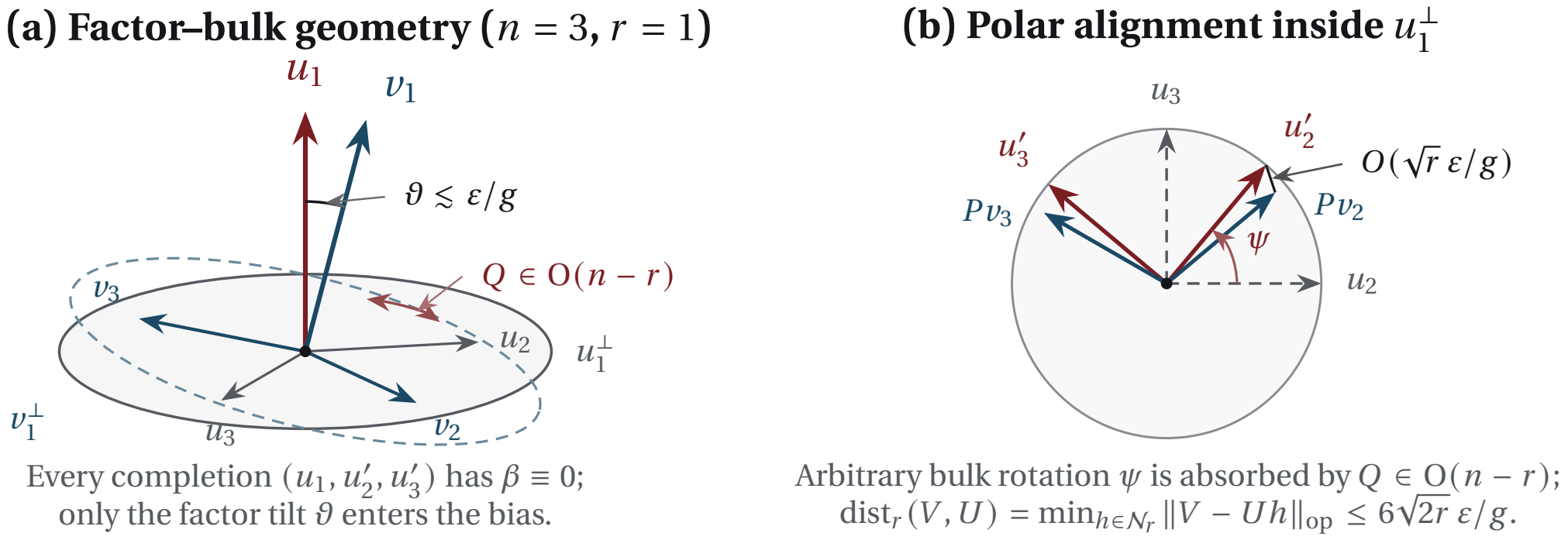
\begin{figure}[t]
\centering
\begin{tikzpicture}[
  >=Stealth,
  font=\footnotesize,
  every node/.style={text=folioink}
]
  \begin{scope}[shift={(0,0)}]
    \node[anchor=west, font=\small\bfseries] at (-2.55, 3.65) {(a) Factor--bulk geometry ($n = 3$, $r = 1$)};

    \coordinate (O) at (0.15, 0.90);

    \fill[folioink!4] (O) ellipse (2.10 and 0.66);
    \draw[foliomuted, line width=0.65pt] (O) ellipse (2.10 and 0.66);
    \node[anchor=west, font=\scriptsize, text=foliomuted] at (2.32, 0.88) {$u_1^\perp$};

    \begin{scope}[shift={(O)}, rotate=-14]
      \draw[foliocite!65, densely dashed, line width=0.6pt] (0,0) ellipse (2.06 and 0.64);
    \end{scope}
    \node[anchor=east, font=\scriptsize, text=foliocite] at (-1.92, 0.30) {$v_1^\perp$};

    \draw[->, foliomuted, line width=0.6pt] (O) -- ++(1.48, 0.08)
      node[right=1pt, font=\scriptsize, text=foliomuted] {$u_2$};
    \draw[->, foliomuted, line width=0.6pt] (O) -- ++(-0.72, -0.42)
      node[below=2pt, font=\scriptsize, text=foliomuted] {$u_3$};

    \draw[->, foliocite, line width=0.8pt] (O) -- ++(0.95, -0.44)
      node[below right=0pt, font=\scriptsize, text=foliocite] {$v_2$};
    \draw[->, foliocite, line width=0.8pt] (O) -- ++(-1.42, 0.28)
      node[above left=0pt, font=\scriptsize, text=foliocite] {$v_3$};

    \draw[<->, folioaccent!80, line width=0.65pt]
      ($(O)+(1.15, 0.25)$) arc[start angle=24, end angle=66, x radius=1.24, y radius=0.39];
    \node[anchor=west, font=\scriptsize, text=folioaccent] at (1.52, 1.54) {$Q\in\Orth(n-r)$};
    \draw[->, folioaccent!65, line width=0.45pt] (1.49, 1.54) -- ($(O)+(0.95, 0.34)$);

    \draw[->, folioaccent, line width=1.15pt] (O) -- ++(0, 2.05)
      node[above=2pt, font=\small, text=folioaccent] {$u_1$};

    \draw[->, foliocite, line width=1.15pt] (O) -- ++(0.52, 1.98)
      node[above right=0pt, font=\small, text=foliocite] {$v_1$};

    \draw[folioink, line width=0.65pt] ($(O)+(0, 1.28)$) arc[start angle=90, end angle=75.3, radius=1.28];
    \node[anchor=west, font=\scriptsize, text=folioink] at (0.85, 2.22) {$\vartheta \lesssim \eps/g$};
    \draw[->, folioink!65, line width=0.45pt] (0.83, 2.22) -- ($(O)+(0.17, 1.27)$);

    \fill[folioink] (O) circle (1.4pt);

    \node[align=center, font=\scriptsize, text=foliomuted] at (0.15, -0.35)
      {Every completion $(u_1, u_2', u_3')$ has $\beta \equiv 0$;\\[-1pt]
       only the factor tilt $\vartheta$ enters the bias.};
  \end{scope}

  \begin{scope}[shift={(7.45,0)}]
    \node[anchor=west, font=\small\bfseries] at (-2.35, 3.65) {(b) Polar alignment inside $u_1^\perp$};

    \coordinate (C) at (0.05, 1.48);

    \fill[folioink!3] (C) circle (1.32);
    \draw[foliomuted!70, line width=0.55pt] (C) circle (1.32);

    \draw[->, foliomuted, densely dashed, line width=0.65pt] (C) -- ++(0:1.32)
      node[right=2pt, font=\scriptsize, text=foliomuted] {$u_2$};
    \draw[->, foliomuted, densely dashed, line width=0.65pt] (C) -- ++(90:1.32)
      node[above=2pt, font=\scriptsize, text=foliomuted] {$u_3$};

    \draw[->, folioaccent, line width=1.0pt] (C) -- ++(50:1.32)
      node[above right=0pt, font=\scriptsize, text=folioaccent] {$u_2'$};
    \draw[->, folioaccent, line width=1.0pt] (C) -- ++(140:1.32)
      node[above left=0pt, font=\scriptsize, text=folioaccent] {$u_3'$};

    \draw[->, foliocite, line width=0.95pt] (C) -- ++(40:1.21);
    \node[font=\scriptsize, text=foliocite] at ($(C)+(24:1.62)$) {$Pv_2$};
    \draw[->, foliocite, line width=0.95pt] (C) -- ++(150:1.21)
      node[left=3pt, font=\scriptsize, text=foliocite] {$Pv_3$};

    \draw[->, folioaccent!75, line width=0.6pt] ($(C)+(0:0.60)$) arc[start angle=0, end angle=50, radius=0.60];
    \node[font=\scriptsize, text=folioaccent] at ($(C)+(24:0.86)$) {$\psi$};

    \draw[folioink, line width=0.6pt] ($(C)+(40:1.21)$) -- ($(C)+(50:1.32)$);
    \node[anchor=west, font=\scriptsize, text=folioink] at (1.58, 2.52) {$O(\sqrt{r}\,\eps/g)$};
    \draw[->, folioink!75, line width=0.5pt] (1.55, 2.50) -- ($(C)+(45:1.27)$);

    \fill[folioink] (C) circle (1.4pt);

    \node[align=center, font=\scriptsize, text=foliomuted] at (0.15, -0.35)
      {Arbitrary bulk rotation $\psi$ is absorbed by $Q\in\Orth(n-r)$;\\[-1pt]
       $\dist_r(V,U) = \min_{h\in\Nr}\opnorm{V-Uh} \le 6\sqrt{2r}\,\eps/g$.};
  \end{scope}
\end{tikzpicture}
\caption{Bulk rotation invariance and the quotient distance $\dist_r(V,U)$ of \cref{prop:bulk,thm:pca}.
(a)~In a one-factor model with a rotation-invariant bulk, the symmetry group normalizer $\Nr$ leaves the odd-part bias
identically zero under any orthogonal rotation $Q\in\Orth(n-r)$ of $u_1^\perp$.
(b)~Top-down view of $u_1^\perp$: although the estimated bulk eigenvectors $(v_2,v_3)$ sit at an arbitrary large angle
$\psi$ from $(u_2,u_3)$, their projections $(Pv_2,Pv_3)$ lie within $O(\sqrt{r}\,\eps/g)$ of a polar-aligned rotated
basis $(u_2',u_3') = (u_2,u_3)Q$, so only the factor misalignment enters $\dist_r(V,U)$.}
\label{fig:bulk}
\end{figure}

Geometrically, take $r = 1$: $x = y_1u_1 + x_\perp$ with $x_\perp\in u_1^\perp$ rotation-invariant (\cref{fig:bulk}).
Every orthonormal basis whose first vector is $\pm u_1$ is a valid basis of sign symmetry with zero odd-part bias.
Crucially, this phenomenon depends on rotational invariance of the bulk \emph{distribution}, not merely on equal bulk
variances. Consider $n = 2$, $r = 0$, $U = I_2$ with two independent Rademacher coordinates (equal variances,
non-Gaussian fourth moment): for $V = R(\pi/8)$ we have $\dist_0(V,U) = 0$, yet $\beta_V(w) = \abs{\cos 4a}/2$ at
$w = (\cos a,\sin a)$. Independent heavy-tailed idiosyncratic noise therefore falls outside the bulk-invariance
regime---a boundary whose exact finite-sample consequence appears in \cref{sec:exp-learned}.

Combining \cref{prop:bulk} with single-eigenvector Davis--Kahan perturbation theory yields our end-to-end guarantee for
a principal-components basis.

\medskip
\begin{theorem}[Even-core estimation in a principal-components basis]\label{thm:pca}
Let $n\ge2$ and $1\le r\le n$. Suppose $x = Uy$ with $U\in\Orth(n)$ fixed (columns $u_1,\dots,u_n$) and $y\in\R^n$
satisfying $\E\norm{y}^8 < \infty$ whose law is $\Hr$-invariant. Then $\E x = 0$ and
$\Sig\defeq\E[xx\T] = U\diag(\theta_1,\dots,\theta_r,\sigma^2,\dots,\sigma^2)U\T$ with $\theta_a = \E y_a^2$ ($a\le r$)
and $\sigma^2 = \E y_n^2$ when $r < n$. Assume
\[
  \theta_1 > \theta_2 > \dots > \theta_r > \sigma^2 > 0
  \qquad(\text{or }\theta_1 > \dots > \theta_n > 0\text{ if }r = n),
\]
and define the eigengap $g\defeq\min\set{\theta_a - \theta_{a+1}\ (1\le a < r),\ \theta_r - \sigma^2} > 0$ (or
$\min_{1\le a < n}(\theta_a - \theta_{a+1})$ if $r = n$). Use the notation $\mfour$, $M_4$, $\beta_V$, $\dist_r$,
$s(v)$, and $\mu_8(V)$ from \cref{thm:oracle,prop:misalign,prop:bulk}.
\begin{enumerate}[label=(\alph*)]
  \item \emph{Alignment modulo bulk symmetry (deterministic).} Let $\widehat{\Sigma}$ be any symmetric $n\times n$
  matrix with $\opnorm{\widehat{\Sigma} - \Sig}\le\eps$, and let $V\in\Orth(n)$ have columns $v_1,\dots,v_n$ formed by
  eigenvectors of $\widehat{\Sigma}$ ordered by non-increasing eigenvalues. Then
  \[
    \dist_r(V,U) \le 6\sqrt2\,\sqrt r\,\frac{\eps}{g} .
  \]
  \item \emph{End-to-end guarantee.} Let
  $\mu_*\defeq\sup_{u\ne0}\E\inner{u}{x}^8/\allowbreak(u\T\Sig u)^4 < \infty$. Let $\widehat{\Sigma}$ be a symmetric
  random matrix independent of the i.i.d.\ estimation sample $x_1,\dots,x_T$, let $V$ be an eigenbasis of
  $\widehat{\Sigma}$ as in~(a) chosen as a measurable function of $\widehat{\Sigma}$ (such a measurable selection
  exists), let $\delta\in(0,1)$ with $k = \ceil{8\log(n^2/\delta)}\le T$, and let
  $\Bhat = \Bhat(V\T x_1,\dots,V\T x_T;\delta)$ be the estimator of \cref{def:estimator} applied to the rotated sample. Then, conditionally on $\widehat{\Sigma}$, with probability at
  least $1-\delta$, simultaneously for all $w\in\R^n$,
  \[
    \abs{m^{\Bhat}(V\T w) - \mfour(w)} \le \Bigl[6\sqrt{\frac{\mu_*}{\floor{T/k}}}
    + 48\sqrt2\,\sqrt{\mu_*r}\,\frac{\opnorm{\widehat{\Sigma} - \Sig}}{g}\Bigr]\opnorm{\Sig}^2\norm{w}^4 .
  \]
\end{enumerate}
\end{theorem}

\paragraph{Proof sketch.}
For each factor index $a\le r$, the single-eigenvector Davis--Kahan inequality \citep[Corollary~1]{yu2015useful} yields
a sign $s_a\in\set{\pm1}$ such that $\norm{v_a - s_au_a}\le 2^{3/2}\eps/g$. Because the $n-r$ bulk columns of $V$ are
orthogonal to the estimated factor subspace, their projection onto the true bulk subspace is close to an orthogonal
matrix---its polar factor $Q\in\Orth(n-r)$---giving $\opnorm{V - U\operatorname{blockdiag}(D,Q)}\le 3\sqrt r\,2^{3/2}\eps/g$
and hence~(a). Substituting~(a) into \cref{prop:bulk}(a) and \cref{thm:oracle}(b), and noting that
$\mu_8(V)\le\mu_*$, $s(v)\le\opnorm{\Sig}\norm{w}^2$, and $M_4\le\sqrt{\mu_*}\opnorm{\Sig}^2$, gives~(b)
(\cref{app:L11}).

\paragraph{Structure of the guarantee.}
\Cref{thm:pca} decouples the statistical problem cleanly: the even-core estimation error grows only as
$\sqrt{\mu_*\log(n/\delta)/T}$, while the cost of learning the basis enters solely through
$\sqrt{\mu_*r}\,\opnorm{\widehat{\Sigma} - \Sig}/g$, independent of how poorly the $n-r$ bulk eigenvectors align with
$u_{r+1},\dots,u_n$. Notice why the independent sample split matters: without a split, applying
\cref{prop:misalign}(a) to the empirical distribution shows that the plain-mean even-core form in an in-sample basis
simply averages the sample quartic form over sign flips in that basis---a weak regularization that matches the empirical
ablation of \citet[Table~1]{ruelloux2026nonlinear}, where the uncalibrated even-core estimator improves only marginally
over the sample tensor ($2.961$ versus $3.048$ at $n = 50$, $T = 100$) before cross-validation reduces the error to
$1.685$.

Two further structural features of \cref{thm:pca}(b) merit explicit attention: how the covariance input
$\opnorm{\widehat{\Sigma}-\Sig}$ behaves with sample size, and how the operator-norm scale $\opnorm{\Sig}^2\norm{w}^4$
relates to the variance-relative scale $(w\T\Sig w)^2$.

\begin{remark}[Sample complexity via effective rank]\label{rem:effrank}
Under an additional sub-Gaussian assumption---$\norm{\inner{x}{u}}_{\psi_2}\le K\norm{\inner{x}{u}}_{L^2}$ for all
$u\in\R^n$, with $K\ge1$---an independent sample covariance $\widehat{\Sigma} = \frac1{T_1}\sum_{i=1}^{T_1}x'_i x_i'^{\top}$
of size $T_1$ satisfies
\[
  \E\opnorm{\widehat{\Sigma} - \Sig}\le CK^4\Bigl(\sqrt{\frac{r_e}{T_1}} + \frac{r_e}{T_1}\Bigr)\opnorm{\Sig},
  \qquad r_e \defeq \frac{\tr(\Sig)}{\opnorm{\Sig}}\in[1,n],
\]
for an absolute constant $C$ \citep[Theorem~9.2.4]{vershynin2018hdp}; see also
\citet[Theorems~4 and~9]{koltchinskii2017concentration} for high-probability counterparts. Taking expectations over the
covariance sample bounds the expected coefficient of the second term in \cref{thm:pca}(b). In the one-factor model
($r = 1$, $\opnorm{\Sig} = \theta$, $g = \theta - \sigma^2$), the effective rank is $r_e = 1 + (n-1)\sigma^2/\theta$,
so the expected bias coefficient is at most
$48\sqrt2\,CK^4\sqrt{\mu_*}\,(\theta/g)(\sqrt{r_e/T_1} + r_e/T_1)$. When the factor is moderate ($\theta\asymp\sigma^2$),
$r_e\asymp n$ and accurate basis learning requires $T_1\gg n$. When the factor is pervasive ($\theta\asymp n\sigma^2$
with $g\asymp\theta$), $r_e = O(1)$ and the learned-basis bound on the scale $\opnorm{\Sig}^2\norm{w}^4$ becomes nearly
dimension-free, depending on $n$ only through $\sqrt{\log n}$.
\end{remark}

\begin{remark}[Conversion to the variance-relative scale]\label{rem:relative}
Since $(w\T\Sig w)^2\ge\lambda_{\min}(\Sig)^2\norm{w}^4$, \cref{thm:pca}(b) implies, on the same event and for all
$w\ne0$,
\[
  \frac{\abs{m^{\Bhat}(V\T w) - \mfour(w)}}{(w\T\Sig w)^2}
  \le \Bigl[6\sqrt{\frac{\mu_*}{\floor{T/k}}}
  + 48\sqrt2\,\sqrt{\mu_*r}\,\frac{\opnorm{\widehat{\Sigma} - \Sig}}{g}\Bigr]
  \Bigl(\frac{\opnorm{\Sig}}{\lambda_{\min}(\Sig)}\Bigr)^2 .
\]
In a spiked factor model ($r < n$), the squared condition number equals $(\theta_1/\sigma^2)^2$, which is of order
$n^2$ for a pervasive factor. Consequently, while \cref{thm:pca}(b) captures the sharp rate for factor-aligned
portfolios, converting it naively to bulk portfolios (whose variance is $\sigma^2\norm{w}^2$) incurs the factor
$(\theta_1/\sigma^2)^2$: below $\floor{T/k}\approx 36(\theta_1/\sigma^2)^4$, even the first term exceeds the trivial
relative-error benchmark $\sqrt{\mu_*}$ of the zero estimator ($\mfour(w)\le\sqrt{\mu_*}(w\T\Sig w)^2$). Obtaining a
direct learned-basis guarantee on the variance-relative scale $(w\T\Sig w)^2$ for bulk portfolios remains an open
problem (\cref{sec:discussion}).
\end{remark}

To benchmark \cref{thm:pca}(b) from below, we transfer the minimax lower bound of spiked principal components
\citep{vu2013minimax,cai2015optimal} to uniform estimation of the quartic form in the one-factor Gaussian model.

\begin{proposition}[Spiked-PCA lower bound for the quartic form, one factor]\label{thm:factor-lower}
Let $n\ge65$, $T\ge1$, $\theta > \sigma^2 > 0$, and $g\defeq\theta - \sigma^2$. For each unit vector $u\in\Sphere$,
define $\Sig_u\defeq\sigma^2I_n + guu\T$, $N_u\defeq N(0,\Sig_u)$, and
$m_{4,u}(w)\defeq\E_{x\sim N_u}\inner{w}{x}^4 = 3(w\T\Sig_uw)^2$. Every $N_u$ satisfies the hypotheses of
\cref{thm:pca} with $r = 1$, eigengap $g$, $\opnorm{\Sig_u} = \theta$, and $\mu_* = 105$. Let $P_u = N_u^{\ot T}$ denote
the law of $T$ i.i.d.\ observations from $N_u$, and let an \emph{estimator} be any map $\mhat$ from $(\R^n)^T$ to real
functions on $\Sphere$ such that $L_u(\mhat)\defeq\sup_{\norm{w}=1}\abs{\mhat(w) - m_{4,u}(w)}$ is a Borel function of
the sample taking values in $[0,\infty]$ for every $u\in\Sphere$.
\begin{enumerate}[label=(\alph*)]
  \item \emph{Separation and divergence.} For any unit vectors $u, u'\in\Sphere$ with $\inner{u}{u'} = \cos\vartheta$
  ($0\le\vartheta\le\pi/2$),
  \[
    \sup_{\norm{w}=1}\abs{m_{4,u}(w) - m_{4,u'}(w)}\ge 3g(\theta + \sigma^2)\sin\vartheta,
    \qquad \KL(N_u\,\|\,N_{u'}) = \frac{g^2\sin^2\vartheta}{2\sigma^2\theta} .
  \]
  \item \emph{Minimax lower bound.} Whenever $T\ge (n-1)\sigma^2\theta/(92g^2)$, for every estimator $\mhat$ there
  exists $u\in\Sphere$ such that
  \[
    P_u\Bigl(L_u(\mhat)\ge\frac1{21}\Bigl(1 + \frac{\sigma^2}{\theta}\Bigr)\sqrt{\frac{(n-1)\sigma^2}{\theta T}}\cdot\theta^2\Bigr)\ge\frac12 .
  \]
  In particular, under this sample-size threshold and normalized by $\opnorm{\Sig_u}^2 = \theta^2$, no estimator based
  on $T$ observations achieves uniform error below $\frac1{21}\sqrt{(n-1)\sigma^2/(\theta T)}$ with probability greater
  than $1/2$ uniformly over $u$; the gap $g$ cancels from the rate itself and enters only through the threshold
  $T\ge(n-1)\sigma^2\theta/(92g^2)$.
\end{enumerate}
\end{proposition}

\paragraph{Proof sketch.}
We place hypotheses $N_u$ on a Varshamov--Gilbert packing of unit vectors tilted from a fixed axis by an angle of order
$\rho$, with $\rho^2\propto (n-1)\sigma^2\theta/(Tg^2)\le 1/4$ ensured by the threshold on $T$. Part~(a) evaluates the
separation explicitly in the plane spanned by $u$ and $u'$ and uses the exact Gaussian Kullback--Leibler formula (with
equal determinants). Because the separation is linear in $g\sin\vartheta$ while the divergence is quadratic in
$g\sin\vartheta$, calibrating $\rho$ to match the log-cardinality of the packing cancels $g$ identically, and Fano's
inequality completes the proof (\cref{app:L12}).

\paragraph{Comparison with the upper bound.}
The packing radius $\rho$ matches the minimax rate for estimating the leading eigenvector in the dense Gaussian spiked
model \citep{vu2013minimax,cai2015optimal}, while the quartic separation in~(a) cancels the eigenvector factor $1/g$.
Because $(n-1)\sigma^2/\theta = r_e - 1$, \cref{thm:factor-lower} confirms that the effective rank $r_e$---rather than the
ambient dimension $n$---governs the statistical difficulty of learning a single factor. Compared with the PCA term of
\cref{thm:pca}(b) instantiated in \cref{rem:effrank} (accounting for the combined sample size $T + T_1$ of a split
procedure), the upper and lower bounds agree in scaling over $(n,T,\sigma^2/\theta)$ whenever $g\asymp\theta$ and
$r_e - 1\gtrsim 1$ (up to constants and the logarithmic estimation term $\sqrt{\mu_*\log(n/\delta)/T}$).

The cancellation of $g$ also highlights an instructive distinction: on Gaussian instances, estimating $\mfour(w) = 3(w\T\Sig w)^2$ reduces directly to covariance estimation, since
$\abs{3(w\T\widehat{\Sigma}w)^2 - 3(w\T\Sig w)^2}\le 3\eps(2\opnorm{\Sig} + \eps)$ for $\eps = \opnorm{\widehat{\Sigma}-\Sig}$, with no factor of $1/g$. Thus \cref{thm:factor-lower} leaves open whether the factor $\theta/g$ in \cref{thm:pca}(b) is inherent to non-Gaussian factor models or specific to principal-components basis estimation. Note finally that the threshold $T\gtrsim n\sigma^2\theta/g^2$ is structurally necessary: on $\Sphere$, $m_{4,u}(w)\in[3\sigma^4,3\theta^2]$, so the constant estimator $\frac32(\sigma^4+\theta^2)$ has error at most $\frac32 g(\theta+\sigma^2)$, which falls below the lower bound whenever $T < (n-1)\sigma^2\theta/(993g^2)$.

\subsection{The HOSVD tensor basis}
\label{sec:tensorbasis}

In practice, \citet{ruelloux2026nonlinear} choose the working basis as the symmetric HOSVD basis of the sample
cokurtosis tensor of standardized returns---equivalently, an eigenbasis of its mode-$1$ Gram matrix $\G(\Khat)$. While
\cref{thm:pca} analyzes a covariance eigenbasis, the next proposition characterizes the exact finite-sample expectation
and population structure of $\G(\Khat)$, clarifying how the tensor basis relates to both the covariance $\Sig$ and the
true sign-symmetry basis $U$.

\begin{proposition}[The mode-$1$ Gram matrix of the fourth-moment tensor]\label{prop:gram}
Let $n\ge1$ and let $x\in\R^n$ satisfy $\E x = 0$ and $\E\norm{x}^8 < \infty$, with $\Sig = \E[xx\T]$,
$\K_{ijkl} = \E[x_ix_jx_kx_l]$, $\Cum = \K - \Sym(\Sig)$, and contraction matrix $\Ctr\in\R^{n\times n}$ defined by
$\Ctr_{ab} = \sum_{k,l}\Cum_{abkl}\Sig_{kl}$.
\begin{enumerate}[label=(\alph*)]
  \item \emph{Double-sum representation (deterministic).} For any vectors $x_1,\dots,x_T\in\R^n$ ($T\ge1$) and
  $\Khat = \frac1T\sum_{t=1}^T x_t^{\ot 4}$,
  \[
    \G(\Khat) = \frac1{T^2}\sum_{s=1}^T\sum_{t=1}^T\inner{x_s}{x_t}^3\,x_sx_t\T .
  \]
  \item \emph{Finite-sample expectation and $U$-statistic debiasing.} If $x_1,\dots,x_T$ are i.i.d.\ copies of $x$, then
  \[
    \E[\G(\Khat)] = \Bigl(1 - \frac1T\Bigr)\G(\K) + \frac1T\,\E\bigl[\norm{x}^6 xx\T\bigr] .
  \]
  In particular, for $T\ge2$ the off-diagonal $U$-statistic
  $\widetilde{\G} = \frac1{T(T-1)}\sum_{s\ne t}\inner{x_s}{x_t}^3 x_sx_t\T$ is unbiased for $\G(\K)$.
  \item \emph{Population decomposition.}
  \[
    \G(\K) = 3\tr(\Sig^2)\Sig^2 + 6\Sig^4 + 3(\Sig\Ctr + \Ctr\Sig) + \G(\Cum) .
  \]
  \item \emph{Elliptical-type laws.} Suppose $\Cum = \zeta\,\Sym(\Sig)$ for some $\zeta\in\R$ (including Gaussian laws
  at $\zeta = 0$, and every elliptical law $x = \rho As$ with $k\ge1$, $A\in\R^{n\times k}$, $s$ uniform on
  $\mathbb{S}^{k-1}\subset\R^k$, and $\rho\ge0$ independent of $s$ with $0 < \E\rho^8 < \infty$, for which
  $1 + \zeta = k\,\E\rho^4/((k+2)(\E\rho^2)^2)$). Then
  \[
    \G(\K) = (1+\zeta)^2\bigl(3\tr(\Sig^2)\Sig^2 + 6\Sig^4\bigr),
  \]
  so $\G(\K)$ commutes with $\Sig$ and shares every eigenvector of $\Sig$.
  \item \emph{Sign-symmetric laws.} If $x = Uy$ with $U\in\Orth(n)$ and $y$ sign-symmetric, and $B_{ab} = \E[y_a^2y_b^2]$,
  then $\G(\K) = U\diag(\omega_1,\dots,\omega_n)U\T$ with $\omega_a = B_{aa}^2 + 3\sum_{b\ne a}B_{ab}^2$, and
  $\E[\norm{x}^6xx\T] = U\diag(h_1,\dots,h_n)U\T$ with $h_a = \E[\norm{y}^6y_a^2]$. Consequently, for every $T\ge1$,
  $U$ diagonalizes $\E[\G(\Khat)]$.
\end{enumerate}
\end{proposition}

Part~(a) is Eq.~S28 of \citet{ruelloux2026nonlinear}, where it provides an $O(nT^2 + n^2T)$ algorithm for the HOSVD
basis without forming the $n^4$ tensor; parts~(b)--(e) characterize its statistical target (\cref{app:L01}).

\paragraph{Implications for the tensor basis.}
\Cref{prop:gram} shows both why the HOSVD basis can align with sign-symmetric structure and why its finite-sample
behavior diverges from PCA. Under sign symmetry, $U$ simultaneously diagonalizes the population Gram matrix $\G(\K)$ and
the norm-weighted diagonal bias $\E[\norm{x}^6xx\T]$, so $\E[\G(\Khat)]$ is diagonalized by $U$ at every sample size
$T$ (subject, as with any eigenbasis, to eigenvalue separation). In general, however, the cumulant contributions
$3(\Sig\Ctr + \Ctr\Sig) + \G(\Cum)$ in~(c) need not commute with $\Sig$, and when $T$ is small relative to $n$, the
diagonal terms $T^{-2}\sum_t\norm{x_t}^6 x_tx_t\T$ in~(a) can dominate the double sum so that the empirical tensor basis
tracks a sixth-power norm-weighted scatter matrix rather than $\Sig$---a phenomenon confirmed numerically in
\cref{sec:experiments} and cleanly removed in expectation by the $U$-statistic $\widetilde{\G}$.

\subsection{The unstructured regime}
\label{sec:nobasis}

To place \cref{sec:known,sec:learned} on a single footing with prior work, \cref{app:nobasis} provides self-contained
statements and proofs with explicit constants for the unstructured setting within our classes $\Pcl$ and $\Qcl$
(\cref{prop:sample,prop:unknown-lower,prop:unknown-upper,prop:lowdegree}), summarized in rows~1--3 of \cref{tab:rates}.
Over the unknown-basis class $\Qcl$, the minimax rate of $\ell$ for fixed $\mu$ is $\sqrt{n/T}$, attained by an
exponential-time net estimator; the corresponding results for the moment and cumulant tensors over sub-Gaussian classes
are due to \citet[Theorems~1, 6, 9, and~13]{tang2026cumulant} and, in independent component analysis, to
\citet{auddy2025ica}. By contrast, the sample quartic form $\mhat_4$ suffers an unavoidable $n^2/T$ self-term error
(\cref{prop:sample}(d); \citealp[Section~1.3]{vershynin2011marginals}; matching upper bounds in
\citealp[Theorem~11]{tang2026cumulant}, with sample-cumulant lower bounds in their Theorems~4--5), and low-degree
polynomial tests cannot detect a hidden kurtosis direction below $T\asymp n^2$ \citep{szekely2024higher},
\citep[Lemma~1 and Theorem~7]{tang2026cumulant}. Whether any polynomial-time estimator can break the $T\asymp n^2$
barrier without structural assumptions remains an open problem \citep[Conjecture~2]{tang2026cumulant}.

\subsection{Unified summary}
\label{sec:map}

The following theorem consolidates the known-basis, unknown-basis, sample-form, and learned-basis guarantees into a
single reference statement.

\begin{theorem}[Estimating the portfolio fourth moment across structural regimes]\label{thm:map}
Let estimators and $\ell$ be as in \cref{def:classes,def:loss}, and let $\Bhat$ be the estimator of
\cref{def:estimator}.
\par\medskip\noindent\emph{Items (i)--(iii): assume $n\ge64$ and $\mu\ge525$.}
\begin{enumerate}[label=(\roman*)]
  \item \emph{Known basis ($\Pcl$).} If $T\ge25\log n$, the $O(n^2T)$ estimator $\mhat = m^{\Bhat}$ with
  $\Bhat = \Bhat(y_1,\dots,y_T;1/n)$ (which does not use $\mu$) satisfies $\P_P\bigl(\ell\le51\sqrt{\mu\log n/T}\bigr)\ge 1 - 1/n$
  for every $P\in\Pcl$. Conversely, if $T\ge\frac32\log n$, then for every estimator there exists $P\in\Pcl$ with
  $\P_P\bigl(\ell\ge\frac{\sqrt6}{2}\sqrt{\log n/T}\bigr)\ge\frac12$ (and for $T\ge\mu\log n$,
  \cref{thm:lower-mu} strengthens this lower bound to $\frac1{13}\sqrt{\mu\log n/T}$ for deterministic estimators).
  \item \emph{Unknown basis ($\Qcl$).} If $T\ge86n$, there exists an estimator depending only on $(n,T)$ (the net
  estimator of \cref{prop:unknown-upper} with $\delta = e^{-n}$) such that
  $\P_Q\bigl(\ell\le159\sqrt{\mu n/T}\bigr)\ge 1 - e^{-n}$ for every $Q\in\Qcl$. Conversely, if $T\ge n$, then for
  every estimator there exists $Q\in\Qcl$ with $\P_Q\bigl(\ell\ge\frac1{10}\sqrt{n/T}\bigr)\ge\frac12$.
  \item \emph{The sample form.} For every law with $\E x = 0$, $\E[xx\T] = I_n$, and $\E\norm{x}^8 < \infty$, the sample
  form $\mhat_4$ satisfies
  $\E\sup_{\norm{u}=1}\bigl(\mhat_4(u) - \mfour(u)\bigr)\ge\frac{n^2}{T} - \sup_{\norm{u}=1}\mfour(u)$. Every law in
  $\Pcl$ or $\Qcl$ satisfies these hypotheses, with $\sup_{\norm{u}=1}\mfour(u)\le\sqrt\mu$ on $\Qcl$ and
  $\le3\sqrt\mu$ on $\Pcl$.
\end{enumerate}
\noindent\emph{Items (iv)--(v): assume $n\ge2$.}
\begin{enumerate}[label=(\roman*), start=4]
  \item \emph{A given basis.} For any basis $V\in\Orth(n)$ fixed in advance, or random and independent of the core
  sample (conditionally on $V$), the oracle inequality of \cref{thm:oracle}(b) holds in the working basis $V$, with zero
  bias when $V\T x$ is sign-symmetric (\cref{thm:oracle}(a)) and linear bias control via \cref{prop:misalign}(b).
  \item \emph{A principal-components basis.} Under the factor model of \cref{thm:pca}---with distinct factor variances
  $\theta_1>\dots>\theta_r>\sigma^2>0$ ($\theta_1>\dots>\theta_n>0$ if $r = n$), $\widehat\Sigma$ independent of the
  estimation sample, and $V$ chosen as a measurable function of $\widehat\Sigma$---both \cref{thm:pca}(a) and~(b) hold,
  and for every realization of $\widehat\Sigma$ the bias satisfies \cref{prop:bulk}(a).
\end{enumerate}
\end{theorem}

\paragraph{Proof sketch.}
Each item specializes a preceding result: (i) applies \cref{thm:known} at $\delta = 1/n$ ($k\le25\log n$,
$36\sqrt2\le51$) together with \cref{thm:lower}; (ii) combines \cref{prop:unknown-upper} at $\delta = e^{-n}$
($112\sqrt2\le159$) with \cref{prop:unknown-lower} ($2c = 1/10$); (iii) specializes \cref{prop:sample}(d) to
$\Sig = I_n$; (iv) combines \cref{thm:oracle,prop:misalign}; and (v) combines \cref{thm:pca,prop:bulk}
(\cref{app:main}).

\paragraph{Why measurable basis selection matters.}
Items~(i)--(iii) establish a clean three-way separation: uniform estimation at rate $\sqrt{\log n/T}$ in polynomial
time with a known basis of sign symmetry, statistical rate $\sqrt{n/T}$ without a basis (via an exponential-time net),
and sample-size requirement $T\asymp n^2$ for the empirical quartic form. Items~(iv)--(v) and \cref{thm:factor-lower}
then chart the intermediate regime where the basis is learned from an independent sample in a factor model.

In item~(v), requiring the eigenbasis $V$ to be a measurable function of $\widehat{\Sigma}$ alone is not a mere
technicality. Whenever $\widehat{\Sigma}$ has a repeated eigenvalue---for example, a degenerate zero eigenspace when the
covariance sample has fewer than $n-1$ observations, or an exact bulk eigenspace---every orthonormal basis of that
eigenspace consists of valid eigenvectors of $\widehat{\Sigma}$. If one were permitted to select among those degenerate
eigenvectors using the estimation sample, independence would fail and the bound could be violated. For instance, with
$r = 1$ and $\widehat{\Sigma} = \Sig$, choosing a bulk eigenvector proportional to $\sum_{j=1}^k P x_{t_j}$ (where $P$
projects onto the bulk and $t_j$ is one observation from block $j$) aligns one bulk direction with every block, driving
$\Bhat_{22}$ to order $\sigma^4 n^2/(k^2 m)$ and exceeding the right-hand side of \cref{thm:pca}(b) for large $n$ at
fixed $\theta/\sigma^2$ and $m$. Fixing a deterministic tie-breaking rule on $\widehat{\Sigma}$ prevents this leakage
and preserves the conditional guarantee.

\section{Numerical illustrations}
\label{sec:experiments}

The simulations below examine how the theoretical mechanisms of \cref{sec:results} manifest in finite samples: the
logarithmic dependence on dimension under a known basis, the linear bias law under basis misalignment, the contrast
between absolute and variance-relative error in factor models, the bias floor induced when bulk rotation invariance
fails, and the $n^2/T$ scaling of the unstructured regime. Experimental grids, distributions, estimators, and seeds were
fixed prior to execution; targeted follow-up diagnostics added to explain observed phenomena are noted explicitly. Two
complementary empirical studies on $49$ daily industry portfolios---an out-of-sample forecasting benchmark and a
stationary resampling experiment with exact ground truth---are reported in \cref{app:realdata} and synthesized in
\cref{sec:discussion}.

\paragraph{Measuring uniform loss in a known basis.}
Because the supremum in \cref{def:loss} cannot be evaluated in closed form, we bracket it from both sides. Writing
$\Delta'_{ab} = (\Bhat_{ab} - B_{ab})/(\lambda_a\lambda_b)$, \cref{thm:known}(b) gives the upper bound
$\overline\ell = 3\max_{a,b}\abs{\Delta'_{ab}}$, while searching the vertices and edges of the simplex followed by
projected gradient ascent yields a lower bound $\underline\ell$. Moreover, since the normalized error equals the
quadratic form $p\T Qp$ on the simplex with $Q_{aa} = \Delta'_{aa}$ and $Q_{ab} = 3\Delta'_{ab}$ ($a\ne b$),
$\max_{a,b}\abs{Q_{ab}}$ provides a tighter upper bound (computed directly from the logged entries of $\Delta'$). On
Gaussian data, the median ratio $\underline\ell/\max_{a,b}\abs{Q_{ab}}$ lies in $0.91$--$1.00$, pinning down the true
uniform loss to within $10\%$ and showing that $\overline\ell$ overstates it by roughly a factor of three. Throughout,
$\Bhat$ denotes the median-of-means estimator of \cref{def:estimator} with $\delta = 0.1$, and $\bar B$ denotes its
plain empirical-mean counterpart.

\subsection{A known basis}

\paragraph{Scaling in $n$ and $T$.}
We consider three sign-symmetric laws with log-spaced variances $\lambda_a = 10^{-2(a-1)/(n-1)}$: independent Gaussian
coordinates ($\mu_8 = 105$), independent standardized $t_{12}$ coordinates ($\mu_8 = 546.875$), and a scale mixture
$y = \sqrt\omega\,g$ with $\omega = 18/\chi^2_{20}$ and $g\sim N(0,\diag(\lambda))$ ($\mu_8 = 227.81$, inducing strong
dependence across squared coordinates). Across six dimensions $n\in\set{25,\dots,800}$ and
$T\in\set{500,2000,8000}$ ($40$ repetitions per cell, $20$ at $n = 800$), $\overline\ell$ never once exceeded the
theoretical bound $6\sqrt{\mu_8/\floor{T/k}}$ of \cref{thm:known}(d) in $660$ runs per law, with maximum ratios
$\overline\ell/\text{bound}$ of $0.29$, $0.235$, and $0.268$ respectively.

\begin{figure}[t]
  \centering
  \begin{subfigure}[t]{0.37\textwidth}
    \centering
    \includegraphics[width=\linewidth]{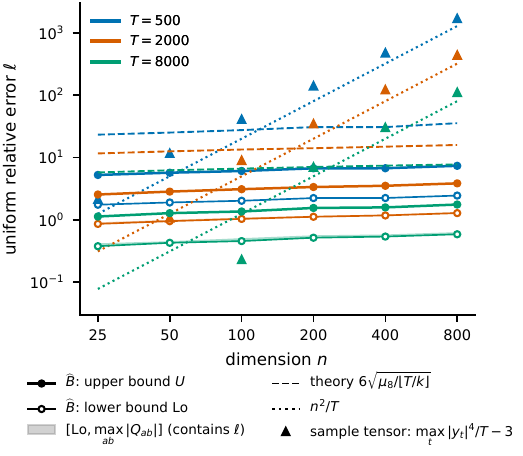}
    \caption{Error against $n$.}
    \label{fig:rate_vs_n}
  \end{subfigure}\qquad
  \begin{subfigure}[t]{0.35\textwidth}
    \centering
    \includegraphics[width=\linewidth]{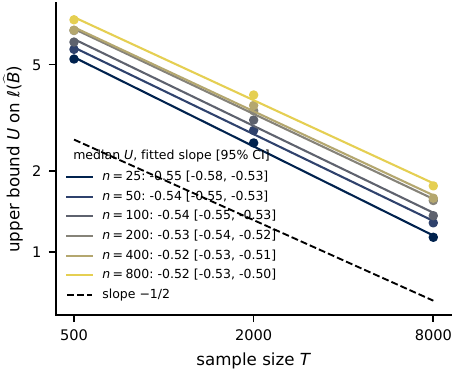}
    \caption{Median $\overline\ell$ against $T$.}
    \label{fig:rate_vs_T}
  \end{subfigure}
  \caption{Known basis, independent Gaussian coordinates, $\delta = 0.1$; medians over $40$ repetitions ($20$ at
  $n = 800$). (a) Filled markers: $\overline\ell$ (``$U$''); open markers: $\underline\ell$ (``Lo''); the grey band
  spans $[\underline\ell,\max_{a,b}\abs{Q_{ab}}]$ and brackets the exact uniform loss; dashed curve: the bound of
  \cref{thm:known}(d); triangles: the self-term $\max_t\norm{y_t}^4/T - 3$ of the sample form (non-positive medians
  omitted); dotted line: $n^2/T$. The even-core error grows only logarithmically in $n$, whereas the sample form tracks
  $n^2/T$. (b) Fitted log-log slopes in $T$ with $95\%$ bootstrap intervals, near $-1/2$ for Gaussian data (for $t_{12}$,
  not shown: $-0.38$ to $-0.42$).}
  \label{fig:rate}
\end{figure}

As predicted by the simplex reduction, the even-core error is nearly insensitive to dimension (\cref{fig:rate_vs_n}):
across all three laws and sample sizes, the log-log slope of median $\overline\ell$ against $n$ lies in $0.065$--$0.123$,
closely tracking the $0.085$--$0.117$ slope of the $\sqrt{\log n}$ bound. By contrast, for the sample quartic form on
identity-covariance Gaussian observations $y_1,\dots,y_T$, the self-term lower bound $\max_t\norm{y_t}^4/T - 3$
(\cref{prop:sample}) reaches medians of $1690$ at $(n,T) = (800,500)$ and $111$ at $(800,8000)$, closely following
$n^2/T = 1280$ and $80$.

In sample size $T$ (\cref{fig:rate_vs_T}), the empirical log-log slope is $-0.52$ to $-0.55$ for Gaussian data, but
shallower for heavier tails: $-0.38$ to $-0.42$ for $t_{12}$ and $-0.43$ to $-0.47$ for the scale mixture. This
flattening arises from finite-sample median bias: because $k = \ceil{8\log(n^2/\delta)}$ produces short blocks ($m$
between $2$ and $10$ in several cells), the lower median of skewed block means of $y_a^4$ systematically underestimates
the mean---for Gaussian data, the median signed diagonal error $\Delta'_{aa}$ is $-1.2$ at $m = 7$ and $-0.15$ at
$m = 114$. Consequently, the constant in \cref{thm:known}(d) is conservative (at least $3.4$ times the largest
$\overline\ell$ and roughly $10$ times the true loss), and under Gaussian tails the plain empirical mean $\bar B$
uniformly outperforms $\Bhat$, with median $\overline\ell$ equal to $0.54$--$0.67$ times that of $\Bhat$. Under $t_{12}$
tails, however, the ranking reverses as dimension grows: the error of $\bar B$ rises with $n$ (slope $0.25$--$0.41$) and
reaches $2.4$ times that of $\Bhat$ at $(n,T) = (800,500)$. A follow-up check with independent Student coordinates
(degrees of freedom in $[9,30]$, plain-mean core, one run per cell) confirms that the worst errors relative to
$\mfour(w)$---smaller than \cref{def:loss} by the coordinate kurtosis $3.2$--$4.2$---occur near single-asset vertices,
taking values $3.1$, $1.9$, $1.2$, and $2.1$ at $T = n$ ($n = 50, 100, 200, 400$) and dropping to $0.29$--$0.45$ at
$T = 16n$.

\paragraph{Tail protection under heavy tails.}
The advantage of median-of-means appears decisively in the upper tail under heavy-tailed distributions. With $n = 100$,
$T\in\set{1000,4000}$, and $200$ repetitions for independent Student $t_9$ ($\mu_8 = 2401$) and symmetrized Pareto
(index $8.5$, $\mu_8 = 5.81$) coordinates, the median, $99$th percentile, and maximum of $\overline\ell$ for $t_9$ at
$T = 1000$ are $8.56$, $9.28$, and $9.59$ for $\Bhat$, compared with $14.3$, $135$, and $173$ for $\bar B$. While
$\Bhat$ never violated the bound of \cref{thm:known}(d), $\bar B$ exceeded it in $2.5\%$ of runs in that cell (and in
$0.5\%$ and $1.5\%$ of runs in two others). Even here, the level of $\Bhat$ is driven primarily by its downward median
bias (median diagonal error $-2.2$ at $m = 10$, versus $-0.02$ for $\bar B$), underscoring the classical trade-off
between tail robustness and bias at small block sizes.

\subsection{A misaligned basis}

To test the linear misalignment law of \cref{prop:misalign}(b), let $x = Uy$ have independent unit-variance coordinates
whose excess kurtoses cycle through $-2, 0, 1.2$ ($M_4 = 4.2$), and let $V$ rotate $U$ by angle $\phi$ inside each
coordinate pair $(1,2), (3,4), \dots$, for $n\in\set{6,20}$ across $\phi = 0$ and $24$ log-spaced angles in
$[10^{-3},\pi/4]$. Evaluating the exact population odd-part bias and maximizing over $\Sphere$ via multistart L-BFGS
yields a sharp linear dependence on $\phi$: the log-log slope on $[10^{-3}, 0.05]$ is $0.9997$ with leading coefficient
$3.29$, identical at $n = 6$ and $n = 20$. Since $\dist(V,U) = 2\sin(\phi/2)$, the ratio of the true bias to the upper
bound $8M_4\dist(V,U)$ peaks at $0.098$, confirming that the linear scaling in \cref{prop:misalign}(b) is exact while
its constant is conservative by roughly an order of magnitude.

\subsection{A learned basis in factor models}
\label{sec:exp-learned}

\paragraph{Experimental design.}
We next compare the split PCA procedure of \cref{thm:pca} against empirical variants inspired by
\citet{ruelloux2026nonlinear}, both inside the rotation-invariant bulk regime of \cref{thm:pca} and outside it. Set
$n = 50$, $r = 3$, and $x = Uy$ for a fixed Haar-random orthogonal matrix $U$. The three factors are
$y_a = \sqrt{\theta_a}\,s_a$ with variances $\theta = (40,20,10)$ and $s_a$ standardized Student $t_9$ (excess kurtosis
$1.2$). The $47$ bulk coordinates $y_4,\dots,y_{50}$ are i.i.d.\ $N(0,1)$ in \emph{model~M1} (rotation-invariant bulk,
satisfying \cref{thm:pca}) and i.i.d.\ standardized $t_9$ in \emph{model~M2} (independent heavy-tailed idiosyncratic
noise, breaking rotational invariance). We run $30$ repetitions at total sample sizes
$T_{\mathrm{tot}}\in\set{800,3200,12800}$.

\paragraph{Estimators and evaluation metrics.}
Unless noted otherwise, even cores are estimated by plain empirical means. We evaluate eight procedures:
\emph{Oracle} (true basis $U$, core from the second half of the sample);
\emph{PCA split} (eigenbasis of the uncentred sample second-moment matrix from the first half, core from the second);
\emph{PCA split, MoM} (the same with the median-of-means core of \cref{def:estimator}, $\delta = 0.1$, $k = 82$, block
lengths $m = 4, 19, 78$);
\emph{Tensor split} (eigenbasis of the sample Gram matrix $\G(\Khat)$ from the first half, core from the second);
\emph{Cross-validated} (ten random $65/35$ splits with PCA basis on $65\%$ and core on $35\%$, averaging the ten cores
and attaching the result to the full-sample PCA basis);
\emph{Cross-validated, tensor} (the same scheme with uncentred sample Gram bases);
\emph{Uncalibrated} (PCA basis and core from the full sample); and
\emph{Raw} (the sample quartic form $\frac1{T_{\mathrm{tot}}}\sum_t\inner{w}{x_t}^4$).
We also evaluate the exact population bias $\sup_w\abs{\mfour(w) - m^{B^V}(V\T w)}$ of the realized PCA-split basis.

\begin{figure}[t]
  \centering
  \includegraphics[width=0.8\textwidth]{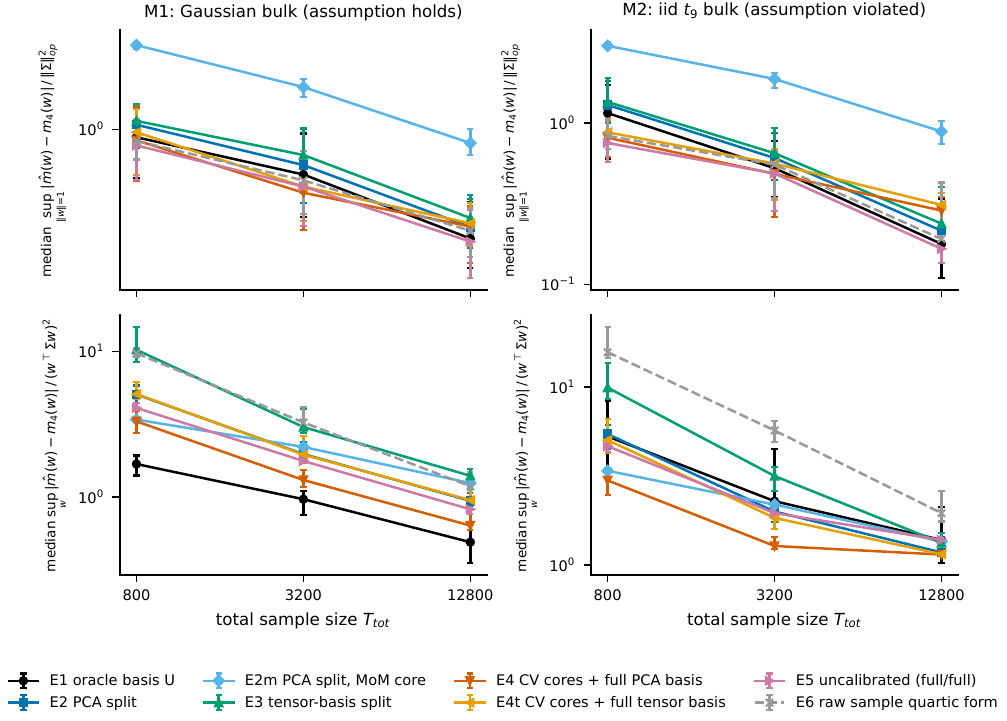}
  \caption{Learned-basis estimators (E1 oracle basis; E2 PCA split; E2m PCA split with median-of-means core; E3 tensor
  split; E4 cross-validated; E4t cross-validated with tensor bases; E5 uncalibrated; E6 raw sample form). Medians and
  interquartile ranges over $30$ repetitions against $T_{\mathrm{tot}}$; top: absolute loss (normalization of
  \cref{thm:pca}(b)); bottom: relative loss; left: model~M1 (Gaussian bulk); right: model~M2 (i.i.d.\ $t_9$ bulk).}
  \label{fig:learned_arms}
\end{figure}

Each estimator is scored under both the \emph{absolute} normalization
$\sup_{\norm{w}=1}\abs{\mhat(w) - \mfour(w)}/\opnorm{\Sig}^2$ ($\opnorm{\Sig} = 40$, matching \cref{thm:pca}(b)) and
the \emph{relative} normalization $\sup_{w\ne0}\abs{\mhat(w) - \mfour(w)}/(w\T\Sig w)^2$ (matching \cref{def:loss} and
\cref{rem:relative}). Suprema are computed by multistart L-BFGS initialized from the columns of $U$ and the working
basis, the ten largest observations (plus $\Sig\inv$ times these for the relative loss), and $30$ shared random
directions for both signs of the error; each reported figure is thus an accurate lower bound on the true supremum.
\Cref{tab:arms,fig:learned_arms} report medians across the $30$ repetitions.

\begin{table}[t]
\centering
\footnotesize
\renewcommand{\arraystretch}{1.15}
\begin{tabular}{@{}lcccccc@{}}
\toprule
 & \multicolumn{3}{c}{M1: Gaussian bulk} & \multicolumn{3}{c}{M2: i.i.d.\ $t_9$ bulk} \\
\cmidrule(lr){2-4}\cmidrule(l){5-7}
$T_{\mathrm{tot}}$ & $800$ & $3200$ & $12800$ & $800$ & $3200$ & $12800$ \\
\midrule
Oracle basis            & 0.90 / 1.69 & 0.54 / 0.97 & 0.23 / 0.49 & 1.15 / 5.30 & 0.53 / 2.29 & 0.18 / 1.39 \\
PCA split               & 1.07 / 5.07 & 0.62 / 1.97 & 0.26 / 0.94 & 1.29 / 5.46 & 0.61 / 2.00 & 0.22 / 1.18 \\
PCA split, MoM          & 3.17 / 3.41 & 1.79 / 2.21 & 0.83 / 1.25 & 3.01 / 3.40 & 1.87 / 2.19 & 0.89 / 1.36 \\
Tensor split            & 1.13 / 10.3 & 0.71 / 3.03 & 0.30 / 1.40 & 1.35 / 9.96 & 0.65 / 3.17 & 0.24 / 1.34 \\
Cross-validated         & 0.86 / 3.31 & 0.42 / 1.31 & 0.27 / 0.64 & 0.81 / 3.00 & 0.48 / 1.28 & 0.29 / 1.15 \\
Cross-validated, tensor & 0.96 / 5.11 & 0.46 / 1.96 & 0.28 / 0.95 & 0.88 / 5.05 & 0.56 / 1.85 & 0.31 / 1.15 \\
Uncalibrated            & 0.81 / 4.10 & 0.46 / 1.77 & 0.22 / 0.82 & 0.75 / 4.66 & 0.49 / 1.96 & 0.17 / 1.39 \\
Raw sample form         & 0.86 / 9.73 & 0.50 / 3.26 & 0.25 / 1.19 & 0.83 / 15.7 & 0.55 / 5.72 & 0.19 / 1.96 \\
\midrule
Bias of PCA-split basis & 0.43 / 4.30 & 0.20 / 1.75 & 0.11 / 0.79 & 0.39 / 4.39 & 0.21 / 1.71 & 0.10 / 1.14 \\
\bottomrule
\end{tabular}
\caption{Learned-basis estimators in a three-factor model ($n = 50$, $t_9$ factors with variances $(40,20,10)$): medians
over $30$ repetitions of absolute loss / relative loss (each found by multistart local search). Last row: exact
population odd-part bias of the realized PCA-split basis in the same two normalizations.}
\label{tab:arms}
\end{table}

\paragraph{Absolute versus relative normalization.}
The two normalizations expose completely different facets of the problem. In the \emph{absolute} normalization of
\cref{thm:pca}(b), the supremum is dominated by the three high-variance factor directions, where every estimator faces
the same heavy-tailed $t_9$ fourth-moment noise. Consequently, at $n = 50$ the raw sample form matches or slightly
outperforms the plain-mean even-core estimators (remaining within $10\%$ of PCA split in every cell). Likewise,
sacrificing half of the sample to split basis and core is penalized relative to using the full sample: the uncalibrated
estimator achieves median absolute loss at or below PCA split in every cell, while cross-validation tracks the
uncalibrated estimator closely (median paired ratio $0.98$--$1.27$, winning in $33$--$53\%$ of runs). Short-block
median-of-means ($k = 82$) suffers $2.4$--$3.5\times$ larger absolute error due to its downward bias, and tensor bases
stay within $5$--$10\%$ of PCA bases.

In the \emph{variance-relative} normalization---which weights bulk and single-asset portfolios equally with factor
portfolios---the picture reverses cleanly, and even-core regularization pays off substantially. Cross-validated PCA
achieves the lowest median error of all non-oracle estimators in every cell (tying its tensor variant in M2 at
$T_{\mathrm{tot}} = 12800$), reducing error by $29$--$42\%$ relative to single-split PCA (median paired ratio
$0.58$--$0.71$; $0.975$ in M2 at $12800$) and by $17$--$33\%$ relative to the uncalibrated estimator (paired ratio
$0.67$--$0.83$, winning in $77$--$97\%$ of runs). The raw sample form suffers the worst relative loss in four of the six
cells (exceeded in M1 only by tensor split at $800$, and by tensor split and MoM at $12800$). Here PCA bases clearly
outperform tensor bases, whose factor eigenvectors are roughly $1.5$ times more misaligned (paired error ratio
$1.46$--$1.88$ across M1 and M2 up to $3200$, and $1.12$ in M2 at $12800$). Across the oracle and PCA-split estimators,
the median relative loss exceeds the absolute loss by a factor of $1.6$--$7.8$, illustrating concretely the separation
between normalizations highlighted in \cref{rem:relative}. (In an earlier run in M1 at $T_{\mathrm{tot}} = 400, 1600,
6400$ using the median-of-means core for both PCA split and oracle, relative losses were $3.88, 2.77, 1.63$ versus
$3.82, 2.59, 1.46$: once downward median bias dominates, the learned basis sits within $12\%$ of the oracle.)

\paragraph{Breaking bulk rotation invariance.}
Comparing M1 and M2 illustrates the geometric role of \cref{prop:bulk} with striking clarity. Replacing the Gaussian
bulk by i.i.d.\ $t_9$ coordinates barely moves the absolute loss, whose medians stay within each other's interquartile
ranges. In the relative loss, however, M2 hits a sharp floor: at $T_{\mathrm{tot}} = 12800$ every even-core estimator
(including the oracle) clusters between $1.15$ and $1.39$, and the population bias of the PCA-split basis stalls at
$1.14$ in M2 while decaying steadily in M1 ($4.30 \to 1.75 \to 0.79$). A direct follow-up computation confirms the
mechanism: combining the exact three factor directions with a Haar-random orthogonal basis of the $47$-dimensional bulk
(five draws) and the exact population core produces a bias of $1.125$ in relative loss ($7.0\cdot10^{-4}$ in absolute
loss) in M2, versus zero in M1. Because the bulk covariance eigenspace is degenerate, PCA cannot pin down the bulk
coordinates; the rotation-invariance hypothesis of \cref{prop:bulk,thm:pca} is invisible on the absolute scale yet
decisive for bulk portfolios on the relative scale.

\subsection{The unstructured regime}

\paragraph{Sample-form scaling and the Frobenius crossover.}
For identity-covariance Gaussian and Rademacher data across $n\in\set{50,100,200,400}$ and $T\in\set{n,2n,4n,8n}$ ($10$
repetitions), a free power-law fit $e_T\approx c\,n^aT^{-b}$ to the uniform error of $\mhat_4$ gives
$a = 1.680\ [1.658,1.702]$ and $b = 0.924\ [0.907,0.943]$ (Gaussian). More revealingly, the normalized ratio
$e_TT/n^2$ equals $2.25, 1.88, 1.67, 1.47$ at $T = n$---matching the self-term $\max_t\norm{z_t}^4/T$ to three
significant digits---and lies in $1.005$--$1.29$ for Rademacher data, confirming that the $n^2/T$ self-term dominates
with a prefactor drifting slowly toward $1$.

By \cref{prop:sample}(a)--(b), the sample tensor has larger Frobenius risk than the zero tensor whenever
$T < T^* = (\E\norm{x}^8 - \fnorm{\K}^2)/\fnorm{\K}^2$. Under isotropic Gaussian data ($\Sig = I_n$),
$T^* = 1007, 3674, 14007$ at $n = 50, 100, 200$ (close to $n^2/3$). Introducing a pervasive market mode (equicorrelation
$0.3$) collapses this crossover to $T^* = 40.7, 43.2, 44.6$, nearly independent of $n$. Thus, in factor-structured
financial returns, the fact that the sample tensor underperforms the zero forecast in out-of-sample Frobenius error
\citep{ruelloux2026nonlinear} is driven primarily by heavy tails and noisy out-of-sample realization targets rather than
by the isotropic $n^2/3$ crossover alone.

\paragraph{Detecting a hidden kurtosis direction and the Gram diagonal bias.}
Planting a single direction $u$ with excess kurtosis $3$ in standard Gaussian noise and testing with the spectral
statistic $\max\abs{\mathrm{eig}(N)}$, $N = T\inv\sum_t(\norm{z_t}^2 - n - 2)z_tz_t\T$ ($200$ planted and $200$ null
trials per cell), yields ROC-AUC at most $0.59$ for $T\le 0.25n^2$, rising to $0.88, 0.97, 1.00$ at $T = n^2$
($n = 40, 80, 160$), whereas along $T = cn^{1.5}$ the AUC never exceeds $0.60$ up to $c = 2$ (the $0.75$-AUC crossing
occurs at $c^* = 0.67, 0.54, 0.42$ for $n = 40, 80, 160$). By contrast, when $u$ is known, the oracle projection
$u\T Nu$ already reaches AUC $\ge 0.84$ at $T = 0.05n^2$, echoing the detection threshold of \cref{prop:lowdegree}.
Finally, in a three-spike simulation at $T = 2n$, the leading eigenvectors of the sample Gram matrix $\G(\Khat)$ have
subspace overlap $0.978$--$0.998$ with the diagonal matrix $T^{-2}\sum_t\norm{x_t}^6 x_tx_t\T$ of \cref{prop:gram}(a),
versus only $0.16$--$0.58$ with the sample covariance---directly confirming that the $O(1/T)$ diagonal self-terms can
govern the empirical HOSVD basis in short samples.

\section{Discussion and open problems}
\label{sec:discussion}

\paragraph{Theory meets practice: even-core estimators on synthetic and real data.}
Our theoretical analysis isolates why even-core projection works in high dimensions: in a basis of sign symmetry, the
simplex reduction collapses an $n^4$-entry tensor problem into $n^2$ scalar averages, cutting sample complexity from
$T\asymp n^2$ to $T\asymp\mu\log n$ in polynomial time; and in a factor model with a rotation-invariant bulk, only the
$r$ factor directions need to be recovered. At the same time, both our theorems and our experiments clarify the gap
between our single-split PCA model and the multi-split cross-validated HOSVD estimator of
\citet{ruelloux2026nonlinear}, whose ablation ($3.048 \to 2.961 \to 1.685 \to 0.783$) aligns qualitatively with our
sign-symmetrization identity (\cref{prop:misalign}(a)): without sample splitting, the plain-mean even core merely
averages the empirical quartic form over coordinate sign flips.

Three practical lessons emerge from the synthetic experiments (\cref{sec:experiments}). First, while block
median-of-means with $k = \ceil{8\log(n^2/\delta)}$ secures sub-Gaussian tails under only eight finite moments, its
short blocks bias the lower median downward on skewed fourth powers; in light-tailed regimes the plain empirical mean is
more accurate, whereas median-of-means pays off sharply in the upper tail under heavy-tailed distributions ($t_9$,
Pareto). Second, although an independent sample split cleanly decouples basis error from core estimation in the proof of
\cref{thm:pca}, full-sample cross-validation reclaims statistical efficiency in moderate samples, achieving the best
variance-relative accuracy across all non-oracle methods with PCA bases (while outperforming the tensor-basis variant).
Third, the benefit of even-core regularization over the raw sample form appears predominantly in the variance-relative
loss rather than on the operator-norm scale $\opnorm{\Sig}^2\norm{w}^4$, which is dominated by factor noise.

The two empirical studies on $49$ daily industry portfolios (\cref{app:realdata}) bring an even sharper lens to
financial practice. In rolling out-of-sample forecasting (\cref{sec:realdata}), volatility non-stationarity dominates
the error at long windows ($T_{\mathrm{in}} = 2000$ days): unshrunk fourth-moment estimators overpredict sharply after
crisis windows (Spearman rank correlation $-0.64$ to $-0.72$ with the out-of-sample variance ratio), leaving a simple
Gaussian plug-in $3(w\T Sw)^2$ and a one-parameter elliptical benchmark $\hat\kappa(w\T Sw)^2$ at least as accurate as
even-core estimators on long-only portfolios and in the tensor metric, while the even core improves consistently over
the raw sample form mainly on the worst single industry. Removing non-stationarity by i.i.d.\ resampling from the
empirical return law (raw $P_A$ and volatility-normalized $P_B$, \cref{sec:resampled}) isolates pure estimation error
against an exact ground truth. There, the population even-core bias floor is small in the tensor metric ($0.022$--$0.026$
for PCA, $2.5\cdot10^{-4}$--$1.1\cdot10^{-3}$ for tensor) and on long-only portfolios ($0.030$--$0.031$), yet exceeds
$0.53$--$0.76$ on the worst single industry. Because extreme tail days dominate fourth moments (the ten largest days
carry $41\%$--$56\%$ of the equal-weight portfolio's fourth moment, with October~19, 1987 alone accounting for
$17\%$--$27\%$), the parsimonious one-parameter elliptical benchmark beats cross-validated even-core estimators at
$T\le 1000$, and cross-validation overtakes it only at $T = 16000$---where the raw sample form also catches up.
Effective cokurtosis estimation on financial returns therefore requires confronting non-stationarity and extreme-day
concentration alongside dimensionality.

\paragraph{Scope of the theory.}
Five structural boundaries define the reach of our guarantees. First, the theorems characterize minimax scaling in
$(n,T,\mu,r,g)$ rather than tight finite-sample error bars; their constants are analytical rather than calibrated for
$T\approx n$. Second, the learned-basis guarantee (\cref{thm:pca}) requires an independent sample split and a measurable
selection of the eigenbasis $V$ from $\widehat{\Sigma}$ alone (\cref{sec:map}), and is stated on the operator-norm scale
$\opnorm{\Sig}^2\norm{w}^4$ rather than the variance-relative scale $(w\T\Sig w)^2$, where spiked covariances introduce
the condition-number factor $(\theta_1/\sigma^2)^2$ (\cref{rem:relative}). Third, bulk-invariance relies on rotational
symmetry of the bulk distribution rather than merely equal variances, excluding independent heavy-tailed idiosyncratic
noise (\cref{prop:bulk}, model~M2). Fourth, our upper bounds assume i.i.d.\ sampling with eight finite moments, while
our known-basis lower bounds (\cref{thm:lower,thm:lower-mu}) apply to deterministic estimators in high probability, with
the $\sqrt\mu$ factor established for $T\ge\mu\log n$. Fifth, \cref{thm:factor-lower} uses Gaussian one-factor
instances, leaving the necessity of the factor eigengap $1/g$ in non-Gaussian factor models unresolved.

\paragraph{Open problems.}
Our findings point to six natural directions for further work:
\begin{enumerate}[label=(\arabic*),itemsep=2pt]
  \item \emph{The computational--statistical barrier without structure.} Does polynomial-time uniform estimation of the
  fourth-moment form $\mfour$ without basis structure require $T\asymp n^2$, matching Conjecture~2 of
  \citet{tang2026cumulant} for the fourth-cumulant tensor?
  \item \emph{Cross-validated and HOSVD tensor bases.} Can one establish finite-sample misalignment bounds for the
  mode-$1$ Gram matrix $\G(\Khat)$ and its unbiased $U$-statistic $\widetilde{\G}$ (\cref{prop:gram}), and analyze the
  multi-split cross-validation and full-sample basis reattachment scheme used in practice?
  \item \emph{Variance-relative learned-basis rates and eigengap necessity.} Is there a learned-basis guarantee relative
  to $\Var(\inner{w}{x})^2$ that remains informative for bulk portfolios under a spiked covariance? And in non-Gaussian
  factor models---where the problem is no longer covariance estimation in disguise---is the eigengap factor $1/g$ of
  \cref{thm:pca} information-theoretically necessary, or an artefact of PCA?
  \item \emph{Beyond rotation-invariant bulks and sign symmetry.} What structural classes and bias bounds govern factor
  models with independent heavy-tailed idiosyncratic noise? More broadly, because sign symmetry annihilates all odd
  moments, what analogous symmetries render third-order coskewness tensors learnable at logarithmic sample complexity?
  \item \emph{Sharper rates, weaker moments, and heavy-tailed covariance inputs.} Does $\sqrt{\mu\log n/T}$ remain the
  minimax rate in the intermediate regime $\log n\lesssim T < \mu\log n$, and can the upper bounds be sharpened in
  constants, confidence level $\delta$, expected loss, and moment assumptions (fewer than eight moments), paired with
  heavy-tailed operator-norm covariance estimators feeding \cref{thm:pca}?
  \item \emph{Non-stationarity and single-stock universes.} How should fourth-moment estimators adapt to time-varying
  volatility regimes and extreme-day clustering, and how does the empirical trade-off between elliptical shrinkage and
  even-core regularization shift on single-stock panels with heavier idiosyncratic tails than industry portfolios?
  Learning-based approaches to equity forecasting and long-short trading \citep{li2025transformer,li2026learnable}
  confront the same noisy, non-stationary return dynamics, which suggests evaluating fourth-moment estimators as risk
  inputs within such pipelines.
\end{enumerate}

\setlength{\bibsep}{0.5pt plus 0.5pt}   
\bibliographystyle{plainnat}
\bibliography{refs}

\clearpage
\appendix
\crefalias{section}{appendix}
\crefalias{subsection}{appendix}
\section{Proofs of the main results}
\label{app:proofs}

This appendix contains the complete proofs of the results of \cref{sec:results}; each subsection proves one result.
The results without a basis are stated and proved in \cref{app:nobasis}.


\subsection{Proof of \cref{thm:known}}\label{app:L03}

Recall that $\lambda_a = \E y_a^2$, $\mu_8 = \max_a \E y_a^8/\lambda_a^4$, $B_{ab} = \E[y_a^2 y_b^2]$ and
$s(v) = \sum_a \lambda_a v_a^2$.

\begin{proof}
\smallskip\noindent\textbf{Integrability.}
Note first that $\E y_a^4 \le (\E y_a^8)^{1/2} \le \mu_8^{1/2}\lambda_a^2 < \infty$ and, by the
Cauchy--Schwarz inequality, $B_{ab} \le (\E y_a^4\,\E y_b^4)^{1/2} < \infty$ and
\[
  \E[y_a^4 y_b^4] \le (\E y_a^8\, \E y_b^8)^{1/2} \le \mu_8 \lambda_a^2\lambda_b^2 .
\]

\smallskip\noindent\textbf{Part (a).}
We have $(\inner{v}{y})^4 = \sum_{a,b,c,d} v_a v_b v_c v_d\, y_a y_b y_c y_d$, a finite sum of integrable terms
($\abs{y_a y_b y_c y_d} \le (y_a^4 + y_b^4 + y_c^4 + y_d^4)/4$). If some index value $e$ occurs an odd number
of times in $(a,b,c,d)$, flipping the sign of coordinate $e$ leaves the law of $y$ unchanged and changes the sign
of $y_a y_b y_c y_d$, so $\E[y_a y_b y_c y_d] = 0$. The remaining tuples are of two kinds: $(a,a,a,a)$,
contributing $\sum_a B_{aa} v_a^4$; and tuples taking exactly two distinct values $a \ne b$, each twice. For an
unordered pair $\{a,b\}$ there are $\binom{4}{2} = 6$ such ordered tuples, each contributing
$B_{ab} v_a^2 v_b^2$, so this kind contributes
\[
  6\sum_{a<b} B_{ab} v_a^2 v_b^2 = 3\sum_{a\ne b} B_{ab} v_a^2 v_b^2 .
\]
Hence $\E(\inner{v}{y})^4 = m^{B}(v)$. In the same way, $\E[y_a] = 0$ and $\E[y_a y_b] = 0$ for $a \ne b$ (flip
coordinate $a$), so $\E\inner{v}{y} = 0$ and $\Var(\inner{v}{y}) = \E(\inner{v}{y})^2 = \sum_a \lambda_a v_a^2 = s(v)$.

\smallskip\noindent\textbf{Part (b).}
Let $\Delta = B' - B''$ and $\eps = \max_{a,b} \abs{\Delta_{ab}}/(\lambda_a\lambda_b)$, so
$\abs{\Delta_{ab}} \le \eps\lambda_a\lambda_b$. The form $m^{B'}$ is linear in $B'$, hence
\[
  m^{B'}(v) - m^{B''}(v) = 3\sum_{a\ne b}\Delta_{ab} v_a^2 v_b^2 + \sum_a \Delta_{aa} v_a^4 .
\]
With $q_a = \lambda_a v_a^2 \ge 0$ (so that $\sum_a q_a = s(v)$),
\[
  \abs{m^{B'}(v) - m^{B''}(v)}
  \le \eps\Bigl(3\sum_{a\ne b} q_a q_b + \sum_a q_a^2\Bigr)
  \le 3\eps\Bigl(\sum_{a\ne b} q_a q_b + \sum_a q_a^2\Bigr)
  = 3\eps\, s(v)^2 .
\]
Dividing by $s(v)^2 > 0$ gives (b).

\smallskip\noindent\textbf{Part (c).}
Fix a pair $a \le b$ and put $W_t = y_{ta}^2 y_{tb}^2$. Then $\E W_t = B_{ab}$ and
\[
  \Var(W_t) \le \E W_t^2 = \E[y_a^4 y_b^4] \le \sigma^2 \defeq \mu_8 \lambda_a^2\lambda_b^2 .
\]
The block means $Z_j = \frac1m\sum_{t\in I_j} W_t$ ($j = 1,\dots,k$) are independent (disjoint blocks of
independent observations), with mean $B_{ab}$ and variance at most $\sigma^2/m$. Let $r = 2\sigma/\sqrt{m}$. By
Chebyshev's inequality,
\[
  p_j \defeq \P\bigl(\abs{Z_j - B_{ab}} > r\bigr) \le \frac{\sigma^2/m}{r^2} = \frac14 .
\]
Let $M = Z_{(\ceil{k/2})}$ be the lower median of $Z_1,\dots,Z_k$ (a measurable function of the sample): at
least $k - \ceil{k/2} + 1 \ge k/2$ of the $Z_j$ are $\ge M$ and at least $\ceil{k/2} \ge k/2$ are $\le M$. If
$M > B_{ab} + r$, at least $k/2$ of the $Z_j$ exceed $B_{ab} + r$; if $M < B_{ab} - r$, at least $k/2$ are below
$B_{ab} - r$. So $\{\abs{M - B_{ab}} > r\}$ is contained in $\{N \ge k/2\}$, where
$N = \#\{j : \abs{Z_j - B_{ab}} > r\}$ is a sum of $k$ independent indicator variables with
$\E N = \sum_j p_j \le k/4$. By Hoeffding's inequality for sums of independent $[0,1]$-valued variables
(\citealp{hoeffding1963}; see also \citealp[Lemma~2.8]{tsybakov2009}),
\[
  \P(N \ge k/2) \le \P(N - \E N \ge k/4) \le \exp\bigl(-2(k/4)^2/k\bigr) = \exp(-k/8).
\]
Thus $\P\bigl(\abs{\Bhat_{ab} - B_{ab}} > 2\sigma/\sqrt{m}\bigr) \le e^{-k/8}$, that is, the normalized error
$\abs{\Bhat_{ab} - B_{ab}}/(\lambda_a\lambda_b)$ exceeds $2\sqrt{\mu_8/m}$ with probability at most $e^{-k/8}$.
There are $n(n+1)/2 \le n^2$ pairs $a \le b$, and $\Bhat_{ba} = \Bhat_{ab}$, $B_{ba} = B_{ab}$; by the union
bound the maximum over all $(a,b)$ exceeds $2\sqrt{\mu_8/m}$ with probability at most
$n^2 e^{-k/8} \le \delta$, since $k \ge 8\log(n^2/\delta)$.

\smallskip\noindent\textbf{Part (d).}
On the event of (c), apply (b) with $B' = \Bhat$, $B'' = B$: the supremum is at most
$3\cdot 2\sqrt{\mu_8/m} = 6\sqrt{\mu_8/\floor{T/k}}$. For the second inequality: $T \ge k$ gives
$\floor{T/k} \ge T/(2k)$ (since $\floor{z} \ge z/2$ for $z \ge 1$). Also
\[
  k \le 8\log(n^2/\delta) + 1 = 16\log n + 8\log(1/\delta) + 1 \le 16\log(n/\delta) + 1 \le 18\log(n/\delta),
\]
because $n \ge 2$ and $\delta < 1$ give $\log(n/\delta) > \log 2 > 1/2$. Hence
\[
  \frac{\mu_8}{\floor{T/k}} \le \frac{2k\mu_8}{T} \le \frac{36\,\mu_8\log(n/\delta)}{T}
  \quad\text{and}\quad
  6\sqrt{\frac{\mu_8}{\floor{T/k}}} \le 36\sqrt{\frac{\mu_8\log(n/\delta)}{T}} .
\]
\emph{Computation.} Forming the $k$ block means of all $n^2$ products costs $O(n^2 T)$ operations; a median of
$k$ numbers costs $O(k)$ by linear-time selection (or $O(k\log k)$ by sorting), for $n^2$ entries, and
$k \le T$. The construction of $\Bhat$ uses only the sample and $(n,\delta)$. If $y$ is sign-symmetric, (a)
identifies $m^{B}(v)$ with $\E(\inner{v}{y})^4$ and $s(v)$ with $\Var(\inner{v}{y})$, which gives the last
sentence of (d).
\end{proof}

\subsection{Proof of \cref{thm:lower}}\label{app:L04}

\smallskip\noindent\textbf{Conventions.}
$\log$ is the natural logarithm. $\varphi(t) = (2\pi)^{-1/2}e^{-t^2/2}$; $g$ denotes a $N(0,1)$ variable, with
$\E g^{2k} = (2k-1)!!$, i.e.\ $\E g^0, \E g^2, \dots, \E g^{12} = 1, 1, 3, 15, 105, 945, 10395$, and odd moments
$0$. For a law $P$ on $\R^n$ we write $m_{4,P}(v) = \E_P(\inner{v}{y})^4$. For laws $P \ll Q$,
$\KL(P\,\|\,Q) = \int \log(dP/dQ)\,dP$ and $\chi^2(P\,\|\,Q) = \int (dP/dQ - 1)^2\,dQ$. For $p,q\in[0,1]$,
$\mathrm{kl}(p\,\|\,q) = p\log(p/q) + (1-p)\log\bigl((1-p)/(1-q)\bigr)$ (with the conventions
$0\log 0 = 0\log(0/0) = 0$).

\smallskip\noindent\textbf{Measurability.}
We read ``estimator'' as in the statement: for every $P \in \Pcl$ the loss
$L_P(Y) \defeq \sup_{\norm{v}=1}\abs{\mhat(v) - m_{4,P}(v)}$ is a Borel function of the sample
$Y = (y_1,\dots,y_T)$. This is exactly what is needed for the displayed probability and expectation to be
defined; it holds, e.g., when $\mhat$ takes values in $C(\Sphere)$ and is Borel for the sup-norm.

\begin{proof}
\smallskip\noindent\textbf{Step 1 (Fano's inequality, in the form used).}
\emph{Let $M \ge 2$, let $P_1,\dots,P_M$ and $Q$ be probability measures on a measurable space, and let $\psi$
be a measurable map into $\{1,\dots,M\}$. Then}
\begin{equation*}
  \frac1M\sum_j P_j(\psi \ne j) \ge 1 - \frac{\frac1M\sum_j \KL(P_j\,\|\,Q) + \log 2}{\log M}.
\end{equation*}
This is the classical Fano inequality \citep[Sec.~2.10]{cover2006}
$\frac1M\sum_j P_j(\psi\ne j) \ge 1 - (I(J;X) + \log 2)/\log M$ ($J$ uniform on $\{1,\dots,M\}$,
$X \mid J = j \sim P_j$) combined with
$I(J;X) = \frac1M\sum_j \KL(P_j\,\|\,\bar P) \le \frac1M\sum_j\KL(P_j\,\|\,Q)$, where
$\bar P = \frac1M\sum_j P_j$. For self-containedness we prove the displayed form directly. If some
$\KL(P_j\,\|\,Q) = \infty$ there is nothing to prove; otherwise $P_j \ll Q$. Let $f_j = dP_j/dQ$,
$A_j = \{\psi = j\}$ (disjoint, measurable), $p_j = P_j(A_j)$, $q_j = Q(A_j)$, so that $\sum_j q_j \le 1$.

(i) $\KL(P_j\,\|\,Q) \ge \mathrm{kl}(p_j\,\|\,q_j)$. For a measurable $B$ with $Q(B) > 0$, Jensen's inequality for
the convex function $t\log t$ under the probability $Q(\cdot\mid B)$ gives
\[
  \int_B f_j\log f_j\,dQ \ge Q(B)\,\frac{P_j(B)}{Q(B)}\log\frac{P_j(B)}{Q(B)} = P_j(B)\log\frac{P_j(B)}{Q(B)};
\]
if $Q(B) = 0$ then $P_j(B) = 0$ and both sides are $0$. (Since $f_j\log f_j \ge -1/e$, the integrals over $B$ and
$B^c$ are well defined and sum to $\KL(P_j\,\|\,Q) < \infty$.) Add the cases $B = A_j$ and $B = A_j^c$.

(ii) $\frac1M\sum_j\mathrm{kl}(p_j\,\|\,q_j) \ge \mathrm{kl}(\bar p\,\|\,\bar q)$, where
$\bar p = \frac1M\sum_j p_j$ and $\bar q = \frac1M\sum_j q_j$: apply the log-sum inequality
$\sum_j a_j\log(a_j/b_j) \ge (\sum_j a_j)\log(\sum_j a_j/\sum_j b_j)$ ($a_j, b_j \ge 0$;
\citealp[Sec.~2.7]{cover2006}) once to $(p_j, q_j)$ and once to $(1-p_j, 1-q_j)$, and divide by $M$.

(iii) $\bar q \le 1/M \le 1/2$. If $\bar q = 0$ then all $q_j = 0$, hence (absolute continuity) all $p_j = 0$ and
$\bar p = 0$, and the claim holds. Otherwise
\begin{align*}
  \mathrm{kl}(\bar p\,\|\,\bar q)
  &= \bar p\log(1/\bar q) + (1-\bar p)\log\bigl(1/(1-\bar q)\bigr)
     + \bigl[\bar p\log\bar p + (1-\bar p)\log(1-\bar p)\bigr] \\
  &\ge \bar p\log M + 0 - \log 2,
\end{align*}
since $\log(1/(1-\bar q)) \ge 0$ and the binary entropy is at most $\log 2$.
Combining (i)--(iii), $\bar p\log M \le \frac1M\sum_j\KL(P_j\,\|\,Q) + \log 2$, and
$\frac1M\sum_j P_j(\psi\ne j) = 1 - \bar p$.

\smallskip\noindent\textbf{Step 2 (perturbed density).}
Fix $d \in (0,2]$ and put $\He_4(t) = t^4 - 6t^2 + 3$, $p_d(t) = \varphi(t)\bigl(1 + (d/24)\He_4(t)\bigr)$. The
derivative of $\He_4$ is $4t(t^2-3)$, so $\He_4$ attains its minimum $-6$ at $t^2 = 3$ ($\He_4 \to +\infty$ as
$\abs{t}\to\infty$); hence $1 + (d/24)\He_4 \ge 1 - d/4 \ge 1/2 > 0$ and $p_d > 0$. The function $p_d$ is even.
Writing $\E_d$ for expectation under $p_d$, $\E_d h = \E h(g) + (d/24)\E[h(g)\He_4(g)]$ for every polynomial $h$,
and from the Gaussian moments:
\begin{align*}
  &\E\He_4(g) = 3 - 6 + 3 = 0, \quad \E g^2\He_4(g) = 15 - 18 + 3 = 0, \quad
   \E g^4\He_4(g) = 105 - 90 + 9 = 24, \\
  &\E g^8\He_4(g) = 10395 - 5670 + 315 = 5040, \\
  &\E\He_4(g)^2 = \E g^8 - 12\E g^6 + 42\E g^4 - 36\E g^2 + 9 = 105 - 180 + 126 - 36 + 9 = 24.
\end{align*}
Therefore $\int p_d = 1$ ($p_d$ is a probability density), all moments are finite
($p_d \le (1 + (d/24)\abs{\He_4})\varphi$), odd moments vanish (evenness), $\E_d t^2 = 1$, $\E_d t^4 = 3 + d$,
and $\E_d t^8 = 105 + 5040\,d/24 = 105 + 210\,d$. Moreover $dp_d/d\varphi = 1 + (d/24)\He_4$, so
$\chi^2(p_d\,\|\,\varphi) = (d/24)^2\,\E\He_4(g)^2 = d^2/24$. By Jensen's inequality ($\log$ is concave),
\[
  \KL(p_d\,\|\,\varphi) = \E_d\log\frac{dp_d}{d\varphi} \le \log\E_d\frac{dp_d}{d\varphi}
  = \log\bigl(1 + \chi^2(p_d\,\|\,\varphi)\bigr) \le \chi^2(p_d\,\|\,\varphi) = \frac{d^2}{24},
\]
using $\E_d(dp_d/d\varphi) = \int (dp_d/d\varphi)^2\varphi = 1 + \chi^2$ and $\log(1+x) \le x$. (The integrand
$\log(1 + (d/24)\He_4)$ takes values in $[-\log 2, (d/24)\abs{\He_4}]$, hence is $p_d$-integrable.)

\smallskip\noindent\textbf{Step 3 (hypotheses and membership).}
For $a = 1,\dots,n$ let $P_a$ be the law of $y = (y_1,\dots,y_n)$ with independent coordinates, $y_a \sim p_d$ and
$y_b \sim N(0,1)$ for $b \ne a$. Each coordinate law is symmetric and the coordinates are independent, so $Dy$ has
the law of $y$ for every diagonal sign matrix $D$: (i) holds. $\E y_b^2 = 1$ for all $b$ by Step~2: (ii) holds.
$\E y_b^8 = 105$ for $b \ne a$ and $\E y_a^8 = 105 + 210\,d \le 105 + 420 = 525 \le \mu$ (hypotheses $\mu \ge 525$
and $d \le 2$): (iii) holds. So $P_a \in \Pcl$.

\smallskip\noindent\textbf{Step 4 (fourth-moment forms and separation).}
Under $P_a$, expand $(\inner{v}{y})^4 = \sum_{b,c,e,f} v_b v_c v_e v_f\,\allowbreak y_b y_c y_e y_f$ (a finite sum of
integrable terms). By independence and $\E y_b = \E y_b^3 = 0$, a term has nonzero expectation only if every index
value occurs an even number of times: the tuples $(b,b,b,b)$ contribute $\sum_b v_b^4\,\E y_b^4$, and the tuples
taking two distinct values $b \ne c$, each twice, contribute
$3\sum_{b\ne c} v_b^2 v_c^2\,\E y_b^2\,\E y_c^2 = 3\sum_{b\ne c} v_b^2 v_c^2$ ($\binom42 = 6$ orderings per
unordered pair). With $\E y_b^4 = 3 + d\,\ind\{b = a\}$,
\[
  m_{4,P_a}(v) = 3\sum_b v_b^4 + 3\sum_{b\ne c} v_b^2 v_c^2 + d\,v_a^4 = 3\norm{v}^4 + d\,v_a^4 .
\]
For $a \ne b$ and $\norm{v} = 1$, $m_{4,P_a}(v) - m_{4,P_b}(v) = d(v_a^4 - v_b^4)$; at $v = e_a$ this equals $d$.
Hence
\[
  \rho(a,b) \defeq \sup_{\norm{v}=1}\abs{m_{4,P_a}(v) - m_{4,P_b}(v)} \ge d \qquad\text{for all } a \ne b.
\]

\smallskip\noindent\textbf{Step 5 (reduction to testing).}
Let $\mhat$ be any estimator and $L_a \defeq \sup_{\norm{v}=1}\abs{\mhat(v) - m_{4,P_a}(v)}$ (finite, since
$\mhat$ is bounded and $m_{4,P_a}$ is continuous on the compact sphere; a Borel function of the sample by the
measurability reading, as $P_a \in \Pcl$). Define $\psi$ as the smallest index $a$ minimizing $L_a$; $\psi$ is
measurable ($\{\psi = a\}$ is a finite Boolean combination of the sets $\{L_a < L_b\}$, $\{L_a \le L_b\}$).
We claim that $\{\psi \ne a\} \subset \{L_a \ge d/2\}$. Indeed, if $L_a < d/2$ then for $b \ne a$ the triangle
inequality for the sup-norm on the sphere gives $L_b \ge \rho(a,b) - L_a \ge d - L_a > d/2 > L_a$, so $a$ is the
unique minimizer and $\psi = a$.

\smallskip\noindent\textbf{Step 6 (Kullback--Leibler divergence to the Gaussian centre).}
Let $\gamma_n = N(0, I_n)$. Then $P_a \ll \gamma_n$ with $dP_a/d\gamma_n(y) = 1 + (d/24)\He_4(y_a)$ (ratio of
product densities; the factors $b \ne a$ cancel). For samples of size $T$,
$dP_a^{\otimes T}/d\gamma_n^{\otimes T} = \prod_t\bigl(1 + (d/24)\He_4(y_{t,a})\bigr)$, whose logarithm is a sum
of $T$ terms, each $P_a^{\otimes T}$-integrable (Step~2) with expectation $\KL(p_d\,\|\,\varphi)$ (the coordinate
$y_{t,a}$ has law $p_d$). Hence
\[
  \KL\bigl(P_a^{\otimes T}\,\|\,\gamma_n^{\otimes T}\bigr) = T\,\KL(p_d\,\|\,\varphi) \le T d^2/24 .
\]

\smallskip\noindent\textbf{Step 7 (choice of $d$ and Fano).}
Put $d \defeq \sqrt{6\log n/T}$. Then $d^2 \le 4$ if and only if $T \ge (3/2)\log n$ (hypothesis), so
$d \in (0,2]$ ($n \ge 16$ gives $d > 0$) and Steps~2--6 apply. By Step~6,
$\frac1n\sum_a\KL(P_a^{\otimes T}\,\|\,\gamma_n^{\otimes T}) \le Td^2/24 = (\log n)/4$. Apply Step~1 with
$M = n \ge 2$, the laws $P_a^{\otimes T}$, $Q = \gamma_n^{\otimes T}$, and $\psi$ from Step~5:
\[
  \frac1n\sum_a P_a^{\otimes T}(\psi \ne a) \ge 1 - \frac{(\log n)/4 + \log 2}{\log n}
  = \frac34 - \frac{\log 2}{\log n} \ge \frac34 - \frac14 = \frac12,
\]
using $\log n \ge \log 16 = 4\log 2$ (hypothesis $n \ge 16$). So some $a^*$ has $P_{a^*}^{\otimes T}(\psi \ne a^*) \ge 1/2$ (a
maximum is at least the average), and by Step~5
\[
  P_{a^*}^{\otimes T}\bigl(L_{a^*} \ge d/2\bigr) \ge \frac12, \qquad \frac d2 = \frac{\sqrt6}{2}\sqrt{\frac{\log n}{T}} .
\]
Since $P_{a^*} \in \Pcl$ (Step~3) and $L_{a^*}$ is exactly the loss under $P_{a^*}$, this is the first claim with
$P = P_{a^*}$.

\smallskip\noindent\textbf{Step 8 (expectation).}
For $P = P_{a^*}$, $L_{a^*} \ge 0$, so $\E L_{a^*} \ge (d/2)\,P^{\otimes T}(L_{a^*} \ge d/2) \ge d/4
= (\sqrt6/4)\sqrt{\log n/T}$. Hence
\[
  \sup_{P\in\Pcl}\E_P\sup_{\norm{v}=1}\abs{\mhat(v) - m_{4,P}(v)} \ge \frac{\sqrt6}{4}\sqrt{\frac{\log n}{T}}
\]
for every estimator $\mhat$, and taking the infimum over $\mhat$ gives the minimax bound.
\end{proof}

\subsection{Proof of \cref{thm:lower-mu}}\label{app:L14}

\smallskip\noindent\textbf{Conventions.}
$\log$ is the natural logarithm, and $\eta\defeq\sqrt{\mu\log n/T}$ denotes the rate. For laws $P$, $Q$ on a finite
set with $P\ll Q$, $\KL(P\,\|\,Q) = \sum_xP(x)\log(P(x)/Q(x))$ and
$\chi^2(P\,\|\,Q) = \sum_x(P(x) - Q(x))^2/Q(x)$. For $u, w\in[0,1]$,
$\mathrm{kl}(u\,\|\,w) = u\log(u/w) + (1-u)\log\bigl((1-u)/(1-w)\bigr)$, with $0\log0 = 0\log(0/0) = 0$. A law on a
finite set has \emph{full support} if it gives positive mass to every point. Part~(a) uses no other result of the
paper: Fano's inequality, in the form needed, is \cref{lem:fano-finite}, proved below, and $\KL\le\chi^2$ is proved in
Step~5. Part~(b) uses the statement of \cref{thm:known}.

\begin{lemma}[Fano's inequality, finite-support form]\label{lem:fano-finite}
Let $M\ge2$, let $P_1,\dots,P_M$ and $Q$ be laws on a finite set $\mathcal{F}$, each with full support, and let
$\psi:\mathcal{F}\to\set{1,\dots,M}$ be any map. Then
\[
  \frac1M\sum_{j=1}^MP_j(\psi\ne j) \ge 1 - \frac{\frac1M\sum_j\KL(P_j\,\|\,Q) + \log2}{\log M} .
\]
\end{lemma}

\begin{proof}
\emph{Log-sum inequality.} For finitely many $a_i\ge0$ and $b_i>0$,
$\sum_ia_i\log(a_i/b_i)\ge\bigl(\sum_ia_i\bigr)\log\bigl(\sum_ia_i/\sum_ib_i\bigr)$; this is Jensen's inequality for
the convex function $t\log t$ with the weights $b_i/\sum_{i'}b_{i'}$.

Let $A_j = \set{\psi = j}$; these sets partition $\mathcal{F}$. Put $\pi_j = P_j(A_j)$ and $\kappa_j = Q(A_j)$. By
full support, $\kappa_j = 0$ if and only if $A_j = \emptyset$, if and only if $\pi_j = 0$.

(i) $\KL(P_j\,\|\,Q)\ge\mathrm{kl}(\pi_j\,\|\,\kappa_j)$. Group the sum defining $\KL(P_j\,\|\,Q)$ over $A_j$ and
over $A_j^c$, and apply the log-sum inequality to each of the two groups (a group that is empty contributes $0$ on
both sides, with the convention $0\log(0/0) = 0$).

(ii) $\frac1M\sum_j\mathrm{kl}(\pi_j\,\|\,\kappa_j)\ge\mathrm{kl}(\bar\pi\,\|\,\bar\kappa)$, where
$\bar\pi = \frac1M\sum_j\pi_j$ and $\bar\kappa = \frac1M\sum_j\kappa_j$. Apply the log-sum inequality over $j$, once
to the pairs $(\pi_j,\kappa_j)$ and once to the pairs $(1-\pi_j,1-\kappa_j)$, and divide by $M$. Terms with
$\pi_j = \kappa_j = 0$, or with $1-\pi_j = 1-\kappa_j = 0$, are dropped first; they change neither side, and every
remaining term has a positive second entry (by full support, $\kappa_j = 0$ forces $\pi_j = 0$, and $\kappa_j = 1$
forces $A_j^c = \emptyset$, hence $\pi_j = 1$).

(iii) $\sum_j\kappa_j = Q(\mathcal{F}) = 1$, so $\bar\kappa = 1/M\le1/2$. Then
\[
  \mathrm{kl}(\bar\pi\,\|\,\bar\kappa) = \bar\pi\log M + (1-\bar\pi)\log\frac1{1-\bar\kappa}
  + \bigl[\bar\pi\log\bar\pi + (1-\bar\pi)\log(1-\bar\pi)\bigr] \ge \bar\pi\log M - \log2,
\]
since $\log(1/(1-\bar\kappa))\ge0$ and the binary entropy $-\bar\pi\log\bar\pi - (1-\bar\pi)\log(1-\bar\pi)$ is at
most $\log2$.

Combining (i)--(iii), $\bar\pi\log M\le\frac1M\sum_j\KL(P_j\,\|\,Q) + \log2$. Finally
$\frac1M\sum_jP_j(\psi\ne j) = 1 - \bar\pi$, and dividing by $\log M>0$ gives the claim.
\end{proof}

\begin{proof}[Proof of \cref{thm:lower-mu}]
Fix $n\ge16$, $\mu\ge525$ and an integer $T\ge\mu\log n$.

\smallskip\noindent\textbf{Step 1 (parameters and elementary bounds).}
Put $p\defeq\log n/(8T)$ and $L\defeq(\mu/(4p))^{1/8}$, so that $L^8 = \mu/(4p)$. Then $p>0$ because $n\ge16$, and
$p\le1/(8\mu)\le1/4200$ because $T\ge\mu\log n$.
\begin{enumerate}[label=(1\alph*),leftmargin=3em]
  \item $L^8 = 2\mu T/\log n\ge2\mu^2\ge2\cdot525^2 = 551250\ge531441 = 27^4$, hence $L^2\ge27$. (This uses
  $\mu\ge525$ and $T\ge\mu\log n$.)
  \item $pL^2 = (p^3\mu/4)^{1/4}$, and $p^3\mu/4\le1/(4\cdot512\,\mu^2) = 1/(2048\mu^2)\le1/4096 = (1/8)^4$, because
  $\mu^2\ge2$. Hence $pL^2\le1/8$.
  \item $pL^4 = p(\mu/(4p))^{1/2} = \sqrt{p\mu/4}\le\sqrt{1/32}<1/5$, because $32>25$.
  \item $pL^4 = \sqrt{p\mu/4} = \frac12\sqrt{\mu\log n/(8T)} = \eta/(4\sqrt2)$. This is an exact identity.
\end{enumerate}

\smallskip\noindent\textbf{Step 2 (the two coordinate laws).}
Let $\mathcal{X} = \set{0,\pm\sqrt2,\pm L}$; the five atoms are distinct because $L^2\ge27>2$. The law $Q_0$ on
$\mathcal{X}$ is symmetric, with mass $q_0\defeq\frac12 + \frac{p(L^2-2)}2$ at $0$, mass $q_1/2$ at each of
$\pm\sqrt2$, where $q_1\defeq(1 - pL^2)/2$, and mass $p/2$ at each of $\pm L$. The law $Q_1$ has the same atoms, with
mass $q_0'\defeq\frac12 + p(L^2-2)$ at $0$, mass $q_1'/2$ at each of $\pm\sqrt2$, where $q_1'\defeq(1 - 2pL^2)/2$, and
mass $p$ at each of $\pm L$. The total masses are
$q_0 + q_1 + p = \frac12 + \frac{pL^2}2 - p + \frac12 - \frac{pL^2}2 + p = 1$ and
$q_0' + q_1' + 2p = \frac12 + pL^2 - 2p + \frac12 - pL^2 + 2p = 1$.

\emph{Mass bounds.} $p\in(0,1/4200]$ and $2p\le1/2100$. By (1b), $q_1\ge q_1'\ge(1 - 1/4)/2 = 3/8>0$ and
$q_1, q_1'\le1/2$; moreover $q_1\ge(1 - 1/8)/2 = 7/16$. Since $L^2\ge2$, $q_0, q_0'\ge1/2$, and
$q_0\le q_0'\le\frac12 + pL^2\le\frac58$. So every mass lies in $(0,1)$.

\emph{Moments} (under $Q_0$, then under $Q_1$; $x$ denotes the coordinate variable).
$\E x^2 = 2q_1 + pL^2 = 1$ and $2q_1' + 2pL^2 = 1$: the variance is exactly one under both laws.
$\E x^4 = 4q_1 + pL^4 = 2 + pL^2(L^2-2)$ and $4q_1' + 2pL^4 = 2 + 2pL^2(L^2-2)$.
$\E x^8 = 16q_1 + pL^8 = 8(1 - pL^2) + \mu/4\le8 + \mu/4\le\mu$ and
$16q_1' + 2pL^8 = 8(1 - 2pL^2) + \mu/2\le8 + \mu/2\le\mu$; the last inequalities need only $\mu\ge16$. Odd moments
vanish by symmetry.

\smallskip\noindent\textbf{Step 3 (hypotheses and membership).}
Let $P_0$ be the law of $y\in\R^n$ with i.i.d.\ coordinates of law $Q_0$, and for $a = 1,\dots,n$ let $P_a$ be the
product law in which coordinate $a$ has law $Q_1$ and every other coordinate has law $Q_0$. For a sign matrix $D$ with
diagonal $(d_1,\dots,d_n)$, the coordinates $d_by_b$ are independent and $d_by_b$ has the law of $y_b$ (each
coordinate law is symmetric), so $Dy$ has the law of $y$: condition (i) of \cref{def:classes} holds. Conditions (ii)
and (iii) follow from Step~2. So $P_0, P_1, \dots, P_n$ all lie in $\Pcl$. Each of them is supported on the finite set
$\mathcal{X}^n$ and gives positive mass to every point of it (Step~2); their $T$-fold products are laws on
$\mathcal{F}\defeq(\mathcal{X}^n)^T$, again with full support.

\smallskip\noindent\textbf{Step 4 (exact values and separation).}
$m_{4,P}(e_a) = \E_Py_a^4$. By Step~2, $m_{4,P_a}(e_a) = 2 + 2pL^2(L^2-2)$, and $m_{4,P_b}(e_a) = 2 + pL^2(L^2-2)$
for $b\ne a$, including $b = 0$. So, for $a\ne b$ in $\set{1,\dots,n}$,
\[
  \tau\defeq m_{4,P_a}(e_a) - m_{4,P_b}(e_a) = pL^2(L^2-2)>0 .
\]
By (1a), $L^2 - 2\ge\frac{25}{27}L^2$, and by (1d), $\tau\ge\frac{25}{27}pL^4 = \frac{25}{108\sqrt2}\,\eta$. Hence
$\tau/2\ge\frac{25}{216\sqrt2}\,\eta>\eta/13$; the strict inequality holds because $325>216\sqrt2$, which is
equivalent to $105625>93312$.

\smallskip\noindent\textbf{Step 5 ($\KL\le\chi^2$, and the $\chi^2$ bound).}
\emph{$\KL\le\chi^2$.} $Q_1\ll Q_0$ (both have full support on $\mathcal{X}$); let $f = dQ_1/dQ_0$, i.e.\
$f(x) = Q_1(x)/Q_0(x)$. By the concavity of $\log$ and Jensen's inequality under $Q_1$,
\[
  \KL(Q_1\,\|\,Q_0) = \E_{Q_1}\log f\le\log\E_{Q_1}f = \log\sum_x\frac{Q_1(x)^2}{Q_0(x)}
  = \log\bigl(1 + \chi^2(Q_1\,\|\,Q_0)\bigr)\le\chi^2(Q_1\,\|\,Q_0) .
\]
\emph{The $\chi^2$ computation}, atom by atom (an exact identity, then bounds). The two atoms $\pm L$ contribute
$2\cdot(p/2)^2/(p/2) = p$. The two atoms $\pm\sqrt2$ each have mass difference $q_1'/2 - q_1/2 = -pL^2/4$, and together
contribute $p^2L^4/(4q_1)\le\frac47p^2L^4$, because $q_1\ge7/16$ (Step~2). The atom $0$ has mass difference
$q_0' - q_0 = p(L^2-2)/2$ and contributes $p^2(L^2-2)^2/(4q_0)\le p^2L^4/2$, because $q_0\ge1/2$ and
$0\le L^2-2\le L^2$. Hence, using (1c),
\[
  \chi^2(Q_1\,\|\,Q_0)\le p + \frac{15}{14}\,p\cdot pL^4\le p\Bigl(1 + \frac3{14}\Bigr) = \frac{17}{14}\,p .
\]
\emph{Tensorization.} On $\mathcal{X}^n$, $\frac{dP_a}{dP_0}(y) = f(y_a)$, because the factors $b\ne a$ cancel. So
$\KL(P_a\,\|\,P_0) = \sum_xQ_1(x)\log f(x) = \KL(Q_1\,\|\,Q_0)$. On $\mathcal{F}$ the log-ratio of the $T$-fold
products is the sum of the $T$ per-observation log-ratios. Hence
\[
  \KL\bigl(P_a^{\ot T}\,\|\,P_0^{\ot T}\bigr) = T\,\KL(Q_1\,\|\,Q_0)\le\frac{17}{14}\,Tp = \frac{17}{112}\log n .
\]
All these sums are finite.

\smallskip\noindent\textbf{Step 6 (Fano's inequality).}
This is \cref{lem:fano-finite}.

\smallskip\noindent\textbf{Step 7 (reduction from estimation to identification).}
Fix an estimator $\mhat$. For a sample in $\mathcal{F}$ and $a = 1,\dots,n$ put
$R_a\defeq\sup_{\norm{v}=1}\abs{\mhat(v) - m_{4,P_a}(v)}$. $R_a$ is finite: $\mhat$ is bounded, and for $\norm{v}=1$,
$\abs{m_{4,P_a}(v)}\le\E\norm{y}^4<\infty$, since $\inner{v}{y}^4\le\norm{y}^4$. $R_a$ is a Borel function of the
sample because $P_a\in\Pcl$ (the notion of estimator); on $\mathcal{F}$, all that is used is that $R_a$ is a
real-valued function. Let $\psi$ be the smallest index $a\in\set{1,\dots,n}$ that minimizes $R_a$; this settles ties,
and as a map on the finite set $\mathcal{F}$, $\psi$ needs no measurability.

\emph{Claim: $\set{\psi\ne a}\subset\set{R_a\ge\tau/2}$.} Suppose $R_a<\tau/2$. For $b\ne a$ in
$\set{1,\dots,n}$, evaluating at $e_a$,
\[
  R_b\ge\abs{\mhat(e_a) - m_{4,P_b}(e_a)}\ge\abs{m_{4,P_a}(e_a) - m_{4,P_b}(e_a)} - \abs{\mhat(e_a) - m_{4,P_a}(e_a)}
  \ge\tau - R_a>\tau/2>R_a .
\]
So $a$ is the unique minimizer, and $\psi = a$.

\smallskip\noindent\textbf{Step 8 (Fano numerics; proof of (a), probability form).}
Apply \cref{lem:fano-finite} with $M = n\ge2$, the $T$-fold products $P_1^{\ot T},\dots,P_n^{\ot T}$ in the role of
$P_1,\dots,P_M$ and $P_0^{\ot T}$ in the role of $Q$ (laws on $\mathcal{F}$ with full support, Step~3), and $\psi$
from Step~7. By Step~5,
\[
  \frac1n\sum_aP_a^{\ot T}(\psi\ne a)\ge1 - \frac{17}{112} - \frac{\log2}{\log n} .
\]
Since $n\ge16$, $\log2/\log n\le1/4$, so the right-hand side is at least $\frac{95}{112} - \frac{28}{112} =
\frac{67}{112}>\frac12$. Some $a^*$ attains at least the average. By Steps~7 and~4,
\[
  P_{a^*}^{\ot T}\bigl(R_{a^*}\ge\eta/13\bigr)\ge P_{a^*}^{\ot T}\bigl(R_{a^*}\ge\tau/2\bigr)
  \ge P_{a^*}^{\ot T}(\psi\ne a^*)\ge\frac12
\]
(the first event is Borel because $R_{a^*}$ is). Since $P_{a^*}\in\Pcl$ (Step~3) and $R_{a^*}$ is exactly the loss
under $P_{a^*}$, this is the first claim of (a) with $P = P_{a^*}$.

\smallskip\noindent\textbf{Step 9 (expectation form).}
$R_{a^*}\ge0$, so $\E_{P_{a^*}}R_{a^*}\ge(\eta/13)\,P_{a^*}^{\ot T}(R_{a^*}\ge\eta/13)\ge\eta/26$. Hence
$\sup_{P\in\Pcl}\E_P\sup_{\norm{v}=1}\abs{\mhat(v) - m_{4,P}(v)}\ge\eta/26$ for every estimator $\mhat$, and taking
the infimum over $\mhat$ gives the minimax bound. This proves (a).

\smallskip\noindent\textbf{Step 10 (proof of (b), the upper display).}
Fix $P\in\Pcl$ and $\delta\in(0,1/2)$. The setting of \cref{thm:known} holds: $n\ge16\ge2$;
$\lambda_a = \E y_a^2 = 1\in(0,\infty)$; $\mu_8 = \max_a\E y_a^8\le\mu<\infty$. By \cref{thm:known}(a), sign symmetry
(condition (i) of \cref{def:classes}) gives $\E\inner{v}{y}^4 = m^{B}(v)$, and by the definition of $s(v)$
(\cref{def:evencore}) with $\lambda_a = 1$, $s(v) = \sum_a\lambda_av_a^2 = \norm{v}^2$. The sample is i.i.d.,
$\delta\in(0,1)$, and $T\ge k$ holds by hypothesis, so \cref{thm:known}(c) and (d) apply: on the event
$\Omega_\delta\defeq\set{\max_{a,b}\abs{\Bhat_{ab} - B_{ab}}\le2\sqrt{\mu_8/\floor{T/k}}}$ of \cref{thm:known}(c)
(here $\lambda_a = 1$; the same event in \cref{thm:known}(d)), with $\P_P(\Omega_\delta)\ge1-\delta$,
\[
  \sup_{v:\,s(v)>0}\frac{\abs{m^{\Bhat}(v) - m^{B}(v)}}{s(v)^2}\le36\sqrt{\frac{\mu_8\log(n/\delta)}{T}}
  \le36\sqrt{\frac{\mu\log(n/\delta)}{T}};
\]
the second step uses $\mu_8\le\mu$, the monotonicity of the square root, and $\log(n/\delta)>0$. On $\norm{v}=1$ we
have $s(v) = 1$ and $m^{B} = m_{4,P}$, so the loss on the sphere is at most this supremum.

\emph{Borel measurability.} Each $\Bhat_{ab}$ is an order statistic of finitely many polynomial functions of the
sample, hence Borel. For each sample, $v\mapsto m^{\Bhat}(v) - m_{4,P}(v)$ is continuous ($m_{4,P}$ is a polynomial
in $v$ with finite coefficients, by the eighth moments), so the supremum over the sphere equals a supremum over a
countable dense subset and is Borel. The event $\Omega_\delta$ is defined by the finitely many Borel variables
$\Bhat_{ab}$, hence Borel. Since the loss is at most $36\sqrt{\mu\log(n/\delta)/T}$ on $\Omega_\delta$, the Borel set
$\set{\text{loss}>36\sqrt{\mu\log(n/\delta)/T}}$ is contained in $\Omega_\delta^c$ and has probability at most
$\delta$: the non-strict inequality on $\Omega_\delta$ gives the display with the strict ``$>$''.

$m^{\Bhat}$ is bounded on the sphere (it is a polynomial in $v$), and its loss is Borel for every $P\in\Pcl$; so it is
an estimator in the sense of the theorem. The hypotheses $\mu\ge525$ and $T\ge\mu\log n$ are not used in this
display.

\smallskip\noindent\textbf{Step 11 (the lower display, and ``in particular'').}
The lower display is (a), whose hypotheses $n\ge16$, $\mu\ge525$ and $T\ge\mu\log n$ are assumed in (b). Call $r$
\emph{feasible} if some estimator has $\sup_{P\in\Pcl}\P_P(\text{loss}>r)\le\delta$.
\emph{Upper end:} $r = 36\sqrt{\mu\log(n/\delta)/T}$ is feasible, by Step~10 applied to $m^{\Bhat}$.
\emph{Lower end:} let $r<\eta/13$ and let $\mhat$ be any estimator. Take $P$ from (a). Then
$\P_P(\text{loss}>r)\ge\P_P(\text{loss}\ge\eta/13)\ge\frac12>\delta$; the last strict step is where $\delta<1/2$ is
used. So $r$ is not feasible. Hence the feasible set lies in $[\eta/13,\infty)$ and contains the upper end, and its
infimum $r^*(\delta)$ satisfies
\[
  \frac{\eta}{13}\le r^*(\delta)\le36\sqrt{\frac{\mu\log(n/\delta)}{T}} .
\]
The ratio of the two ends is
\[
  36\cdot13\cdot\sqrt{\frac{\log(n/\delta)}{\log n}} = 468\sqrt{\frac{\log(n/\delta)}{\log n}}
  = 468\sqrt{1 + \frac{\log(1/\delta)}{\log n}},
\]
which is $>468$ and $\le468\sqrt{1 + \log(1/\delta)/\log16}$, because
$\log(1/\delta)>0$ and $n\ge16$. This proves (b).
\end{proof}

\subsection{Proof of \cref{prop:gram}}\label{app:L01}

Recall that $\G(A)_{ii'} = \sum_{j,k,l} A_{ijkl}A_{i'jkl}$, that
$\Sym(S)_{ijkl} = S_{ij}S_{kl} + S_{ik}S_{jl} + S_{il}S_{jk}$ for a symmetric matrix $S$, that
$\Cum = \K - \Sym(\Sig)$, and that $\Ctr_{ab} = \sum_{k,l}\Cum_{abkl}\Sig_{kl}$.

\begin{proof}
Throughout, $\K$ and $\Sym(S)$ are fully symmetric tensors (invariant under every permutation of the four
indices), hence so is $\Cum$; in particular $\Ctr$ is a symmetric matrix.

\smallskip\noindent\textbf{Part (a).}
By definition,
\begin{align*}
  \G(\Khat)_{ii'}
  &= \sum_{j,k,l}\Bigl[\frac1T\sum_s x_{si}x_{sj}x_{sk}x_{sl}\Bigr]\Bigl[\frac1T\sum_t x_{ti'}x_{tj}x_{tk}x_{tl}\Bigr] \\
  &= \frac1{T^2}\sum_{s,t} x_{si}x_{ti'}\Bigl(\sum_j x_{sj}x_{tj}\Bigr)\Bigl(\sum_k x_{sk}x_{tk}\Bigr)\Bigl(\sum_l x_{sl}x_{tl}\Bigr)
   = \frac1{T^2}\sum_{s,t}\inner{x_s}{x_t}^3\,(x_s x_t\T)_{ii'} .
\end{align*}
All sums are finite, so the rearrangement is valid.

\smallskip\noindent\textbf{Part (b).}
Integrability: $\abs{\inner{x_s}{x_t}^3 x_{si}x_{ti'}} \le \norm{x_s}^4\norm{x_t}^4$ by the Cauchy--Schwarz
inequality. For $s \ne t$ the expectation of the bound is $(\E\norm{x}^4)^2 < \infty$; for $s = t$ it is
$\E\norm{x}^8 < \infty$. So every summand in (a) is integrable. For $s = t$ the summand is
$\norm{x_s}^6 x_s x_s\T$, with mean $\E[\norm{x}^6 x x\T]$. For $s \ne t$, expanding $\inner{x_s}{x_t}^3$ as the
finite triple sum of part (a) and using the independence of $x_s$ and $x_t$ (each product
$x_{si}x_{sj}x_{sk}x_{sl}$ is integrable because $\E\norm{x}^4 < \infty$),
\[
  \E\bigl[\inner{x_s}{x_t}^3 x_{si}x_{ti'}\bigr]
  = \sum_{j,k,l}\E[x_{si}x_{sj}x_{sk}x_{sl}]\,\E[x_{ti'}x_{tj}x_{tk}x_{tl}]
  = \sum_{j,k,l}\K_{ijkl}\K_{i'jkl} = \G(\K)_{ii'} .
\]
There are $T$ diagonal pairs and $T(T-1)$ off-diagonal ordered pairs, so
\[
  \E[\G(\Khat)] = \frac{T(T-1)}{T^2}\,\G(\K) + \frac{T}{T^2}\,\E[\norm{x}^6 x x\T],
\]
which is the claim. The statement about $\widetilde{\G}$ is the off-diagonal computation divided by $T(T-1)$.

\smallskip\noindent\textbf{Part (c).}
Since $\K = \Sym(\Sig) + \Cum$ and $\G$ is the quadratic form $A \mapsto A_{(1)}A_{(1)}\T$,
\[
  \G(\K) = \G(\Sym(\Sig)) + X + X\T + \G(\Cum), \qquad X_{ii'} = \sum_{j,k,l}\Sym(\Sig)_{ijkl}\Cum_{i'jkl} .
\]
\emph{Cross term.} $\Sym(\Sig)_{ijkl}$ has three summands.
\begin{itemize}
  \item $\sum_{jkl}\Sig_{ij}\Sig_{kl}\Cum_{i'jkl} = \sum_j\Sig_{ij}\bigl(\sum_{kl}\Cum_{i'jkl}\Sig_{kl}\bigr)
        = \sum_j\Sig_{ij}\Ctr_{i'j} = (\Sig\Ctr)_{ii'}$ ($\Ctr$ symmetric).
  \item $\sum_{jkl}\Sig_{ik}\Sig_{jl}\Cum_{i'jkl} = \sum_k\Sig_{ik}\bigl(\sum_{jl}\Cum_{i'kjl}\Sig_{jl}\bigr)
        = \sum_k\Sig_{ik}\Ctr_{i'k} = (\Sig\Ctr)_{ii'}$, using $\Cum_{i'jkl} = \Cum_{i'kjl}$.
  \item $\sum_{jkl}\Sig_{il}\Sig_{jk}\Cum_{i'jkl} = \sum_l\Sig_{il}\bigl(\sum_{jk}\Cum_{i'ljk}\Sig_{jk}\bigr)
        = (\Sig\Ctr)_{ii'}$, using $\Cum_{i'jkl} = \Cum_{i'ljk}$.
\end{itemize}
Hence $X = 3\Sig\Ctr$ and $X\T = 3\Ctr\Sig$.

\emph{The term $\G(\Sym(\Sig))$.} The entry
\[
  \G(\Sym(\Sig))_{ii'} = \sum_{jkl}\bigl(\Sig_{ij}\Sig_{kl} + \Sig_{ik}\Sig_{jl} + \Sig_{il}\Sig_{jk}\bigr)
  \bigl(\Sig_{i'j}\Sig_{kl} + \Sig_{i'k}\Sig_{jl} + \Sig_{i'l}\Sig_{jk}\bigr)
\]
is a sum of nine terms. The three ``matched'' terms pair a summand with the summand of the same index pattern,
e.g.\ $\sum_{jkl}\Sig_{ij}\Sig_{i'j}\Sig_{kl}^2 = (\Sig^2)_{ii'}\tr(\Sig^2)$ ($\Sig$ symmetric); the other two
matched terms equal the same quantity after renaming the summation indices. The six ``unmatched'' terms are each
equal to $(\Sig^4)_{ii'}$: for example,
\[
  \sum_{jkl}\Sig_{ij}\Sig_{kl}\Sig_{i'k}\Sig_{jl} = \sum_{j,k}\Sig_{ij}(\Sig^2)_{jk}\Sig_{ki'} = (\Sig^4)_{ii'},
\]
and every other unmatched term is of the form $\sum\Sig_{ip}\Sig_{qr}\Sig_{i'q'}\Sig_{p'r'}$ in which
$\{p,q,r\} = \{j,k,l\} = \{q',p',r'\}$ and the two factors not containing $i$ or $i'$ link the index attached to
$i$ with the index attached to $i'$ through the third index, which gives the same chain
$\Sig\cdot\Sig\cdot\Sig\cdot\Sig$. (Explicitly, the six ordered pairs of distinct patterns
$(1,2),(1,3),(2,1),(2,3),(3,1),(3,2)$ give the chains $i$--$j$--$l$--$k$--$i'$, $i$--$j$--$k$--$l$--$i'$,
$i$--$k$--$l$--$j$--$i'$, $i$--$k$--$j$--$l$--$i'$, $i$--$l$--$k$--$j$--$i'$, $i$--$l$--$j$--$k$--$i'$
respectively, each a product of four entries of $\Sig$ along a path from $i$ to $i'$ through all of $j,k,l$.)
Hence $\G(\Sym(\Sig)) = 3\tr(\Sig^2)\Sig^2 + 6\Sig^4$, and (c) follows.

\smallskip\noindent\textbf{Part (d).}
If $\Cum = \zeta\Sym(\Sig)$ then $\K = (1+\zeta)\Sym(\Sig)$, and $\G$ is homogeneous of degree two, so
\[
  \G(\K) = (1+\zeta)^2\,\G(\Sym(\Sig)) = (1+\zeta)^2\bigl(3\tr(\Sig^2)\Sig^2 + 6\Sig^4\bigr)
\]
by the computation in (c). This is a polynomial in $\Sig$, so it commutes with $\Sig$, and $\Sig u = \lambda u$
implies $\G(\K)u = (1+\zeta)^2\bigl(3\tr(\Sig^2)\lambda^2 + 6\lambda^4\bigr)u$.

\emph{Gaussian case.} If $x = \Sig^{1/2}g$ with $g \sim N(0, I_n)$, then
$\E[g_a g_b g_c g_d] = \delta_{ab}\delta_{cd} + \delta_{ac}\delta_{bd} + \delta_{ad}\delta_{bc}$, where $\delta$ is
the Kronecker symbol (independence of the coordinates, $\E g_a^2 = 1$, $\E g_a^4 = 3$: the right side equals $3$
when $a = b = c = d$, $1$ when the indices form two distinct pairs, and $0$ otherwise), i.e.\
$\E[g^{\otimes 4}] = \Sym(I)$. By multilinearity
$\K_{ijkl} = \sum_{abcd}R_{ia}R_{jb}R_{kc}R_{ld}\,\Sym(I)_{abcd}$ with $R = \Sig^{1/2}$, which equals
$\Sym(RR\T)_{ijkl} = \Sym(\Sig)_{ijkl}$. So $\zeta = 0$.

\emph{Elliptical case (any rank).} Let $k \ge 1$, $A \in \R^{n\times k}$, $s$ uniform on the unit sphere
$\mathbb{S}^{k-1}$ of $\R^k$ (for $k = 1$, $s = \pm1$ with probability $1/2$ each), $\rho \ge 0$ independent of
$s$ with $0 < \E\rho^8 < \infty$, and $x = \rho As$. Then $\E x = 0$ ($s$ is symmetric),
$\E\norm{x}^8 \le \opnorm{A}^8\,\E\rho^8 < \infty$ and $\E\rho^2 > 0$, so the setting of the proposition holds.
For $g \sim N(0, I_k)$, $g = \norm{g}\cdot(g/\norm{g})$ with $\norm{g}$ independent of $g/\norm{g}$, and
$g/\norm{g}$ has the law of $s$ (rotation invariance of $N(0, I_k)$; for $k = 1$ the sign of $g$ is independent
of $\abs{g}$). By the Gaussian case in dimension $k$,
\begin{gather*}
  \Sym(I_k) = \E[g^{\otimes 4}] = \E\norm{g}^4\cdot\E[s^{\otimes 4}] = k(k+2)\,\E[s^{\otimes 4}]
  \quad\text{and}\\
  I_k = \E[gg\T] = \E\norm{g}^2\cdot\E[ss\T] = k\,\E[ss\T]
\end{gather*}
($\norm{g}^2$ is chi-square with $k$ degrees of freedom: mean $k$, variance $2k$, so $\E\norm{g}^4 = k^2 + 2k$).
Hence $\E[s_a s_b s_c s_d] = \Sym(I_k)_{abcd}/(k(k+2))$ and $\E[ss\T] = I_k/k$. By multilinearity and the
independence of $\rho$ and $s$,
\[
  \K_{ijml} = \E\rho^4\sum_{abcd}A_{ia}A_{jb}A_{mc}A_{ld}\,\E[s_a s_b s_c s_d]
  = \E\rho^4\cdot\frac{\Sym(AA\T)_{ijml}}{k(k+2)}
\]
(the contraction of $\Sym(I_k)$ with $A$ in all four slots is $\Sym(AA\T)$, exactly as in the Gaussian case with
$R = A$), and $\Sig = \E\rho^2\cdot A\,\E[ss\T]A\T = (\E\rho^2/k)\,AA\T$. Since $S\mapsto\Sym(S)$ is homogeneous of degree two,
$\Sym(AA\T) = (k/\E\rho^2)^2\,\Sym(\Sig)$, so
\[
  \K = \Bigl[\frac{k\,\E\rho^4}{(k+2)(\E\rho^2)^2}\Bigr]\Sym(\Sig),
\]
i.e.\ $\Cum = \zeta\Sym(\Sig)$ with $1 + \zeta = k\,\E\rho^4/\bigl((k+2)(\E\rho^2)^2\bigr)$. (Check: $n = 2$,
$k = 1$, $x = \eps\cdot(1,2)\T$ with $\eps = \pm1$: $1 + \zeta = 1/3$.)

\smallskip\noindent\textbf{Part (e).}
Let $\K^{y} = \E[y^{\otimes 4}]$ (finite since $\norm{y} = \norm{x}$).
\emph{Vanishing of odd entries.} If some index value $a$ occurs an odd number of times in
$(b_1,b_2,b_3,b_4)$, let $D$ flip the sign of coordinate $a$ only; then $y_{b_1}y_{b_2}y_{b_3}y_{b_4}$ changes
sign under $y \mapsto Dy$ while its law is unchanged, so
$\K^{y}_{b_1b_2b_3b_4} = -\K^{y}_{b_1b_2b_3b_4} = 0$.
\emph{Rotation.} $\K_{ijkl} = \sum_{abcd}U_{ia}U_{jb}U_{kc}U_{ld}\,\K^{y}_{abcd}$, and therefore
$\G(\K) = U\,\G(\K^{y})\,U\T$: indeed
\[
  \sum_{jkl}\K_{ijkl}\K_{i'jkl}
  = \sum_{a,a'}U_{ia}U_{i'a'}\sum_{bcd,\,b'c'd'}\K^{y}_{abcd}\K^{y}_{a'b'c'd'}\,
    (U\T U)_{bb'}(U\T U)_{cc'}(U\T U)_{dd'}
\]
and $U\T U = I$.
\emph{Off-diagonal entries of $\G(\K^{y})$.} Let $a \ne a'$ and fix $(b,c,d)$. If $\K^{y}_{abcd} \ne 0$ then $a$
occurs an even number of times in $(a,b,c,d)$, hence an odd number of times in $(b,c,d)$; but then $a$ occurs an
odd number of times in $(a',b,c,d)$, so $\K^{y}_{a'bcd} = 0$. Thus every product $\K^{y}_{abcd}\K^{y}_{a'bcd}$
vanishes and $\G(\K^{y})_{aa'} = 0$.
\emph{Diagonal entries.} $\omega_a = \sum_{bcd}(\K^{y}_{abcd})^2$. A triple $(b,c,d)$ contributes only if all
multiplicities in $(a,b,c,d)$ are even, so $a$ occurs $1$ or $3$ times in $(b,c,d)$. Three times:
$(b,c,d) = (a,a,a)$, contributing $(\K^{y}_{aaaa})^2 = B_{aa}^2$. Once: the other two entries must be equal to a
common value $b \ne a$ (their multiplicities must be even and they are not $a$); there are $3$ positions for $a$,
each contributing $(\K^{y}_{aabb})^2 = B_{ab}^2$ by the symmetry of $\K^{y}$. Hence
$\omega_a = B_{aa}^2 + 3\sum_{b\ne a}B_{ab}^2$.
\emph{The weighted covariance.} Since $\norm{x} = \norm{y}$ and $xx\T = Uyy\T U\T$,
$\E[\norm{x}^6xx\T] = U\,\E[\norm{y}^6yy\T]\,U\T$; for $a \ne b$, flipping the sign of coordinate $a$ leaves
$\norm{y}$ and the law of $y$ unchanged and flips the sign of $\norm{y}^6y_ay_b$ (integrable since
$\E\norm{y}^8 < \infty$), so $\E[\norm{y}^6y_ay_b] = 0$. The last assertion follows from (b).
\end{proof}


\subsection{Proof of \cref{thm:oracle}}\label{app:L05}

\paragraph{Conventions.}
The basis $U$ is fixed (if $U$ is random and independent of the sample, every statement below is applied to the
fixed value $U = U_0$ and holds conditionally on $U$; see the end of the proof of part (b)). The columns of $U$ are
$u_1,\dots,u_n$, $y = U\T x$, $y_a = \inner{u_a}{x}$ and $v = U\T w$. Since $U$ is orthogonal,
$\inner{v}{y} = w\T U U\T x = \inner{w}{x}$ and $\norm{v} = \norm{w}$.

\emph{Integrability.} We have $\norm{y}^8 = \norm{x}^8$, so $\E y_a^8 \le \E\norm{y}^8 = \E\norm{x}^8 < \infty$, and by the
AM--GM inequality and the Cauchy--Schwarz inequality
($\abs{y_a y_b y_c y_d} \le (y_a^4+y_b^4+y_c^4+y_d^4)/4$, $\E y_a^4 \le (\E y_a^8)^{1/2}$) every entry of
$\K^U \defeq \E[y^{\ot 4}]$, $\K^U_{abcd} = \E[y_a y_b y_c y_d]$, is finite; likewise every entry of $\K$ is finite.
By multilinearity,
\begin{equation}\label{eq:appL05-core}
  \K^U_{abcd} = \sum_{i,j,k,l} U_{ia} U_{jb} U_{kc} U_{ld}\, \K_{ijkl}
\end{equation}
(the core of $\K$ in the basis $U$), and $B_{ab} = \E[y_a^2 y_b^2] = \K^U_{aabb}$.

\begin{proof}[Proof of part (a): even projection]
Let $\chi_{abcd} = 1$ if every index value occurring in $(a,b,c,d)$ occurs an even number of times, and
$\chi_{abcd} = 0$ otherwise. Define $\Pi_U\K$ by
\[
  (\Pi_U\K)_{ijkl} = \sum_{a,b,c,d} U_{ia} U_{jb} U_{kc} U_{ld}\, \chi_{abcd}\, \K^U_{abcd}
\]
(mask the core, rotate back; with $\chi = 1$ everywhere this returns $\K$, because $U$ is orthogonal). Then, using
$\sum_i U_{ia} w_i = v_a$,
\[
  \inner{\Pi_U\K}{w^{\ot 4}} = \sum_{a,b,c,d} \chi_{abcd}\, \K^U_{abcd}\, v_a v_b v_c v_d .
\]
The tuples with $\chi = 1$ are of two kinds.
(1) The tuples $(a,a,a,a)$ contribute $\sum_a \K^U_{aaaa} v_a^4 = \sum_a B_{aa} v_a^4$.
(2) Tuples taking exactly two distinct values $a \ne b$, each twice: for an unordered pair $\set{a,b}$ there are
$\binom{4}{2} = 6$ ordered tuples, each with $\K^U$-entry $B_{ab}$ (by symmetry of $\K^U$) and monomial $v_a^2 v_b^2$;
the total is $6\sum_{a<b} B_{ab} v_a^2 v_b^2 = 3\sum_{a\ne b} B_{ab} v_a^2 v_b^2$.
No other tuple of length $4$ has all multiplicities even. Hence $\inner{\Pi_U\K}{w^{\ot 4}} = m^{B}(v) = m^{B}(U\T w)$.

Also $\mfour(w) = \E\inner{w}{x}^4 = \E\inner{v}{y}^4 = \sum_{a,b,c,d}\K^U_{abcd} v_a v_b v_c v_d = \inner{\K}{w^{\ot 4}}$, so
\[
  \beta_U(w) = \abs*{\inner{\K - \Pi_U\K}{w^{\ot 4}}}
  = \abs*{\sum_{a,b,c,d} (1-\chi_{abcd})\, \K^U_{abcd}\, v_a v_b v_c v_d}.
\]
If $y = U\T x$ is sign-symmetric and $\chi_{abcd} = 0$, some value $e$ occurs an odd number of times in $(a,b,c,d)$;
with $D$ the sign matrix flipping coordinate $e$, $Dy$ has the law of $y$ and
$(Dy)_a(Dy)_b(Dy)_c(Dy)_d = -y_a y_b y_c y_d$, so $\K^U_{abcd} = -\K^U_{abcd} = 0$. Hence every term of the last sum
vanishes and $\beta_U \equiv 0$. (Equivalently, \cref{thm:known}(a).)
\end{proof}

\begin{proof}[Proof of part (b): oracle inequality]
Fix $U$. We check the hypotheses of \cref{thm:known} for $y = U\T x$: $n \ge 2$ (by the Setting);
$\lambda_a = \E y_a^2 = u_a\T \Sigma u_a = A_{aa}$, which is $>0$ because $\Sigma$ is positive definite and $u_a \ne 0$
($\norm{u_a} = 1$), and finite since $\E\norm{x}^2 < \infty$; $\mu_8(U) = \max_a \E y_a^8/\lambda_a^4 < \infty$ by the
integrability paragraph. The vectors $y_t = U\T x_t$ are i.i.d.\ copies of $y$ ($x_t$ i.i.d.\ copies of $x$, $U$ fixed or
independent of the sample), and the matrix $B$ of \cref{thm:known} built from $y$ is the matrix $B$ of
\cref{thm:oracle}. The matrix $\Bhat$ is the estimator of \cref{thm:known}(c) with $k = \ceil{8\log(n^2/\delta)} \le T$.
So \cref{thm:known}(d) applies: on an event $\Omega_U$ of probability at least $1-\delta$,
\[
  \abs*{m^{\Bhat}(v) - m^{B}(v)} \le 6\sqrt{\mu_8(U)/\floor{T/k}}\; s(v)^2
  \qquad\text{for every } v \text{ with } s(v) > 0 .
\]
Now take any $w\in\R^n$ and $v = U\T w$. If $v = 0$ then $w = 0$, $m^{\Bhat}(0) = 0 = \mfour(0)$, and the claimed
inequality reads $0 \le 0 + 0$. If $v \ne 0$ then $s(v) = \sum_a \lambda_a v_a^2 > 0$ (all $\lambda_a > 0$), and on
$\Omega_U$, by the triangle inequality and the definition of $\beta_U$,
\[
  \abs*{m^{\Bhat}(v) - \mfour(w)}
  \le \abs*{m^{\Bhat}(v) - m^{B}(v)} + \abs*{m^{B}(v) - \mfour(w)}
  \le 6\sqrt{\mu_8(U)/\floor{T/k}}\; s(v)^2 + \beta_U(w).
\]
This holds simultaneously for all $w$ on the single event $\Omega_U$.

\emph{Random $U$ independent of the sample.} Conditionally on $U = U_0$ the sample is still i.i.d.\ with the law of
$x$, so the argument above gives conditional probability at least $1-\delta$ for every $U_0$, which is the
conditional statement asserted. For an unconditional version one would average over the law of $U$; this needs
joint measurability of the event in $(U, \text{sample})$, which holds because both sides are continuous in $w$, so
that ``for all $w$'' may be restricted to $w\in\Q^n$, and each side is a Borel function of $(U,\text{sample})$. We
give this measurability argument only in outline; the statement asserts the conditional version, which does not
need it.
\end{proof}

\begin{proof}[Proof of part (c): elliptical-type laws]
Let $\K = (1+\zeta)\Sym(\Sigma)$ with $\zeta > -1$. By \eqref{eq:appL05-core},
\[
  \sum_{i,j,k,l} U_{ia}U_{jb}U_{kc}U_{ld}\,\Sigma_{ij}\Sigma_{kl} = A_{ab}A_{cd}
  \qquad\text{with } A = U\T\Sigma U,
\]
and similarly for the other two pairings, so $\K^U = (1+\zeta)\Sym(A)$. Hence
$B_{ab} = \K^U_{aabb} = (1+\zeta)(A_{aa}A_{bb} + 2A_{ab}^2)$, $B_{aa} = 3(1+\zeta)A_{aa}^2$, and
\begin{align*}
  m^{B}(v)
  &= 3(1+\zeta)\sum_{a\ne b}(A_{aa}A_{bb} + 2A_{ab}^2)\, v_a^2 v_b^2 + 3(1+\zeta)\sum_a A_{aa}^2 v_a^4 \\
  &= 3(1+\zeta)\Bigl[\Bigl(\sum_a A_{aa} v_a^2\Bigr)^2 + 2\sum_{a\ne b} A_{ab}^2 v_a^2 v_b^2\Bigr] \\
  &= 3(1+\zeta)\Bigl[(v\T\Adg v)^2 + 2\sum_{a\ne b} (\Aoff)_{ab}^2 v_a^2 v_b^2\Bigr],
\end{align*}
since $(\Aoff)_{ab} = A_{ab}$ for $a\ne b$. Also
$\mfour(w) = \inner{\K}{w^{\ot 4}} = (1+\zeta)\sum_{a,b,c,d}\Sym(A)_{abcd}\, v_a v_b v_c v_d = 3(1+\zeta)(v\T A v)^2$
(each of the three pairings gives $(v\T A v)^2$).

\emph{Bias bound.} Put $p = v\T A v$, $q = v\T\Adg v$, $\eta = v\T\Aoff v = p - q$ and
$S = \sum_{a\ne b}(\Aoff)_{ab}^2 v_a^2 v_b^2 \ge 0$. Then $\beta_U(w) = 3(1+\zeta)\abs{p^2 - q^2 - 2S}$ (using
$1+\zeta > 0$). We bound the pieces.
\begin{itemize}
  \item $A = U\T\Sigma U$ is positive definite with $\opnorm{A} = \opnorm{\Sigma}$, so $0 \le p \le \opnorm{\Sigma}\norm{v}^2$
  and $0 \le q = \sum_a A_{aa} v_a^2 \le (\max_a A_{aa})\norm{v}^2 \le \opnorm{\Sigma}\norm{v}^2$
  ($A_{aa} = e_a\T A e_a \le \opnorm{A}$).
  \item $\abs{\eta} = \abs{v\T\Aoff v} \le \opnorm{\Aoff}\norm{v}^2$ ($\Aoff$ is symmetric).
  \item $S \le \bigl(\max_{a\ne b}(\Aoff)_{ab}^2\bigr)\sum_{a\ne b} v_a^2 v_b^2
  \le \bigl(\max_{a\ne b}(\Aoff)_{ab}^2\bigr)\bigl(\sum_a v_a^2\bigr)^2 = \bigl(\max_{a\ne b}(\Aoff)_{ab}^2\bigr)\norm{v}^4$.
\end{itemize}
Hence $p^2 - q^2 = (p-q)(p+q) = \eta(p+q)$ satisfies $\abs{p^2 - q^2} \le \opnorm{\Aoff}\cdot 2\opnorm{\Sigma}\norm{v}^4$, and
therefore
\[
  -2\opnorm{\Sigma}\opnorm{\Aoff}\norm{v}^4 - 2\bigl(\max_{a\ne b}(\Aoff)_{ab}^2\bigr)\norm{v}^4
  \;\le\; p^2 - q^2 - 2S \;\le\; 2\opnorm{\Sigma}\opnorm{\Aoff}\norm{v}^4 .
\]
With $\norm{v} = \norm{w}$,
\[
  \beta_U(w) \le 3(1+\zeta)\Bigl[2\opnorm{\Sigma}\opnorm{\Aoff} + 2\max_{a\ne b}(\Aoff)_{ab}^2\Bigr]\norm{w}^4,
\]
as stated. (Bounding $(v\T\Aoff v)^2$ and $2(v\T\Aoff v)(v\T\Adg v)$ separately would only give
$4\opnorm{\Sigma}\opnorm{\Aoff}$, since $\opnorm{\Aoff} \le 2\opnorm{\Sigma}$; the factorization $p^2 - q^2 = \eta(p+q)$ is
what yields the stated constant.)
If $U$ diagonalizes $\Sigma$, then $A$ is diagonal, $\Aoff = 0$ and the bound is $0$, so $\beta_U \equiv 0$.
\end{proof}

\begin{proof}[Proof of part (d): a bias-free basis in the sign-symmetric model]
Let $x = U_0 y_0$ with $U_0$ orthogonal and $y_0$ sign-symmetric. With $U = U_0$, $y = U_0\T x = y_0$ is sign-symmetric,
so $\beta_{U_0} \equiv 0$ by part (a).
\emph{Diagonalization of $\Sigma$:} $U_0\T\Sigma U_0 = \E[y_0 y_0\T]$; for $a\ne b$, flipping coordinate $a$ gives
$\E[y_{0a}y_{0b}] = -\E[y_{0a}y_{0b}] = 0$ (integrable since $\E\norm{y_0}^2 = \E\norm{x}^2 < \infty$), so
$U_0\T\Sigma U_0$ is diagonal.
\emph{$\G(\K)$ and $\E[\G(\Khat)]$} ($\Khat = \frac1T\sum_t x_t^{\ot 4}$ with $x_t$ i.i.d.\ copies of $x$, any $T\ge 1$, as
in \cref{prop:gram}): the hypotheses of \cref{prop:gram} hold ($\E x = 0$ and $\E\norm{x}^8 < \infty$ by the Setting), and
$x = U_0 y_0$ is exactly the hypothesis of \cref{prop:gram}(e). \Cref{prop:gram}(e) gives
$\G(\K) = U_0\diag(\omega_1,\dots,\omega_n)U_0\T$ and $\E[\G(\Khat)]$ diagonal in the basis $U_0$, i.e., $U_0$ diagonalizes both.
\end{proof}

\subsection{Proof of \cref{prop:misalign}}\label{app:L09}

\begin{proof}
Recall that $m_V(w) = m^{B^V}(V\T w)$ with $B^V_{ab} = \E[\inner{v_a}{x}^2\inner{v_b}{x}^2]$, that
$\beta_V(w) = \abs{\mfour(w) - m_V(w)}$, and that $\dist(V,U) = \min_{P\in\mathfrak{S}_n}\opnorm{V - UP}$, where
$\mathfrak{S}_n$ is the group of signed permutation matrices.

\paragraph{Finiteness.} $\E\norm{x}^8 < \infty$ gives $\E\inner{u}{x}^4 \le \E\norm{x}^4 < \infty$ for $\norm{u} = 1$, so
$M_4 < \infty$, and all entries of $\K$ are finite.

\paragraph{Step 1: part (a).}
Fix $V$ and $w$, put $y' = V\T x$ and $v' = V\T w$, and let $\K^V_{abcd} = \E[y'_a y'_b y'_c y'_d]$ (finite, since
$\abs{y'_a y'_b y'_c y'_d} \le \norm{y'}^4 = \norm{x}^4$); $\K^V$ is symmetric in its four indices and
$B^V_{ab} = \E[\inner{v_a}{x}^2\inner{v_b}{x}^2] = \K^V_{aabb}$. Let $\chi_{abcd} = 1$ if every index value occurring in
$(a,b,c,d)$ occurs an even number of times, and $\chi_{abcd} = 0$ otherwise.

\emph{(i) The even-core form as a masked sum.} The multiplicities of the values in a $4$-tuple are positive integers
summing to $4$, so all of them are even only for the patterns $4$ and $2+2$. The tuples $(a,a,a,a)$ contribute
$\sum_a \K^V_{aaaa} (v'_a)^4 = \sum_a B^V_{aa} (v'_a)^4$. For an unordered pair $\set{a,b}$, $a\ne b$, there are
$\binom42 = 6$ ordered tuples in which $a$ and $b$ each occur twice; by symmetry each has $\K^V$-entry
$\K^V_{aabb} = B^V_{ab}$ and monomial $(v'_a)^2(v'_b)^2$, so these contribute
$6\sum_{a<b}B^V_{ab}(v'_a)^2(v'_b)^2 = 3\sum_{a\ne b}B^V_{ab}(v'_a)^2(v'_b)^2$. Hence
\[
  \sum_{a,b,c,d}\chi_{abcd}\,\K^V_{abcd}\, v'_a v'_b v'_c v'_d = m^{B^V}(v') = m_V(w).
\]
(This uses only $\E\norm{x}^4 < \infty$ and no symmetry of the law.)

\emph{(ii) Averaging over signs.} For a sign matrix $D$ with diagonal $(D_1,\dots,D_n)$,
$\inner{VDV\T w}{x} = w\T V D V\T x = \sum_a D_a v'_a y'_a$, hence
\[
  \mfour(VDV\T w) = \E_x\Bigl(\sum_a D_a v'_a y'_a\Bigr)^4 = \sum_{a,b,c,d} D_aD_bD_cD_d\, v'_a v'_b v'_c v'_d\, \K^V_{abcd}
\]
(a finite sum). For independent uniform signs, $\E_D[D_aD_bD_cD_d] = \prod_e \E[D_e^{c_e}]$, where $c_e$ is the number
of occurrences of the value $e$ in $(a,b,c,d)$; this is $1$ if every $c_e$ is even and $0$ otherwise, i.e., it equals
$\chi_{abcd}$. Therefore
$\E_D\,\mfour(VDV\T w) = \sum_{a,b,c,d}\chi_{abcd}\,\K^V_{abcd}\, v'_a v'_b v'_c v'_d = m_V(w)$ by (i).

\paragraph{Step 2: signed permutations preserve the model.}
Let $x = Uy$ with $y$ sign-symmetric and let $P = \Pi D_0 \in \mathfrak{S}_n$. Then $x = (UP)(P\T y)$, $UP$ is
orthogonal, and $y'' \defeq P\T y$ is sign-symmetric: for a sign matrix $D$, $D P\T y = P\T (P D P\T) y$, and
$PDP\T = \Pi (D_0 D D_0)\Pi\T = \Pi D \Pi\T$ is again a sign matrix (conjugating a diagonal matrix by a permutation
matrix permutes its diagonal entries), so $(PDP\T)y$ has the law of $y$ and $Dy''$ has the law of $P\T y = y''$. Since
$\mathfrak{S}_n$ is finite, the minimum defining $\dist(V,U)$ is attained at some $P_*$; put $U' = UP_*$, so that
$x = U'y''$ with $y''$ sign-symmetric and $\opnorm{V - U'} = \dist(V,U) \eqqcolon \rho$.

\paragraph{Step 3: invariance of $\mfour$ under $U'DU'^{\top}$.}
For a sign matrix $D$, $U'DU'^{\top} x = U'Dy''$ has the law of $U'y'' = x$. As $U'DU'^{\top}$ is symmetric,
\[
  \mfour(U'DU'^{\top} w) = \E\inner{U'DU'^{\top} w}{x}^4 = \E\inner{w}{U'DU'^{\top} x}^4 = \E\inner{w}{x}^4 = \mfour(w).
\]
Averaging over $D$: $\mfour(w) = \E_D\,\mfour(U'DU'^{\top} w)$.

\paragraph{Step 4: a Lipschitz bound for $\mfour$.}
For $h, p, q, r\in\R^n$, by the generalized H\"older inequality with four exponents equal to $4$,
\begin{multline*}
  \E\abs*{\inner{h}{x}\inner{p}{x}\inner{q}{x}\inner{r}{x}}
  \le \bigl(\E\inner{h}{x}^4\bigr)^{1/4}\bigl(\E\inner{p}{x}^4\bigr)^{1/4}\bigl(\E\inner{q}{x}^4\bigr)^{1/4}\bigl(\E\inner{r}{x}^4\bigr)^{1/4}
  \\ \le M_4\norm{h}\norm{p}\norm{q}\norm{r}
\end{multline*}
(since $\E\inner{h}{x}^4 \le M_4\norm{h}^4$ by homogeneity). For $a, b\in\R^n$, with $\alpha = \inner{a}{x}$ and
$\gamma = \inner{b}{x}$, $\alpha^4 - \gamma^4 = (\alpha-\gamma)(\alpha^3 + \alpha^2\gamma + \alpha\gamma^2 + \gamma^3)$, so
\[
  \abs{\mfour(a) - \mfour(b)} \le M_4\norm{a-b}\bigl(\norm{a}^3 + \norm{a}^2\norm{b} + \norm{a}\norm{b}^2 + \norm{b}^3\bigr).
\]

\paragraph{Step 5: part (b).}
By Steps 1 and 3,
$\beta_V(w) = \abs*{\E_D\bigl[\mfour(U'DU'^{\top} w) - \mfour(VDV\T w)\bigr]} \le \max_D\abs{\mfour(a_D) - \mfour(b_D)}$,
with $a_D = U'DU'^{\top} w$ and $b_D = VDV\T w$. The matrices $U'DU'^{\top}$ and $VDV\T$ are orthogonal, so
$\norm{a_D} = \norm{b_D} = \norm{w}$. Also
$U'DU'^{\top} - VDV\T = (U'-V)DU'^{\top} + VD(U'-V)\T$, whose operator norm is at most $2\rho$ ($D$, $U'$, $V$ have
operator norm $1$), hence $\norm{a_D - b_D} \le 2\rho\norm{w}$. By Step 4,
$\abs{\mfour(a_D) - \mfour(b_D)} \le M_4\cdot 2\rho\norm{w}\cdot 4\norm{w}^3 = 8M_4\rho\norm{w}^4$.

\paragraph{Step 6: part (c).}
The hypotheses of \cref{thm:oracle} hold: $n\ge 2$ and $\E\norm{x}^8 < \infty$ (Setting); $\E x = 0$, because $-y$ has
the law of $y$ (take the sign matrix $-I$) and $y$ is integrable ($\norm{y} = \norm{U\T x} = \norm{x}$ and
$\E\norm{x}^8 < \infty$), so $\E y = 0$ and $\E x = U\E y = 0$; $\Sigma$ is positive definite (assumed in (c)); $V$ is
independent of the i.i.d.\ sample; $k\le T$. \Cref{thm:oracle}(b), applied with the basis $V$ and parameter
$\delta_0$, gives on an event of conditional probability at least $1-\delta_0$, for all $w$,
\[
  \abs*{m^{\Bhat}(v) - \mfour(w)} \le 6\sqrt{\mu_8(V)/\floor{T/k}}\; s(v)^2 + \beta_V(w),
\]
where $\beta_V$ is the same quantity as here (\cref{thm:oracle} defines $\beta_U(w) = \abs{\mfour(w) - m^{B}(U\T w)}$
with $B$ computed in the basis at hand). Inserting part (b) concludes the proof.
\end{proof}

\subsection{Proof of \cref{prop:bulk}}\label{app:L10}

\begin{proof}
Recall $\Hr = \set{\operatorname{blockdiag}(D,Q) : D \text{ an } r\times r \text{ sign matrix},\ Q\in\Orth(n-r)}$,
$\Nr = \set{\operatorname{blockdiag}(P,Q) : P \text{ an } r\times r \text{ signed permutation matrix},\ Q\in\Orth(n-r)}$
and $\dist_r(V,U) = \min_{h\in\Nr}\opnorm{V - Uh}$.

\paragraph{Step 1: $\Nr$ normalizes $\Hr$; preservation of the model.}
Let $h = \operatorname{blockdiag}(P,Q)\in\Nr$ and $\gamma = \operatorname{blockdiag}(D,O)\in\Hr$. Then
$h\gamma h\T = \operatorname{blockdiag}(PDP\T, QOQ\T)$. Writing $P = \Pi D_0$ with $\Pi$ a permutation matrix and $D_0$ a sign
matrix, $PDP\T = \Pi D_0 D D_0 \Pi\T = \Pi D \Pi\T$, a diagonal matrix whose diagonal is a permutation of that of $D$,
hence a sign matrix; and $QOQ\T\in\Orth(n-r)$. So $h\gamma h\T\in\Hr$. Now let $x = Uy$ with $y$ invariant under $\Hr$, put
$U' = Uh$ (orthogonal) and $y'' = h\T y$, so that $x = U'y''$. Every $n\times n$ sign matrix $D'$ can be written
$D' = \operatorname{blockdiag}(D_1,D_2)$ with $D_1$ an $r\times r$ sign matrix and $D_2$ an $(n-r)\times(n-r)$ sign matrix,
which is orthogonal; hence $D'\in\Hr$, and $D'y'' = h\T(hD'h\T)y$. Since $hD'h\T\in\Hr$, $(hD'h\T)y$ has the law of $y$,
so $D'y''$ has the law of $h\T y = y''$. Thus $y''$ is sign-symmetric in the sense of \cref{prop:misalign}.

\paragraph{Step 2: part (a).}
$\E\norm{x}^8 < \infty$ and $n\ge 2$ are in the Setting, and by Step 1, $x = U'y''$ with $U'$ orthogonal and $y''$
sign-symmetric. \Cref{prop:misalign}(b), applied with the basis $U'$, gives
$\beta_V(w) \le 8M_4\dist(V,U')\norm{w}^4$, where
\[
  \dist(V,U') = \min_{P'}\opnorm{V - U'P'} \le \opnorm{V - U'} = \opnorm{V - Uh}
\]
(the minimum is over the $n\times n$ signed permutation matrices $P'$; take $P' = I$). Hence
$\beta_V(w) \le 8M_4\opnorm{V - Uh}\norm{w}^4$ for every $h\in\Nr$. The set $\Nr$ is compact (a finite union of copies
of the compact group $\Orth(n-r)$) and $h\mapsto\opnorm{V - Uh}$ is continuous, so the minimum over $h$ is attained and
equals $\dist_r(V,U)$; this gives (a). If $V = Uh$ with $h\in\Nr$, then $\dist_r(V,U) = 0$ and $\beta_V\equiv 0$.

\paragraph{Step 3: part (b), the model and $M_4$.}
The coordinate $y_1$ is symmetric with $\E y_1^2 = \E y_1^4 = 1$, and $y_2$ is standard normal, independent of $y_1$;
the law of $y$ is invariant under both coordinate sign flips, so the Model holds with $r = n = 2$ and $U = I$
($\mathcal{H}_2$ is the group of $2\times 2$ sign matrices), and all moments are finite. For $w = (w_1,w_2)$,
\[
  \mfour(w) = \E(w_1y_1 + w_2y_2)^4 = w_1^4\E y_1^4 + 6w_1^2w_2^2\,\E y_1^2\,\E y_2^2 + w_2^4\E y_2^4
  = w_1^4 + 6w_1^2w_2^2 + 3w_2^4 = 3\norm{w}^4 - 2w_1^4
\]
(odd cross moments vanish). Hence for $\norm{w} = 1$, $\mfour(w) = 3 - 2w_1^4$ lies in $[1,3]$, with maximum $3$ at
$w = (0,\pm1)$: $M_4 = 3$.

\paragraph{Step 4: part (b), the bias.}
Write $c = \cos\phi$, $s = \sin\phi$, $V = R(\phi)$, and for $w\in\R^2$ let $(a,b) = V\T w$ be its coordinates in the
basis $V$, so that $w_1 = \inner{e_1}{w} = \inner{V\T e_1}{(a,b)} = ca - sb$. By \cref{prop:misalign}(a),
$m_V(w) = \E_D\,\mfour(VDV\T w)$ with $D = \diag(D_1,D_2)$ uniform signs. The matrix $VDV\T$ is orthogonal, so
$\norm{VDV\T w} = \norm{w}$, and $(VDV\T w)_1 = \inner{V\T e_1}{DV\T w} = cD_1a - sD_2b$. Therefore
\[
  m_V(w) = 3\norm{w}^4 - 2\,\E_D(cD_1a - sD_2b)^4 = 3\norm{w}^4 - 2\bigl(c^4a^4 + 6c^2s^2a^2b^2 + s^4b^4\bigr)
\]
(the terms with an odd power of $D_1$ or $D_2$ have mean zero), while
\[
  \mfour(w) = 3\norm{w}^4 - 2(ca - sb)^4
  = 3\norm{w}^4 - 2\bigl(c^4a^4 - 4c^3s\,a^3b + 6c^2s^2a^2b^2 - 4cs^3\,ab^3 + s^4b^4\bigr).
\]
Subtracting, $\mfour(w) - m_V(w) = 8cs\cdot ab\,(c^2a^2 + s^2b^2)$. At the unit vector $w$ with $a = b = 1/\sqrt2$,
$\mfour(w) - m_V(w) = 8cs\cdot\frac12\cdot\frac12(c^2+s^2) = 2cs = \sin(2\phi)$. Hence
$\sup_{\norm{w}=1}\beta_V(w) \ge \sin(2\phi)$.

\paragraph{Step 5: part (b), the distance.}
The $2\times 2$ signed permutation matrices are the four rotations $R(j\pi/2)$, $j = 0,1,2,3$, and four reflections. For
a rotation, $\opnorm{R(\phi) - R(\psi)} = \opnorm{R(\phi-\psi) - I} = 2\abs{\sin((\phi-\psi)/2)}$ ($R(t) - I$ is
$2\sin(t/2)$ times an orthogonal matrix). For $0 < \phi \le \pi/4$ and $\psi = j\pi/2$ with $j = 1,2,3$, the angle
$(\phi-\psi)/2$ lies in $[-3\pi/4, -\pi/8]$, where $\abs{\sin} \ge \sin(\pi/8) \ge \sin(\phi/2)$; so the minimum over
rotations is $2\sin(\phi/2)$, attained at $j = 0$. For a reflection $P$, $R(\phi)P\T$ is a reflection $F$ (determinant
$-1$, orthogonal), which has eigenvalue $-1$, so $\opnorm{R(\phi) - P} = \opnorm{F - I} = 2 \ge 2\sin(\phi/2)$. Hence
$\dist_2(V,U) = 2\sin(\phi/2)$.

\paragraph{Step 6: part (b), the ratio.}
We have $\sin(2\phi) = 2\sin\phi\cos\phi = 4\sin(\phi/2)\cos(\phi/2)\cos\phi$, so
\[
  \frac{\sin(2\phi)}{\dist_2(V,U)} = 2\cos(\phi/2)\cos\phi \ge 2\cos(\pi/8)\cos(\pi/4) = 1.3065\ldots \ge \frac{13}{10}
  \qquad\text{for } 0 < \phi \le \pi/4
\]
(both cosines are decreasing on $[0,\pi/4]$).
\end{proof}

\subsection{Proof of \cref{thm:pca}}\label{app:L11}

\begin{proof}
The proof has five steps; Steps 2--4 prove part (a), and Step 5 proves part (b).

\paragraph{Step 1: mean and covariance.}
For $a\le r$ let $D^{(a)}\in\Hr$ flip the sign of coordinate $a$ only. Then $y_a$ has the law of $-y_a$, so
$\E y_a = 0$, and for $b\ne a$ (any $b\le n$) $y_ay_b$ has the law of $-y_ay_b$, so $\E[y_ay_b] = 0$. If $r < n$, let
$e = (y_{r+1},\dots,y_n)$ be the bulk; its law is invariant under $\Orth(n-r)$, in particular under $-I$ (so $\E e = 0$),
under coordinate sign flips (so $\E[e_ie_j] = 0$ for $i\ne j$) and under coordinate permutations (so $\E e_i^2$ does
not depend on $i$; call it $\sigma^2$). Hence $\E y = 0$, $\E[yy\T] = \diag(\theta_1,\dots,\theta_r,\sigma^2,\dots,\sigma^2)$,
$\E x = 0$ and $\Sigma = U\,\E[yy\T]\,U\T$ as stated; $\Sigma$ is positive definite since all $\theta_a$ and $\sigma^2$
are $>0$. Also $\E\norm{x}^8 = \E\norm{y}^8 < \infty$.

\paragraph{Step 2: eigenvectors of the spikes.}
Order the eigenvalues of $\Sigma$ as $l_1\ge\dots\ge l_n$, with $l_a = \theta_a$ for $a\le r$ and $l_j = \sigma^2$ for
$j > r$. For $a\le r$, $\min(l_{a-1} - l_a, l_a - l_{a+1}) \ge g > 0$ (with $l_0 = +\infty$; $l_{r+1} = \sigma^2$ if
$r < n$; and $l_{n+1} = -\infty$ if $a = r = n$), and $u_a$ is a unit eigenvector of $\Sigma$ for $l_a$. The column $v_a$
is a unit eigenvector of $\widehat{\Sigma}$ for its $a$-th largest eigenvalue. Let $s_a\in\set{-1,+1}$ be such that
$\inner{s_au_a}{v_a}\ge 0$. By the single-eigenvector form of the Davis--Kahan theorem
\citep[Corollary~1]{yu2015useful} (if $\widehat{v}\T v\ge 0$, then
$\norm{\widehat{v} - v} \le 2^{3/2}\opnorm{\widehat{\Sigma} - \Sigma}/\min(l_{j-1} - l_j, l_j - l_{j+1})$), applied to
$v = s_au_a$,
\[
  \norm{v_a - s_au_a} \le 2^{3/2}\eps/g \qquad\text{for every } a\le r .
\]
Let $V_r = [v_1,\dots,v_r]$, $U_r = [u_1,\dots,u_r]$ ($n\times r$) and $D = \diag(s_1,\dots,s_r)$. Then
\[
  \opnorm{V_r - U_rD} \le \fnorm{V_r - U_rD} = \Bigl(\sum_{a\le r}\norm{v_a - s_au_a}^2\Bigr)^{1/2}
  \le \sqrt r\, 2^{3/2}\eps/g \eqqcolon \tau .
\]
If $r = n$, then $h \defeq D\in\mathcal{N}_n$ and $\dist_n(V,U) \le \opnorm{V - UD} \le \tau \le 6\sqrt2\sqrt r\,\eps/g$
(since $2^{3/2}\le 6\sqrt2$), which is (a).

\paragraph{Step 3: the bulk block ($r < n$).}
Let $V_\perp = [v_{r+1},\dots,v_n]$ and $U_\perp = [u_{r+1},\dots,u_n]$ ($n\times(n-r)$), $N = U_r\T V_\perp$
($r\times(n-r)$) and $W = U_\perp\T V_\perp$ ($(n-r)\times(n-r)$). Since $V$ is orthogonal, $V_r\T V_\perp = 0$, so
$(U_rD)\T V_\perp = (U_rD - V_r)\T V_\perp$ and hence
$\opnorm{N} = \opnorm{D(U_rD)\T V_\perp} \le \opnorm{U_rD - V_r}\opnorm{V_\perp} \le \tau$;
also $\opnorm{N} \le \opnorm{U_r}\opnorm{V_\perp} = 1$. Since $UU\T = U_rU_r\T + U_\perp U_\perp\T = I$ and
$V_\perp\T V_\perp = I$,
\[
  N\T N + W\T W = V_\perp\T\bigl(U_rU_r\T + U_\perp U_\perp\T\bigr)V_\perp = I_{n-r}.
\]
Let $W = QS$ be a polar decomposition: $S = (W\T W)^{1/2}$ positive semidefinite and $Q\in\Orth(n-r)$ (it exists for
every real square matrix). The eigenvalues of $S$ are $c_i = (1-\nu_i^2)^{1/2}\in[0,1]$, where $\nu_i^2\in[0,1]$ are the
eigenvalues of $N\T N$, so $\nu_i\le\opnorm{N}$. Then
\[
  \opnorm{W - Q} = \opnorm{Q(S - I)} = \max_i(1 - c_i) \le \max_i(1 - c_i^2) = \max_i\nu_i^2 = \opnorm{N}^2
\]
(for $c\in[0,1]$, $1 - c\le 1 - c^2$). Finally $V_\perp = UU\T V_\perp = U_rN + U_\perp W$, so
\[
  V_\perp - U_\perp Q = U_rN + U_\perp(W - Q),\qquad
  \opnorm{V_\perp - U_\perp Q} \le \opnorm{N} + \opnorm{N}^2 \le 2\opnorm{N} \le 2\tau
\]
(using $\opnorm{N}\le 1$).

\paragraph{Step 4: part (a) ($r < n$).}
Put $h = \operatorname{blockdiag}(D,Q)$; $D$ is an $r\times r$ sign matrix, in particular a signed permutation matrix,
and $Q\in\Orth(n-r)$, so $h\in\Nr$ and $Uh = [U_rD, U_\perp Q]$. For a block matrix $[A,B]$ and a unit vector $(p,q)$,
$\norm{Ap + Bq} \le \opnorm{A}\norm{p} + \opnorm{B}\norm{q} \le (\opnorm{A}^2 + \opnorm{B}^2)^{1/2}$, so
$\opnorm{[A,B]}\le\opnorm{A} + \opnorm{B}$. Hence
\[
  \dist_r(V,U) \le \opnorm{V - Uh} \le \opnorm{V_r - U_rD} + \opnorm{V_\perp - U_\perp Q} \le \tau + 2\tau
  = 3\sqrt r\, 2^{3/2}\eps/g = 6\sqrt2\,\sqrt r\,\eps/g .
\]

\paragraph{Step 5: part (b).}
Condition on $\widehat{\Sigma}$; then $V$ is a fixed orthogonal matrix and the sample is still i.i.d.\ with the law of
$x$. The hypotheses of \cref{thm:oracle} hold ($n\ge 2$; $\E x = 0$, $\E\norm{x}^8 < \infty$ and $\Sigma$ positive
definite by Step 1; $V$ independent of the sample; $k\le T$), so by \cref{thm:oracle}(b), with conditional probability
at least $1-\delta$, for all $w$, with $v = V\T w$,
\[
  \abs*{m^{\Bhat}(v) - \mfour(w)} \le 6\sqrt{\mu_8(V)/\floor{T/k}}\; s(v)^2 + \beta_V(w).
\]
\emph{The statistical term.} With $\lambda_a = v_a\T\Sigma v_a$ ($v_a$ the $a$-th column of $V$),
$\mu_8(V) = \max_a\E\inner{v_a}{x}^8/\lambda_a^4 \le \mu_*$ by definition of $\mu_*$, and
$s(v) = \sum_a\lambda_a(V\T w)_a^2 \le (\max_a\lambda_a)\norm{V\T w}^2 \le \opnorm{\Sigma}\norm{w}^2$. So the first term
is at most $6\sqrt{\mu_*/\floor{T/k}}\,\opnorm{\Sigma}^2\norm{w}^4$.

\emph{The bias term.} By \cref{prop:bulk}(a) (its Model is the present Setting),
$\beta_V(w)\le 8M_4\dist_r(V,U)\norm{w}^4$. For $\norm{u} = 1$,
\[
  \E\inner{u}{x}^4 \le \bigl(\E\inner{u}{x}^8\bigr)^{1/2} \le \mu_*^{1/2}(u\T\Sigma u)^2 \le \mu_*^{1/2}\opnorm{\Sigma}^2,
\]
so $M_4\le\sqrt{\mu_*}\,\opnorm{\Sigma}^2$. By part (a) with $\eps = \opnorm{\widehat{\Sigma} - \Sigma}$,
$\dist_r(V,U)\le 6\sqrt2\sqrt r\,\opnorm{\widehat{\Sigma} - \Sigma}/g$. Hence
\[
  \beta_V(w) \le 48\sqrt2\,\sqrt{\mu_*r}\,\bigl(\opnorm{\widehat{\Sigma} - \Sigma}/g\bigr)\,\opnorm{\Sigma}^2\norm{w}^4 .
\]
Adding the two terms gives (b).
\end{proof}


\subsection{Proof of \cref{thm:factor-lower}}\label{app:L12}

\begin{proof}
\par\smallskip\noindent\textbf{Conventions.}\enspace
$\log$ is natural; $\norm{\cdot}$ is the Euclidean norm; $m\defeq n-1$; for $P\ll Q$, $\KL(P\|Q)=\int\log(dP/dQ)\,dP$,
which is $K(P,Q)$ in \citet{tsybakov2009}.

\par\smallskip\noindent\textbf{Step 1 (the setting: $N_u$ is in the setting of \cref{thm:pca} with $r=1$).}\enspace
Fix a unit $u$ and complete it to an orthonormal basis, giving an orthogonal $U$ whose first column is $u$. Let
$D=\diag(\theta,\sigma^2,\dots,\sigma^2)$. Then
\[
  UDU\T=\sigma^2UU\T+(\theta-\sigma^2)uu\T=\sigma^2I+g\,uu\T=\Sigma_u .
\]
Let $y\sim N(0,D)$. Then $x=Uy\sim N(0,UDU\T)=N_u$, and $\E\norm{y}^8<\infty$ (Gaussian). Invariance under
$\mathcal H_1$ (the group $\mathcal H_1$ of \cref{sec:prelim}): for $h=\operatorname{blockdiag}(\varsigma,Q)$ with $\varsigma\in\{\pm1\}$ and
$Q\in\Orth(n-1)$, $hy\sim N(0,hDh\T)$ and $hDh\T=\operatorname{blockdiag}(\varsigma^2\theta,\sigma^2QQ\T)=D$, so $hy$ has the law
of $y$. The hypotheses of \cref{thm:pca} with $r=1$: $1\le r\le n$ ($n\ge65$) and $\theta_1=\theta>\sigma^2>0$. With
$r=1$ there is no index $a<r$, so the eigengap is $\theta_1-\sigma^2=g$. The eigenvalues of $\Sigma_u$ are $\theta$
(on $u$) and $\sigma^2$ (on $u^\perp$). Since $\theta>\sigma^2>0$, $\opnorm{\Sigma_u}=\theta$ and $\Sigma_u$ is positive
definite. For $w\ne0$, $\inner{w}{x}\sim N(0,\tau_w)$ with $\tau_w=w\T\Sigma_uw>0$. A centred normal variable with variance
$\tau$ has fourth moment $3\tau^2$ and eighth moment $105\tau^4$ (because $7\cdot5\cdot3\cdot1=105$). So
$m_{4,u}(w)=3(w\T\Sigma_uw)^2$, as in the setting, and $\E\inner{w}{x}^8/(w\T\Sigma_uw)^4=105$ for every $w\ne0$. The
supremum is therefore $105$.

\par\smallskip\noindent\textbf{Step 2 (separation, first display of part (a)).}\enspace
Let $\inner{u}{u'}=\cos\vartheta$ with $0\le\vartheta\le\pi/2$. For $\norm{w}=1$, put $a=\inner{u}{w}$ and
$b=\inner{u'}{w}$. Then $w\T\Sigma_uw=\sigma^2+ga^2$ and, by the difference of squares,
\[
  m_{4,u}(w)-m_{4,u'}(w)=3\bigl[(\sigma^2+ga^2)^2-(\sigma^2+gb^2)^2\bigr]=3g(a^2-b^2)\bigl(2\sigma^2+g(a^2+b^2)\bigr).
\]
If $\vartheta=0$ the claimed bound is $0$ and holds trivially. If $\vartheta>0$ then $u'\ne u$. Also $u'\ne-u$, because
$-u$ would give $\cos\vartheta=-1$ and $\vartheta=\pi$, which is outside $[0,\pi/2]$. So
$e_2\defeq(u'-\cos(\vartheta)u)/\sin\vartheta$ is well defined, and it is a unit vector orthogonal to $e_1\defeq u$:
$\norm{u'-\cos(\vartheta)u}^2=1-2\cos^2\vartheta+\cos^2\vartheta=\sin^2\vartheta$. We have
$u'=\cos(\vartheta)e_1+\sin(\vartheta)e_2$. Take $w=\cos(\phi)e_1+\sin(\phi)e_2$ with $\phi=\pi/4+\vartheta/2$. Then
$\norm{w}=1$, $a=\cos\phi$, $b=\cos\vartheta\cos\phi+\sin\vartheta\sin\phi=\cos(\phi-\vartheta)$, and
\[
  a^2-b^2=-\sin(2\phi-\vartheta)\sin\vartheta=-\sin\vartheta,\qquad
  a^2+b^2=1+\cos(2\phi-\vartheta)\cos\vartheta=1
\]
(product-to-sum identities, and $2\phi-\vartheta=\pi/2$). Hence
$\abs{m_{4,u}(w)-m_{4,u'}(w)}=3g\sin(\vartheta)(2\sigma^2+g)=3g(\theta+\sigma^2)\sin\vartheta$, because
$2\sigma^2+g=\theta+\sigma^2$. The supremum is at least this value. (The argument uses $n\ge2$.)

\par\smallskip\noindent\textbf{Step 3 (Kullback--Leibler divergence, second display of part (a)).}\enspace
\emph{Determinants.} $\det\Sigma_u=\theta\,\sigma^{2(n-1)}$, the product of the eigenvalues from Step~1. This does not
depend on $u$, so $\det\Sigma_u=\det\Sigma_{u'}$. \emph{Inverse.} Let $B\defeq\sigma^{-2}\bigl(I-(g/\theta)u'u'^{\top}\bigr)$.
Then
\[
  \Sigma_{u'}B=I+u'u'^{\top}\Bigl[\frac g{\sigma^2}-\frac g\theta-\frac{g^2}{\sigma^2\theta}\Bigr]
  =I+u'u'^{\top}\cdot\frac{g(\theta-\sigma^2-g)}{\sigma^2\theta}=I,
\]
so $B=\Sigma_{u'}^{-1}$. \emph{Trace.}
\[
  \tr(B\Sigma_u)=\sigma^{-2}\Bigl[n\sigma^2+g-\frac g\theta\sigma^2-\frac{g^2}\theta\inner{u}{u'}^2\Bigr]
  =n+\frac g{\sigma^2\theta}\bigl[\theta-\sigma^2-g\cos^2\vartheta\bigr]=n+\frac{g^2\sin^2\vartheta}{\sigma^2\theta}.
\]
\emph{The Gaussian divergence formula.} For positive definite $A$ and $C$, the densities $p_A$, $p_C$ of $N(0,A)$,
$N(0,C)$ satisfy
\[
  \log\frac{p_A(x)}{p_C(x)}=\frac12\log\frac{\det C}{\det A}-\frac12x\T A^{-1}x+\frac12x\T C^{-1}x,
\]
a quadratic polynomial in $x$, hence integrable under $N(0,A)$; with $\E_A[x\T A^{-1}x]=\tr(A^{-1}A)=n$ and
$\E_A[x\T C^{-1}x]=\tr(C^{-1}A)$,
\[
  \KL\bigl(N(0,A)\|N(0,C)\bigr)=\E_A\log\frac{p_A}{p_C}=\frac12\Bigl[\tr(C^{-1}A)-n+\log\frac{\det C}{\det A}\Bigr].
\]
With $A=\Sigma_u$, $C=\Sigma_{u'}$ (equal determinants, trace above) it gives
$\KL(N_u\|N_{u'})=g^2\sin^2\vartheta/(2\sigma^2\theta)$, for every $\vartheta$. \emph{Products.} The density ratio of the
$T$-fold products at $(x_1,\dots,x_T)$ is the product of the ratios, so its logarithm is the sum of $T$ terms
$\log(p_A(x_t)/p_C(x_t))$, each integrable with expectation $\KL(N_u\|N_{u'})$ under $N_u^{\ot T}$; hence
\[
  \KL\bigl(N_u^{\ot T}\|N_{u'}^{\ot T}\bigr)=\frac{Tg^2\sin^2\vartheta}{2\sigma^2\theta}.
\]
All $N_u$ are nondegenerate Gaussians, so they are mutually absolutely continuous, and so are their $T$-fold products.

\par\smallskip\noindent\textbf{Step 4 (packing).}\enspace
$m=n-1\ge64\ge8$. The Varshamov--Gilbert bound \citep[Lemma~2.9]{tsybakov2009} gives
$\omega^{(0)}=0,\omega^{(1)},\dots,\omega^{(M)}\in\{0,1\}^m$ with Hamming distance $H(\omega^{(j)},\omega^{(k)})\ge m/8$
for all $0\le j<k\le M$, and $M\ge2^{m/8}\ge2^8=256$. Let
\[
  \rho^2\defeq\frac{m\log2\cdot\sigma^2\theta}{256\,Tg^2}\quad(>0),
\]
which is $\le1/4$ by Step~6. Define
\[
  u_\omega\defeq\Bigl(\sqrt{1-\rho^2},\ \frac{\rho(2\omega_1-1)}{\sqrt m},\ \dots,\ \frac{\rho(2\omega_m-1)}{\sqrt m}\Bigr)\in\R^n .
\]
Unit: $\norm{u_\omega}^2=1-\rho^2+m\cdot\rho^2/m=1$. For $\omega,\omega'$ with Hamming distance $H=H(\omega,\omega')$, the
tail coordinates differ by $\pm2\rho/\sqrt m$ exactly on the $H$ differing positions, so
\[
  \norm{u_\omega-u_{\omega'}}^2=\frac{4\rho^2H}m,\qquad
  \cos\vartheta\defeq\inner{u_\omega}{u_{\omega'}}=1-\frac{\norm{u_\omega-u_{\omega'}}^2}2=1-\frac{2\rho^2H}m .
\]
\emph{Angles.} Since $0\le H\le m$ and $\rho^2\le1/4$, we get $1/2\le\cos\vartheta\le1$. So $\vartheta$ lies in
$[0,\pi/3]$, which is inside $[0,\pi/2]$, for every pair of packing vectors (including pairs with $\omega^{(0)}$).
Part (a) therefore applies to all pairs used. \emph{Bounds on $\sin\vartheta$.}
$\sin^2\vartheta=(1-\cos\vartheta)(1+\cos\vartheta)$. Upper bound: $1+\cos\vartheta\le2$, so
$\sin^2\vartheta\le2(1-\cos\vartheta)=\norm{u-u'}^2=4\rho^2H/m\le4\rho^2$. Lower bound (distinct packing points,
$H\ge m/8$): $1-\cos\vartheta=2\rho^2H/m\ge\rho^2/4$ and $1+\cos\vartheta\ge3/2$, so $\sin^2\vartheta\ge3\rho^2/8$, that is,
$\sin\vartheta\ge\sqrt3\,\rho/(2\sqrt2)$. (Equivalently $\sin\vartheta=\norm{u-u'}\cos(\vartheta/2)$, and
$\cos(\vartheta/2)\ge\cos(\pi/6)=\sqrt3/2$.)

\par\smallskip\noindent\textbf{Step 5 (separation and divergence on the packing).}\enspace
Write $u_j\defeq u_{\omega^{(j)}}$ and $P_j\defeq N_{u_j}^{\ot T}$, $j=0,\dots,M$. Let
$d(u,u')\defeq\sup_{\norm{w}=1}\abs{m_{4,u}(w)-m_{4,u'}(w)}$. This is finite, because each $m_{4,u}$ is a polynomial on
a compact sphere. It is symmetric, vanishes on the diagonal and satisfies the triangle inequality, so it is a
semi-distance (indeed a metric) on $\Theta\defeq\{u_0,\dots,u_M\}$. For $j\ne k$, Steps~2 and~4 give
\[
  d(u_j,u_k)\ge3g(\theta+\sigma^2)\cdot\frac{\sqrt3\,\rho}{2\sqrt2}=2s,\qquad
  s\defeq\frac{3\sqrt3}{4\sqrt2}\,g(\theta+\sigma^2)\rho>0 .
\]
For $j\ge1$, Steps~3 and~4 give (the pair $(j,0)$ has $H\le m$)
\[
  \KL(P_j\|P_0)=\frac{Tg^2\sin^2\vartheta_{j0}}{2\sigma^2\theta}\le\frac{2Tg^2\rho^2}{\sigma^2\theta}
  =\frac{2m\log2}{256}=\frac1{16}\cdot\frac m8\log2\le\frac1{16}\log M,
\]
using $\log M\ge(m/8)\log2$. Hence $\frac1M\sum_{j=1}^M\KL(P_j\|P_0)\le\alpha\log M$ with $\alpha=1/16$, and
$0<1/16<1/8$.

\par\smallskip\noindent\textbf{Step 6 ($\rho^2\le1/4$ and the value of $s$).}\enspace
The hypothesis $T\ge m\sigma^2\theta/(92g^2)$ gives $\sigma^2\theta/(Tg^2)\le92/m$, so
\[
  \rho^2\le\frac{92\log2}{256}=0.24910\ldots\le\frac14 .
\]
(The exact threshold for $\rho^2\le1/4$ would be $T\ge m\log2\cdot\sigma^2\theta/(64g^2)$, where
$\log2/64=0.010830\ldots\le1/92=0.010870\ldots$.) Substituting $\rho$:
\[
  s=\frac{3\sqrt3}{4\sqrt2}\sqrt{\frac{\log2}{256}}\cdot g(\theta+\sigma^2)\sqrt{\frac{m\sigma^2\theta}{Tg^2}}
  =c\,(\theta+\sigma^2)\sqrt{\frac{m\sigma^2\theta}T},\qquad c\defeq\frac{3\sqrt3}{4\sqrt2}\sqrt{\frac{\log2}{256}} .
\]
Numerically, $3\sqrt3/(4\sqrt2)=0.918558\ldots$ and $\sqrt{\log2/256}=0.0520346\ldots$, so
$c=0.0477968\ldots\ge1/21=0.0476190\ldots$. The target threshold equals
\[
  \frac1{21}\Bigl(1+\frac{\sigma^2}\theta\Bigr)\sqrt{\frac{m\sigma^2}{\theta T}}\,\theta^2
  =\frac1{21}(\theta+\sigma^2)\sqrt{\frac{m\sigma^2\theta}T},
\]
since $\theta^2\cdot(1/\theta)\cdot\sqrt{1/\theta}=\sqrt\theta$. Hence
$s\ge\frac1{21}(1+\sigma^2/\theta)\sqrt{(n-1)\sigma^2/(\theta T)}\,\theta^2$. Note that $g$ cancels.

\par\smallskip\noindent\textbf{Step 7 (probability).}\enspace
$M\ge256$ gives $\sqrt M/(1+\sqrt M)\ge16/17$. It also gives $\log M\ge8\log2$, so
$\sqrt{2\alpha/\log M}\le\sqrt{(1/8)/(8\log2)}=0.150140\ldots$. Then
$1-2\alpha-\sqrt{2\alpha/\log M}\ge1-0.125-0.15015=0.72485$, and the bound of the Kullback version of the main theorem
on lower bounds \citep[Theorem~2.5]{tsybakov2009} is
$\ge(16/17)(0.72485)=0.6822\ldots\ge1/2$. This uses $n-1\ge64$; it is the only use of $n\ge65$ beyond $m\ge8$.

\par\smallskip\noindent\textbf{Step 8 (reduction to a $\Theta$-valued estimator; application of the main theorem on
lower bounds).}\enspace
Fix an estimator $\mhat$ in the sense of the statement. For each $j$, $L_j\defeq L_{u_j}(\mhat)$ is a measurable
$[0,\infty]$-valued function of the sample. Let $\psi$ be the smallest index $j$ attaining $\min_{0\le i\le M}L_i$
(the minimum of finitely many $[0,\infty]$ values is attained). Then
\[
  \{\psi=k\}=\bigcap_{i<k}\{L_k<L_i\}\cap\bigcap_{i>k}\{L_k\le L_i\},
\]
which is measurable. So $\tilde u\defeq u_\psi$ is a measurable map from the sample space $((\R^n)^T,\text{Borel})$
into the finite set $\Theta$ (discrete $\sigma$-algebra). The theorem \citep[Theorem~2.5]{tsybakov2009} is thus applied
to one Borel map from the sample into the finite set $\Theta$ of packing directions, which is an estimator with values
in $\Theta$ under the reading ``measurable function of the observations with values in $\Theta$'', the most
restrictive reading of the estimator class of that book. It applies to the family
$\{P_j:j=0,\dots,M\}$ with the semi-distance $d$ on $\Theta$. Its hypotheses are: $M\ge2$ ($M\ge256$);
$d(u_j,u_k)\ge2s$ for $j\ne k$ (Step~5); $P_j\ll P_0$ (Step~3); the average-divergence condition with
$\alpha=1/16\in(0,1/8)$ (Step~5). Its conclusion \citep[Theorem~2.5]{tsybakov2009}, specialised to $\tilde u$, gives
\[
  \max_{0\le j\le M}P_j\bigl(d(\tilde u,u_j)\ge s\bigr)\ge\frac{\sqrt M}{1+\sqrt M}\Bigl(1-2\alpha-\sqrt{\frac{2\alpha}{\log M}}\Bigr)
  \ge\frac12\qquad\text{(Step~7)},
\]
because the supremum over the finite $\Theta$ is a maximum. Fix $j^*$ attaining it.

\emph{Event inclusion:} $\{d(\tilde u,u_j)\ge s\}\subset\{L_j\ge s\}$. If $\psi=j$ then $d=0<s$, so the event fails.
If $\psi=k\ne j$, then for every unit $w$ we have
\[
  \abs{m_{4,u_k}(w)-m_{4,u_j}(w)}\le\abs{\mhat(w)-m_{4,u_k}(w)}+\abs{\mhat(w)-m_{4,u_j}(w)}\le L_k+L_j,
\]
because $\mhat(w)$ is real. Hence $2s\le d(u_k,u_j)\le L_k+L_j\le2L_j$ (minimality of $L_k$), so $L_j\ge s$. Both sides
are in $[0,\infty]$, so the inequality also holds when $L_j=\infty$. Therefore, with $u\defeq u_{j^*}$ (a unit vector,
by Step~4),
\[
  P_u\Bigl(L_u(\mhat)\ge\frac1{21}\Bigl(1+\frac{\sigma^2}\theta\Bigr)\sqrt{\frac{(n-1)\sigma^2}{\theta T}}\,\theta^2\Bigr)
  \ge P_u\bigl(L_u(\mhat)\ge s\bigr)\ge\frac12\qquad\text{(Step~6)}.
\]
This proves (b). \emph{Normalized form.} Dividing by $\opnorm{\Sigma_u}^2=\theta^2$ (Step~1) and using
$1+\sigma^2/\theta\ge1$, (b) says that for every estimator there is $u$ with
$P_u\bigl(L_u(\mhat)/\theta^2\ge\frac1{21}\sqrt{(n-1)\sigma^2/(\theta T)}\bigr)\ge\frac12$, so, under the hypothesis
$T\ge(n-1)\sigma^2\theta/(92g^2)$ of (b), no estimator has, for every $u$, an error below that level with probability
greater than $1/2$. The displayed bound equals $\frac1{21}(\theta+\sigma^2)\sqrt{(n-1)\sigma^2\theta/T}$: it contains no
factor $g$ ($g$ cancelled in Step~6), and the threshold $(n-1)\sigma^2\theta/(92g^2)$ is proportional to $1/g^2$.

\par\smallskip\noindent\textbf{Use of the hypotheses.}\enspace
$\theta>\sigma^2>0$: $g>0$ ($\rho>0$, $s>0$), positive definiteness (Steps~1 and~3), $\opnorm{\Sigma_u}=\theta$
(Step~1). $n\ge65$: $m\ge8$ for the Varshamov--Gilbert bound; $M\ge256$ for the $1/2$ (Step~7); $n\ge2$ for the
plane in Step~2. $T\ge m\sigma^2\theta/(92g^2)$: $\rho^2\le1/4$ (Step~6), which gives $\cos\vartheta\ge1/2$ (Step~4).
$T\ge1$ is used only to make the sample nonempty. The measurability of $L_u$ in the definition of an estimator is used
in Step~8.
\end{proof}

\subsection{Proof of \cref{thm:map}}\label{app:main}

\begin{proof}
All five items are assemblies of the preceding results; we verify the substitutions. The estimator $\Bhat$ in the
statement is the estimator of \cref{thm:known}(c) (same $k$, same $m=\floor{T/k}$, same blocks, same lower median).

\par\smallskip\noindent\textbf{Step 1 (the two classes).}\enspace
Let $P\in\Pcl$, $y\sim P$. Flipping coordinate $a$ shows $\E y_a=0$ and $\E[y_ay_b]=0$ for $a\ne b$ (integrable since
$\E y_a^2=1$), so $\E y=0$ and $\E[yy\T]=I_n$. Also
$\E\norm{y}^8=\E\bigl(\sum_ay_a^2\bigr)^4\le n^3\sum_a\E y_a^8<\infty$ (power-mean inequality). Let $Q\in\Qcl$,
$x=Uy\sim Q$. Then $\E x=U\E y=0$ ($y$ is sign-symmetric, in particular $-y$ has the law of $y$, and $y$ is
integrable), $\E[xx\T]=UI_nU\T=I_n$, and
$\E\norm{x}^8=\E\bigl(\sum_i\inner{e_i}{x}^2\bigr)^4\le n^3\sum_i\E\inner{e_i}{x}^8\le n^4\mu<\infty$. In both cases
$\Var(\inner{u}{x})=\norm{u}^2$.

\par\smallskip\noindent\textbf{Step 2 (item (i)).}\enspace
\emph{Upper bound.} Apply \cref{thm:known} to $y\sim P\in\Pcl$: $n\ge2$, $\lambda_a=1$,
$\mu_8=\max_a\E y_a^8\le\mu$. Take $\delta=1/n$, so
\[
  k=\ceil{8\log(n^3)}=\ceil{24\log n}\le24\log n+1\le25\log n
\]
(as $\log n\ge\log64>1$); the hypothesis $T\ge25\log n$ gives $T\ge k$. By \cref{thm:known}(d), with probability at
least $1-1/n$,
\[
  \sup_{v:\,s(v)>0}\frac{\abs{m^{\Bhat}(v)-m^B(v)}}{s(v)^2}\le36\sqrt{\frac{\mu_8\log(n/\delta)}T}
  =36\sqrt{\frac{2\mu_8\log n}T}\le36\sqrt2\sqrt{\frac{\mu\log n}T}\le51\sqrt{\frac{\mu\log n}T}
\]
($36\sqrt2=50.911\ldots$). Since $y$ is sign-symmetric, \cref{thm:known}(a) gives $m^B(v)=\E\inner{v}{y}^4=\mfour(v)$ and
$s(v)=\norm{v}^2$; restricting the supremum to $\norm{v}=1$ gives $\ell(m^{\Bhat})\le51\sqrt{\mu\log n/T}$ on that
event. The loss is a Borel function of the sample: each $\Bhat_{ab}$ is an order statistic of polynomials of the
sample, hence Borel; $v\mapsto m^{\Bhat}(v)-\mfour(v)$ is continuous, so $\ell$ is the supremum over a countable dense
subset of the sphere of Borel functions of the sample. Complexity and independence of $\mu$: \cref{thm:known}(d).
\emph{Lower bound.} This is \cref{thm:lower} verbatim (its hypotheses $n\ge16$, $T\ge\frac32\log n$, $\mu\ge525$ hold).

\par\smallskip\noindent\textbf{Step 3 (item (ii)).}\enspace
\emph{Upper bound.} For $Q\in\Qcl$, $\mu_8^*=\sup_{\norm{u}=1}\E\inner{u}{x}^8\le\mu<\infty$, so
\cref{prop:unknown-upper} applies with $\delta=e^{-n}\in(0,1)$: $\log(1/\delta)=n$, the requirement
$T\ge C'(n+\log(1/\delta))$ reads $T\ge43\cdot2n=86n$, the estimator depends only on $(n,T,\delta)=(n,T,e^{-n})$, and
with probability at least $1-e^{-n}$,
\[
  \ell(\mhat)\le112\sqrt{\frac{\mu_8^*\cdot2n}T}\le112\sqrt2\sqrt{\frac{\mu n}T}\le159\sqrt{\frac{\mu n}T}
\]
($112\sqrt2=158.4$). By \cref{prop:unknown-upper}, $\mhat(u)=\inner{\widehat A}{u^{\ot4}}$ with $\widehat A$ a
measurable (Borel) function of the sample; hence for each fixed $u$ the number $\mhat(u)$ is a Borel function of the
sample, $u\mapsto\mhat(u)-\mfour(u)$ is continuous ($\mfour$ is a polynomial in $u$ for a fixed law), and $\ell$, the
supremum over a countable dense subset of the sphere of $\abs{\mhat(u)-\mfour(u)}$, is a Borel function of the sample:
$\mhat$ is an estimator in the sense of the statement. \emph{Lower bound.} \Cref{prop:unknown-lower} with its
constants $c=1/20$, $c_0=1$, $n_0=64$, $\mu_0=213$ (here $n\ge64$, $T\ge n$, $\mu\ge525\ge213$): for every estimator
there is $Q$ with $\P_Q\bigl(\ell\ge2c\sqrt{n/T}\bigr)\ge\frac12$, and $2c=1/10$.

\par\smallskip\noindent\textbf{Step 4 (item (iii)).}\enspace
The law satisfies the setting of \cref{prop:sample} with $\Sig=I_n$ (positive definite). Then $(w\T\Sig w)^2=\norm{w}^4$,
and both $\mhat_4$ and $\mfour$ are homogeneous of degree $4$, so
\[
  \sup_{w\ne0}\frac{\mhat_4(w)-\mfour(w)}{(w\T\Sig w)^2}=\sup_{\norm{u}=1}\bigl(\mhat_4(u)-\mfour(u)\bigr)
  \quad\text{and}\quad\kappa_{\max}=\sup_{\norm{u}=1}\mfour(u).
\]
\Cref{prop:sample}(d) gives the displayed inequality. \emph{Bounds on $\kappa_{\max}$.} If
$\sup_{\norm{u}=1}\E\inner{u}{x}^8\le\mu$ then $\mfour(u)=\E\inner{u}{x}^4\le\bigl(\E\inner{u}{x}^8\bigr)^{1/2}\le\sqrt\mu$
(Cauchy--Schwarz). If $P\in\Pcl$: by \cref{thm:known}(a), $\mfour(v)=m^B(v)$ with
$B_{ab}=\E[y_a^2y_b^2]\le(\E y_a^4\,\E y_b^4)^{1/2}\le\sqrt\mu$ (as $\E y_a^4\le(\E y_a^8)^{1/2}$); for $\norm{v}=1$, writing
$p_a=v_a^2$,
\[
  m^B(v)\le\sqrt\mu\Bigl(3\sum_{a\ne b}p_ap_b+\sum_ap_a^2\Bigr)\le3\sqrt\mu\Bigl(\sum_ap_a\Bigr)^2=3\sqrt\mu .
\]
The three hypotheses hold for both classes by Step~1.

\par\smallskip\noindent\textbf{Step 5 (item (iv)).}\enspace
Item (iv) is \cref{thm:oracle}(b) (for a fixed basis, and conditionally on a random basis independent of the sample,
as stated there), \cref{thm:oracle}(a) (the bias vanishes when $V\T x$ is sign-symmetric) and \cref{prop:misalign}(b).

\par\smallskip\noindent\textbf{Step 6 (item (v)).}\enspace
The setting of \cref{thm:pca} is assumed in (v) by reference: $n\ge2$, $1\le r\le n$, $x=Uy$ with $U$ a fixed
orthogonal matrix, $\E\norm{y}^8<\infty$, invariance of the law of $y$ under $\Hr$, the strict ordering
$\theta_1>\dots>\theta_r>\sigma^2>0$, the eigengap $g$ and $\mu_*$. Item (v) is \cref{thm:pca}(b) and
\cref{thm:pca}(a) applied with $\eps=\opnorm{\widehat{\Sigma}-\Sig}$, and, for each realization of $\widehat{\Sigma}$
(so that $V$ is a fixed orthogonal matrix), \cref{prop:bulk}(a), whose model contains the setting of \cref{thm:pca}.
\end{proof}


\section{Results without a basis: statements and proofs}
\label{app:nobasis}

This appendix states and proves the four unstructured benchmarks summarized in \cref{sec:nobasis}. They provide
self-contained versions, formulated in the classes of \cref{def:classes} with explicit constants, of results from prior
work: the minimax rate and its exponential-time attainment (\citealp[Theorems~9 and~13]{tang2026cumulant};
\citealp{auddy2025ica}), the self-term barrier of \citet[Section~1.3]{vershynin2011marginals} and
\citet{tang2026cumulant} for the sample tensor, and the low-degree detection threshold (\citealp{szekely2024higher};
\citealp[Lemma~1 and Theorem~7]{tang2026cumulant}), placing every row of \cref{tab:rates} on a common footing.

\subsection{The sample cokurtosis}\label{app:L02}

\begin{proposition}[The sample tensor]\label{prop:sample}
Let $x$ be a random vector in $\R^n$ with $\E x = 0$, $\E\norm{x}^8 < \infty$, $\Sig = \E[xx\T]$,
$\K = \E[x^{\ot 4}]$ and $\mfour(w) = \inner{\K}{w^{\ot 4}} = \E\inner{w}{x}^4$. Let $x_1,\dots,x_T$ be i.i.d.\
copies of $x$, $\Khat = \frac1T\sum_tx_t^{\ot 4}$ and
$\mhat_4(w) = \inner{\Khat}{w^{\ot 4}} = \frac1T\sum_t\inner{w}{x_t}^4$.
\begin{enumerate}[label=(\alph*)]
  \item \emph{Exact Frobenius risk.} $\E\fnorm{\Khat - \K}^2 = (\E\norm{x}^8 - \fnorm{\K}^2)/T$, and
  $\fnorm{\K}^2 = \E\inner{x}{x'}^4$ where $x'$ is an independent copy of $x$. Consequently, if $\P(x\ne0) > 0$ (so
  that $\fnorm{\K} > 0$), the sample tensor has strictly larger Frobenius risk than the zero tensor (whose risk is
  $\fnorm{\K}^2$) if and only if $T < \E\norm{x}^8/\fnorm{\K}^2 - 1$.
  \item \emph{Gaussian closed forms.} If $x\sim N(0,\Sig)$ with $\Sig\ne0$, then
  $\fnorm{\K}^2 = 3(\tr\Sig^2)^2 + 6\tr(\Sig^4)\le9(\tr\Sig^2)^2$ and $\E\norm{x}^8\ge(\tr\Sig)^4$. Hence the sample
  tensor has strictly larger Frobenius risk than the zero tensor whenever $T < r(\Sig)^2/9 - 1$, where
  $r(\Sig) = (\tr\Sig)^2/\tr(\Sig^2)$. For $\Sig = I_n$ the exact crossover is $T^* = (n+4)(n+6)/3 - 1$: the sample
  tensor has strictly larger risk than the zero tensor if and only if $T < T^*$ (the two risks are equal when
  $T = T^*$, which happens only if $T^*$ is an integer).
  \item \emph{Self-term witness (deterministic).} Let $\Sig$ be any positive definite $n\times n$ matrix (in this part
  it need not be a covariance) and let $x_1,\dots,x_T$ be any points in $\R^n$, with
  $\mhat_4(w) = \frac1T\sum_s\inner{w}{x_s}^4$. For any $t$ with $x_t\ne0$, put $q_t = x_t\T\Sig^{-1}x_t$ and
  $w_t = \Sig^{-1}x_t$. Then $\mhat_4(w_t)/(w_t\T\Sig w_t)^2\ge q_t^2/T$.
  \item \emph{The $n^2/T$ barrier.} Assume $\Sig$ is positive definite and let
  $\kappa_{\max} = \sup_{w\ne0}\mfour(w)/(w\T\Sig w)^2$ (finite). Then
  \[
    \E\Bigl[\sup_{w\ne0}\frac{\mhat_4(w) - \mfour(w)}{(w\T\Sig w)^2}\Bigr]\ge\frac{n^2}{T} - \kappa_{\max}.
  \]
  Moreover, with $q = x\T\Sig^{-1}x$ (so $\E q = n$),
  \[
    \P\Bigl(\sup_{w\ne0}\frac{\mhat_4(w) - \mfour(w)}{(w\T\Sig w)^2}\ge\frac{n^2}{4T} - \kappa_{\max}\Bigr)
    \ge1 - \frac{4\Var(q)}{Tn^2}.
  \]
\end{enumerate}
\end{proposition}

Part (a) is the variance of an average of i.i.d.\ tensors; (c) is the self-term argument of
\citet[Section~1.3]{vershynin2011marginals}: the portfolio $w_t$ sees the fourth power of $x_t$, of relative size
$q_t^2/T$ with $\E q_t = n$. Part (d) bounds the plug-in estimator only, not the minimax risk; it complements the
results of \citet{tang2026cumulant} on the sample tensor (their Theorem~11 for the moment tensor, Theorems~3--5 for the
sample cumulant).

\begin{proof}
\par\smallskip\noindent\textbf{Part (a).}\enspace
View $4$-tensors as vectors in the Euclidean space $\R^{n^4}$ with inner product $\inner{\cdot}{\cdot}$ and norm
$\fnorm{\cdot}$. Then $\fnorm{x^{\ot 4}}^2=\sum_{ijkl}x_i^2x_j^2x_k^2x_l^2=\norm{x}^8$ and
$\inner{x^{\ot 4}}{z^{\ot 4}}=\inner{x}{z}^4$. Let $Y_t=x_t^{\ot 4}-\K$; the $Y_t$ are i.i.d., $\E Y_t=0$ and
\[
  \E\fnorm{Y_t}^2=\E\norm{x}^8-2\inner{\E x^{\ot 4}}{\K}+\fnorm{\K}^2=\E\norm{x}^8-\fnorm{\K}^2<\infty .
\]
Since $\Khat-\K=\frac1T\sum_t Y_t$, we have $\E\fnorm{\Khat-\K}^2=\frac1{T^2}\sum_{s,t}\E\inner{Y_s}{Y_t}$. For $s\neq t$,
$\E\inner{Y_s}{Y_t}$ is the sum over coordinates $c$ of $\E[(Y_s)_c]\,\E[(Y_t)_c]=0$, by independence (each coordinate is
square integrable), and for $s=t$ it is $\E\fnorm{Y_1}^2$. Hence $\E\fnorm{\Khat-\K}^2=(\E\norm{x}^8-\fnorm{\K}^2)/T$.

Next, $\fnorm{\K}^2=\inner{\E x^{\ot 4}}{\E x'^{\ot 4}}=\E\inner{x^{\ot 4}}{x'^{\ot 4}}=\E\inner{x}{x'}^4$ by independence and
Fubini ($\E\norm{x}^4\norm{x'}^4<\infty$). If $\P(x\neq0)>0$, then $\K_{iiii}=\E x_i^4>0$ for some $i$, so $\fnorm{\K}>0$.
The zero tensor has risk $\fnorm{0-\K}^2=\fnorm{\K}^2$, and
$(\E\norm{x}^8-\fnorm{\K}^2)/T>\fnorm{\K}^2$ if and only if $\E\norm{x}^8>(T+1)\fnorm{\K}^2$, that is, if and only if
$T<\E\norm{x}^8/\fnorm{\K}^2-1$.

\par\smallskip\noindent\textbf{Part (b).}\enspace
Write $x=\Sig^{1/2}g$ with $g\sim N(0,I_n)$. Then $\E[g_ag_bg_cg_d]=\delta_{ab}\delta_{cd}+\delta_{ac}\delta_{bd}+\delta_{ad}\delta_{bc}$
(independent coordinates with $\E g_a^2=1$, $\E g_a^4=3$; $\delta_{ab}$ is the Kronecker symbol), so by multilinearity
$\K_{ijkl}=\Sig_{ij}\Sig_{kl}+\Sig_{ik}\Sig_{jl}+\Sig_{il}\Sig_{jk}$. Square and sum over $(i,j,k,l)$: after renaming
indices, each of the three squared terms gives $\sum_{ijkl}\Sig_{ij}^2\Sig_{kl}^2=(\tr\Sig^2)^2$, and each of the six
cross terms gives a closed $4$-cycle, for example
\[
  \sum_{ijkl}\Sig_{ij}\Sig_{kl}\Sig_{ik}\Sig_{jl}=\sum_{ijkl}\Sig_{ji}\Sig_{ik}\Sig_{kl}\Sig_{lj}=\tr(\Sig^4).
\]
So $\fnorm{\K}^2=3(\tr\Sig^2)^2+6\tr(\Sig^4)$. Since $\Sig^2$ is positive semidefinite with eigenvalues $\ell_i^2\ge0$,
$\tr(\Sig^4)=\sum_i\ell_i^4\le(\sum_i\ell_i^2)^2=(\tr\Sig^2)^2$, which gives $\fnorm{\K}^2\le9(\tr\Sig^2)^2$. By Jensen's
inequality, $\E\norm{x}^8=\E(\norm{x}^2)^4\ge(\E\norm{x}^2)^4=(\tr\Sig)^4$. If $\Sig\neq0$,
\[
  \frac{\E\norm{x}^8}{\fnorm{\K}^2}-1\;\ge\;\frac{(\tr\Sig)^4}{9(\tr\Sig^2)^2}-1=\frac{r(\Sig)^2}{9}-1,
\]
and part (a) gives the claim. (For $\Sig=0$ the statement is vacuous, since $r$ is undefined; we assume $\Sig\neq0$.)

For $\Sig=I_n$: $\norm{x}^2$ has the chi-square law with $n$ degrees of freedom, whose $k$-th moment is
$2^k\,\Gamma(n/2+k)/\Gamma(n/2)=\prod_{i=0}^{k-1}(n+2i)$; with $k=4$, $\E\norm{x}^8=n(n+2)(n+4)(n+6)$. Also
$\fnorm{\K}^2=3n^2+6n=3n(n+2)$. Thus $\E\norm{x}^8/\fnorm{\K}^2-1=(n+4)(n+6)/3-1=T^*$, and by part (a) the sample tensor is
strictly worse than the zero tensor if and only if $T<T^*$.

\par\smallskip\noindent\textbf{Part (c).}\enspace
$\Sig^{-1}$ is positive definite, so $q_t=x_t\T\Sig^{-1}x_t>0$ when $x_t\neq0$. We have
$\inner{w_t}{x_t}=x_t\T\Sig^{-1}x_t=q_t$ and $w_t\T\Sig w_t=x_t\T\Sig^{-1}\Sig\Sig^{-1}x_t=q_t$. All terms of
$\mhat_4(w_t)=\frac1T\sum_s\inner{w_t}{x_s}^4$ are nonnegative, so $\mhat_4(w_t)\ge\inner{w_t}{x_t}^4/T=q_t^4/T$, and dividing by
$(w_t\T\Sig w_t)^2=q_t^2>0$ gives the claim.

\par\smallskip\noindent\textbf{Part (d), preliminaries.}\enspace
For $w\neq0$ and any $z\in\R^n$, the Cauchy--Schwarz inequality in the inner product induced by $\Sig$ gives
\[
  \inner{w}{z}^2=\inner{\Sig^{1/2}w}{\Sig^{-1/2}z}^2\le(w\T\Sig w)(z\T\Sig^{-1}z).
\]
Hence $\mfour(w)\le(w\T\Sig w)^2\,\E q^2$ with $q=x\T\Sig^{-1}x$, and $\E q^2\le\opnorm{\Sig^{-1}}^2\E\norm{x}^4<\infty$, so
$\kappa_{\max}\le\E q^2<\infty$. Likewise $\mhat_4(w)/(w\T\Sig w)^2\le\frac1T\sum_s q_s^2$. Let
$R(w)=(\mhat_4(w)-\mfour(w))/(w\T\Sig w)^2$ for $w\neq0$. $R$ is continuous on $\R^n\setminus\{0\}$ (a ratio of continuous
functions with positive denominator), so $Z\defeq\sup_{w\neq0}R(w)$ equals the supremum over a countable dense subset and is a
measurable function of the sample; moreover $-\kappa_{\max}\le Z\le\frac1T\sum_s q_s^2$, so $Z$ is integrable.

\par\smallskip\noindent\textbf{Part (d), lower bound.}\enspace
For every $w\neq0$, $R(w)\ge\mhat_4(w)/(w\T\Sig w)^2-\kappa_{\max}$. Fix $t$. If $x_t\neq0$, part (c) gives
$Z\ge R(w_t)\ge q_t^2/T-\kappa_{\max}$. If $x_t=0$, then $q_t=0$ and $Z\ge-\kappa_{\max}=q_t^2/T-\kappa_{\max}$ because $\mhat_4\ge0$.
So $Z\ge\max_t q_t^2/T-\kappa_{\max}$ in all cases.

\par\smallskip\noindent\textbf{Part (d), expectation.}\enspace
$\E q=\E\tr(\Sig^{-1}xx\T)=\tr(\Sig^{-1}\Sig)=n$ and $\E q^2\ge(\E q)^2=n^2$. Therefore
$\E Z\ge\E q_1^2/T-\kappa_{\max}\ge n^2/T-\kappa_{\max}$.

\par\smallskip\noindent\textbf{Part (d), probability.}\enspace
Let $\bar q=\frac1T\sum_t q_t\ge0$. Then $\max_t q_t\ge\bar q$, so $Z\ge\bar q^{\,2}/T-\kappa_{\max}$. By Chebyshev's inequality,
\[
  \P(\bar q\le n/2)\le\P(\abs{\bar q-n}\ge n/2)\le\frac{\Var(\bar q)}{(n/2)^2}=\frac{4\Var(q)}{Tn^2}
\]
($\Var(q)<\infty$ since $\E q^2<\infty$). On the complement, $\bar q>n/2$ and $Z\ge n^2/(4T)-\kappa_{\max}$.
\end{proof}

The proof uses only standard facts: the moments of the chi-square law (the Gamma-function formula), Jensen's,
Chebyshev's and the Cauchy--Schwarz inequalities.

\subsection{A minimax lower bound without a basis}\label{app:L06}

\begin{proposition}[Minimax lower bound, unknown basis]\label{prop:unknown-lower}
Let $\Qcl$ and the estimators be as in \cref{def:classes}, and write $m_{4,Q}(u) = \E_Q\inner{u}{x}^4$. With
$c = 1/20$, $c_0 = 1$, $n_0 = 64$ and $\mu_0 = 213$: for all $n\ge n_0$, $\mu\ge\mu_0$, $T\ge c_0n$ and every
estimator $\mhat$ based on $T$ i.i.d.\ observations, there is $Q\in\Qcl$ with
\[
  \P_Q\Bigl(\sup_{\norm{u}=1}\abs{\mhat(u) - m_{4,Q}(u)}\ge2c\sqrt{\frac nT}\Bigr)\ge\frac12,
\]
and consequently $\inf_{\mhat}\sup_{Q\in\Qcl}\E_Q\sup_{\norm{u}=1}\abs{\mhat(u) - m_{4,Q}(u)}\ge c\sqrt{\frac nT}$.
\end{proposition}

The hypotheses plant the perturbed density of \cref{thm:lower} along the directions of a Varshamov--Gilbert packing
of size at least $2^{\floor{n/2}/8}$, so Fano's inequality applies with $\log M$ of order $n$. The rate is that of
\citet[Theorem~9]{tang2026cumulant} (moment tensor; Theorem~1 for the cumulant), over their sub-Gaussian class, and of
\citet[Theorem~2.1]{auddy2025ica} in independent component analysis; the statement here is in $\Qcl$, with explicit
constants.

\begin{proof}
\par\smallskip\noindent\textbf{Constants and conventions.}\enspace
Let $c=1/20$, $c_0=1$, $n_0=64$, $\mu_0=213$. We prove: for all $n\ge64$, $\mu\ge213$, $T\ge n$ and every estimator $\mhat$
there is $Q\in\Qcl$ with $\P_Q\bigl(\sup_{\norm{u}=1}\abs{\mhat(u)-m_{4,Q}(u)}\ge\frac1{10}\sqrt{n/T}\bigr)\ge\frac12$, and the
minimax expected loss is at least $\frac1{20}\sqrt{n/T}$. Throughout, $\log$ is natural; $\varphi$ is the $N(0,1)$ density,
$\varphi_n(x)=\prod_i\varphi(x_i)$, and $\gamma_n=N(0,I_n)$; $g\sim N(0,1)$ has $\E g^{2k}=(2k-1)!!$ (that is, $1,1,3,15,105,945,10395$
for $k=0,\dots,6$) and vanishing odd moments. For $P\ll Q$, $\KL(P\|Q)=\int\log(dP/dQ)\,dP$ and
$\chi^2(P\|Q)=\int(dP/dQ-1)^2\,dQ$; for $p,q\in[0,1]$, $\mathrm{kl}(p\|q)=p\log(p/q)+(1-p)\log((1-p)/(1-q))$, with
$0\log0=0\log(0/0)=0$. An estimator is measurable in the sense of the statement: for every $Q\in\Qcl$ the loss
$\sup_{\norm{u}=1}\abs{\mhat(u)-m_{4,Q}(u)}$ is a Borel function of the sample $(x_1,\dots,x_T)$; this is what the displayed
probability and expectation require.

\par\smallskip\noindent\textbf{Step 1 (Fano's inequality, in the form used).}\enspace
\emph{Let $M\ge2$, let $P_1,\dots,P_M$ and $P_0$ be probability measures on a measurable space, and let $\psi$ be a measurable
map into $\{1,\dots,M\}$. Then}
\[
  \frac1M\sum_j P_j(\psi\neq j)\;\ge\;1-\frac{\frac1M\sum_j\KL(P_j\|P_0)+\log2}{\log M}.
\]
(Equivalently: the classical Fano bound $1-(I(J;X)+\log2)/\log M$, with $J$ uniform and $X\mid J=j\sim P_j$
\citep[Sec.~2.10]{cover2006}, together with $I(J;X)=\frac1M\sum_j\KL(P_j\|\bar P)\le\frac1M\sum_j\KL(P_j\|P_0)$, where
$\bar P=\frac1M\sum_jP_j$.) \emph{Proof.} If some $\KL(P_j\|P_0)=\infty$ there is nothing to prove; otherwise $P_j\ll P_0$. Let
$f_j=dP_j/dP_0$, $A_j=\{\psi=j\}$ (disjoint sets), $p_j=P_j(A_j)$, $q_j=P_0(A_j)$; then $\sum_jq_j\le1$.
(i) $\KL(P_j\|P_0)\ge\mathrm{kl}(p_j\|q_j)$: for a measurable $B$ with $P_0(B)>0$, Jensen's inequality for the convex function
$t\log t$ under $P_0(\cdot\mid B)$ gives $\int_Bf_j\log f_j\,dP_0\ge P_j(B)\log(P_j(B)/P_0(B))$; if $P_0(B)=0$ then $P_j(B)=0$ and both
sides vanish ($f_j\log f_j\ge-1/e$, so the integrals over $B$ and $B^c$ are defined and add up to $\KL(P_j\|P_0)$). Use
$B=A_j$ and $B=A_j^c$.
(ii) With $\bar p=\frac1M\sum_jp_j$ and $\bar q=\frac1M\sum_jq_j$: $\frac1M\sum_j\mathrm{kl}(p_j\|q_j)\ge\mathrm{kl}(\bar p\|\bar q)$,
by the log-sum inequality $\sum_ja_j\log(a_j/b_j)\ge(\sum_ja_j)\log(\sum_ja_j/\sum_jb_j)$ \citep[Sec.~2.7]{cover2006}
applied to $(p_j,q_j)$ and to $(1-p_j,1-q_j)$.
(iii) $\bar q\le1/M\le1/2$. If $\bar q=0$ then every $q_j=0$, so every $p_j=0$ and $\bar p=0$. Otherwise
\[
  \mathrm{kl}(\bar p\|\bar q)=\bar p\log\frac1{\bar q}+(1-\bar p)\log\frac1{1-\bar q}+\bigl[\bar p\log\bar p+(1-\bar p)\log(1-\bar p)\bigr]
  \;\ge\;\bar p\log M-\log2
\]
(the second term is nonnegative; the binary entropy is at most $\log2$). Hence
$\bar p\log M\le\frac1M\sum_j\KL(P_j\|P_0)+\log2$, and $\frac1M\sum_jP_j(\psi\neq j)=1-\bar p$.

\par\smallskip\noindent\textbf{Step 2 (the perturbed density).}\enspace
For $d\in(0,2]$ let $\He_4(t)=t^4-6t^2+3$ and $p_d(t)=\varphi(t)\bigl(1+\frac d{24}\He_4(t)\bigr)$. $\He_4$ has derivative
$4t(t^2-3)$ and minimum $-6$ (at $t^2=3$), so $1+\frac d{24}\He_4\ge1-\frac d4\ge\frac12$ and $p_d>0$; $p_d$ is even and has all
moments ($p_d\le(1+\frac d{24}\abs{\He_4})\varphi$). For polynomials $h$, $\E_dh=\E h(g)+\frac d{24}\E[h(g)\He_4(g)]$, and from the
Gaussian moments
\begin{gather*}
  \E\He_4(g)=0,\quad \E g^2\He_4(g)=15-18+3=0,\quad \E g^4\He_4(g)=105-90+9=24,\\
  \E g^6\He_4(g)=945-630+45=360,\quad \E g^8\He_4(g)=10395-5670+315=5040,\\
  \E\He_4(g)^2=105-12\cdot15+42\cdot3-36+9=24.
\end{gather*}
So $p_d$ is a probability density with vanishing odd moments and $\E_dt^2=1$, $\E_dt^4=3+d$, $\E_dt^6=15+15d$,
$\E_dt^8=105+210d$. Writing $\Delta_j=\E_dt^j-\E g^j$: $\Delta_2=0$, $\Delta_4=d$, $\Delta_6=15d$, $\Delta_8=210d$. Since
$dp_d/d\varphi=1+\frac d{24}\He_4$, $\chi^2(p_d\|\varphi)=(d/24)^2\cdot24=d^2/24$, and by Jensen's inequality ($\log$ is concave; the
integrand lies in $[-\log2,\frac d{24}\abs{\He_4}]$, so it is integrable)
\[
  \KL(p_d\|\varphi)=\E_d\log\frac{dp_d}{d\varphi}\le\log\E_d\frac{dp_d}{d\varphi}=\log(1+\chi^2)\le\frac{d^2}{24}.
\]
(All these identities were also checked symbolically.)

\par\smallskip\noindent\textbf{Step 3 (packing).}\enspace
Let $n\ge64$ and $k=\floor{n/2}$, so $32\le k\le n/2$ and $k\ge(n-1)/2$. By the Varshamov--Gilbert bound
\citep[Lemma~2.9]{tsybakov2009} (valid for $k\ge8$) there is $\mathcal C\subset\{0,1\}^k$ with $\abs{\mathcal C}\eqqcolon N\ge2^{k/8}$ and
Hamming distance $H(\omega,\omega')\ge k/8$ for all distinct $\omega,\omega'\in\mathcal C$. For $\omega\in\mathcal C$ put
$\sigma_i=1-2\omega_i\in\{-1,+1\}$ and
\[
  u_\omega=n^{-1/2}(\sigma_1,\dots,\sigma_k,1,\dots,1)\in\R^n\qquad(n-k\text{ trailing ones}).
\]
Then $\norm{u_\omega}^2=n/n=1$. For distinct $\omega,\omega'$ the products $\sigma_i\sigma_i'$ equal $-1$ on exactly
$H=H(\omega,\omega')$ coordinates and $+1$ on the other $k-H$, and the trailing coordinates contribute $n-k$, so
$\inner{u_\omega}{u_{\omega'}}=(k-2H+n-k)/n=1-2H/n$. Since $k/8\le H\le k$ and $k\le n/2$,
\[
  0\le1-2k/n\le\inner{u_\omega}{u_{\omega'}}\le1-k/(4n)\eqqcolon q_n .
\]
With $k\ge(n-1)/2$ and $(n-1)/n\ge63/64$: $k/(4n)\ge(n-1)/(8n)\ge63/512$, so $q_n\le449/512$. In particular the $N$ vectors are
pairwise distinct and $\abs{\inner{u}{u'}}\le449/512$ for distinct $u,u'$ in the packing $\mathcal U=\{u_\omega\}$ (so $u$ and $-u$
never both occur). [Numerical check: the maximum over $64\le n<5000$ of $1-2\ceil{k/8}/n$ is $0.87692<449/512=0.876953$.]

\par\smallskip\noindent\textbf{Step 4 (hypotheses and membership).}\enspace
Fix $d\in(0,2]$. For $u\in\Sphere$ choose an orthogonal $U_u$ with first column $u$ (complete $u$ to an orthonormal basis). Let
$y$ have independent coordinates, $y_1\sim p_d$, $y_2,\dots,y_n\sim N(0,1)$, and let $Q_u$ be the law of $x=U_uy$. Density: $y$
has density $\varphi_n(y)(1+\frac d{24}\He_4(y_1))$; $x\mapsto U_u\T x$ is a linear bijection with $\abs{\det}=1$,
$(U_u\T x)_1=\inner{u}{x}$ and $\varphi_n(U_u\T x)=\varphi_n(x)$, so $x$ has density $\varphi_n(x)(1+\frac d{24}\He_4(\inner{u}{x}))$. Hence
$Q_u$ depends only on $u$ (not on the completion), $Q_u\ll\gamma_n$, and $\frac{dQ_u}{d\gamma_n}(x)=1+\frac d{24}\He_4(\inner{u}{x})$.

Membership in $\Qcl$: $x=U_uy$ with $U_u$ orthogonal; (i) $y$ has independent symmetric coordinates, so $Dy$ has the law of $y$
for every diagonal sign matrix $D$; (ii) $\E[yy\T]=I_n$ (independent coordinates, mean $0$, variances $1$ by Step~2).
(iii) For $\norm{w}=1$ let $z=U_u\T w$, so $\norm{z}=1$, $z_1=\inner{u}{w}$, and $\inner{w}{x}=\inner{z}{y}=z_1y_1+R$ with
$R=\sum_{i\ge2}z_iy_i\sim N(0,r^2)$, $r^2=1-z_1^2$, independent of $y_1$. Expanding binomially (odd moments of $y_1$ and $R$
vanish), with $\E y_1^j=\E g^j+\Delta_j$:
\begin{align*}
  \E(z_1y_1+R)^8&=\sum_{j\text{ even}}\binom8j z_1^jr^{8-j}\,\E y_1^j\,\E g^{8-j}\\
  &=\E(z_1g'+R)^8+d\Bigl[\binom84\cdot3\,z_1^4r^4+\binom86\cdot15\,z_1^6r^2+210\,z_1^8\Bigr]\\
  &=105(z_1^2+r^2)^4+210\,d\,z_1^4(r^4+2z_1^2r^2+z_1^4)=105+210\,d\inner{u}{w}^4,
\end{align*}
where $g'\sim N(0,1)$ is independent of $R$ (so $z_1g'+R\sim N(0,1)$), $\binom84\cdot3=210$ and $\binom86\cdot15=420$. Hence
$\sup_{\norm{w}=1}\E\inner{w}{x}^8=105+210d$, attained at $w=u$ (checked symbolically). Membership holds as soon as
$105+210d\le\mu$.

\par\smallskip\noindent\textbf{Step 5 (fourth-moment forms and separation).}\enspace
The same expansion at order $4$ ($\Delta_2=0$, $\Delta_4=d$) gives, for $\norm{w}=1$,
$\E\inner{w}{x}^4=3(z_1^2+r^2)^2+dz_1^4=3+d\inner{u}{w}^4$, so by homogeneity
\[
  m_{4,Q_u}(w)=3\norm{w}^4+d\inner{w}{u}^4 .
\]
For distinct $u,u'\in\mathcal U$, at $w=u$: $\abs{m_{4,Q_u}(u)-m_{4,Q_{u'}}(u)}=d(1-\inner{u}{u'}^4)\ge d(1-(449/512)^4)$ by
Step~3. So
\[
  \rho(u,u')\defeq\sup_{\norm{w}=1}\abs{m_{4,Q_u}(w)-m_{4,Q_{u'}}(w)}\;\ge\;\rho_*\defeq d\bigl(1-(449/512)^4\bigr).
\]

\par\smallskip\noindent\textbf{Step 6 (reduction to testing).}\enspace
For an estimator $\mhat$ and $u\in\mathcal U$ let $L_u\defeq\sup_{\norm{w}=1}\abs{\mhat(w)-m_{4,Q_u}(w)}$; it is finite
($\mhat$ is bounded and $m_{4,Q_u}$ is continuous on the compact sphere) and Borel in the sample by the measurability
requirement, once $Q_u\in\Qcl$ is established in Step~8. Enumerate $\mathcal U=\{u^1,\dots,u^N\}$ and let $\psi$ be the smallest
index $j$ minimizing $L_{u^j}$; $\psi$ is measurable (finitely many Borel functions). If $L_u<\rho_*/2$, then for every
$u'\neq u$ in $\mathcal U$, $L_{u'}\ge\rho(u,u')-L_u>\rho_*-\rho_*/2>L_u$ (triangle inequality for the sup-norm), so $\psi$ selects
$u$. Hence $\{\psi\text{ does not select }u\}\subset\{L_u\ge\rho_*/2\}$.

\par\smallskip\noindent\textbf{Step 7 (KL divergence to the Gaussian centre).}\enspace
By Step~4, $dQ_u^{\ot T}/d\gamma_n^{\ot T}=\prod_{t=1}^T\bigl(1+\frac d{24}\He_4(\inner{u}{x_t})\bigr)$; under $Q_u$,
$\inner{u}{x_t}=y_{t,1}\sim p_d$, so each logarithmic factor is integrable with mean $\KL(p_d\|\varphi)$ (Step~2). Therefore
\[
  \KL(Q_u^{\ot T}\|\gamma_n^{\ot T})=T\,\KL(p_d\|\varphi)\le Td^2/24\qquad\text{for every }u.
\]

\par\smallskip\noindent\textbf{Step 8 (parameters).}\enspace
Let $n\ge64$, $T\ge n$, $\mu\ge213$, $k=\floor{n/2}$, and
\[
  d\defeq\sqrt{3k\log2/(4T)} .
\]
Upper bound: $k\le n/2$ and $T\ge n$ give $d^2\le\frac38\log2<0.2600$, so $d<0.5100\le2$ (Steps~2--7 apply) and
$105+210d<105+107.1=212.1\le213\le\mu$; so every $Q_u$ ($u\in\mathcal U$) lies in $\Qcl$ by Step~4.
Lower bound: $k\ge(n-1)/2$ and $(n-1)/n\ge63/64$ give $d^2\ge3(n-1)\log2/(8T)\ge\frac{189}{512}\log2\cdot\frac nT>0.25586\,\frac nT$,
so $d>0.5058\sqrt{n/T}$. Also $(449/512)^4<0.5915$, so $1-(449/512)^4>0.4085$ and
\[
  \frac{\rho_*}2=\frac{d(1-(449/512)^4)}2>\frac{0.5058\cdot0.4085}2\sqrt{\frac nT}>0.1033\sqrt{\frac nT}\ge\frac1{10}\sqrt{\frac nT}=2c\sqrt{\frac nT}.
\]
(Numerically: $\frac{189}{512}\log2=0.25587\ldots$, $(449/512)^4=0.59143\ldots$, $0.5058\cdot0.4085/2=0.10331\ldots$)

\par\smallskip\noindent\textbf{Step 9 (Fano).}\enspace
Apply Step~1 with $M=N\ge2^{k/8}\ge16$, the laws $Q_{u^j}^{\ot T}$, the centre $P_0=\gamma_n^{\ot T}$, and $\psi$ from Step~6. By
Step~7, $\frac1N\sum_j\KL(Q_{u^j}^{\ot T}\|\gamma_n^{\ot T})\le Td^2/24=k\log2/32=\frac14(k/8)\log2\le\frac14\log N$. Hence
\[
  \frac1N\sum_jQ_{u^j}^{\ot T}(\psi\neq j)\ge1-\frac14-\frac{\log2}{\log N}\ge\frac34-\frac{\log2}{(k/8)\log2}=\frac34-\frac8k\ge\frac34-\frac14=\frac12,
\]
using $k\ge32$. So some $j^*$ has $Q_{u^{j^*}}^{\ot T}(\psi\neq j^*)\ge\frac12$, and by Steps~6 and~8, with $Q\defeq Q_{u^{j^*}}\in\Qcl$,
\[
  \P_Q\Bigl(\sup_{\norm{w}=1}\abs{\mhat(w)-m_{4,Q}(w)}\ge2c\sqrt{n/T}\Bigr)\ge\P_Q\bigl(L_{u^{j^*}}\ge\rho_*/2\bigr)\ge\frac12 .
\]
Expectation: the loss is nonnegative, so $\E_Q[\text{loss}]\ge2c\sqrt{n/T}\cdot\frac12=c\sqrt{n/T}$; this holds for every $\mhat$, so
$\inf_{\mhat}\sup_{Q\in\Qcl}\E_Q[\text{loss}]\ge c\sqrt{n/T}=\frac1{20}\sqrt{n/T}$.

\par\smallskip\noindent\textbf{Use of the hypotheses.}\enspace
$n\ge n_0=64$: $k\ge32$ for the Fano margin $8/k\le1/4$ (Step~9), $k\ge8$ for the Varshamov--Gilbert bound, and $q_n\le449/512$
(Step~3). $T\ge c_0n=n$: $d<0.51$, which gives positivity ($d\le2$) and the eighth-moment bound (Step~8). $\mu\ge\mu_0=213$:
membership (Step~8). The condition $T\ge c_0n$ is used only through $d^2\le\frac38\log2$; the argument works verbatim under the
weaker condition $T\ge3k\log2/16$ if $\mu\ge525$.
\end{proof}

\subsection{A statistical upper bound without a basis}\label{app:L07}

\begin{proposition}[Statistical upper bound without a basis]\label{prop:unknown-upper}
Let $x$ be a random vector in $\R^n$ ($n\ge1$) with $\mu_8^*\defeq\sup_{\norm{u}=1}\E\inner{u}{x}^8 < \infty$ (no
other assumption: no sign symmetry, no independence, $\E x$ and $\E[xx\T]$ arbitrary), $\mfour(u) = \E\inner{u}{x}^4$,
and let $x_1,\dots,x_T$ be i.i.d.\ copies of $x$. Let $C = 112$ and $C' = 43$. For every $n\ge1$, $\delta\in(0,1)$ and
$T\ge C'(n + \log(1/\delta))$ there is an estimator $\mhat$ --- a measurable function of the sample of the form
$\mhat(u) = \inner{\widehat A}{u^{\ot 4}}$ for a symmetric $4$-tensor $\widehat A$, depending only on $(n,T,\delta)$ and
not on the law of $x$ --- such that for every law of $x$ with $\mu_8^* < \infty$,
\[
  \P\Bigl(\sup_{\norm{u}=1}\abs{\mhat(u) - \mfour(u)}\le C\sqrt{\frac{\mu_8^*(n + \log(1/\delta))}{T}}\Bigr)\ge1-\delta.
\]
The estimator need not be computable in polynomial time. The proof establishes two ingredients:
\begin{enumerate}[label=(\roman*)]
  \item \emph{Polarization.} For a symmetric $4$-linear form $\Lambda$ on $\R^n$,
  $\sup_{\norm a=\norm b=\norm c=\norm d=1}\abs{\Lambda(a,b,c,d)}\le\frac{32}{3}\sup_{\norm{u}=1}\abs{\Lambda(u,u,u,u)}$.
  \item \emph{Net lemma.} If $\mathcal N\subset\Sphere$ is an $\eps$-net of $\Sphere$ with $\eps = 3/256$, then for
  every symmetric $4$-linear form $\Lambda$,
  $\sup_{\norm{u}=1}\abs{\Lambda(u,u,u,u)}\le2\max_{u\in\mathcal N}\abs{\Lambda(u,u,u,u)}$.
\end{enumerate}
\end{proposition}

The estimator takes a median of means of $\inner{u}{x_t}^4$ at each point of a net of size at most $(515/3)^n$ (a
union bound of order $n$) and returns a symmetric tensor fitting these values; (i)--(ii) transfer the accuracy to the
sphere. The rate is that of \citet[Theorem~13]{tang2026cumulant} (Theorem~6 for the cumulant) and
\citet[Theorem~2.3]{auddy2025ica}; here under eighth moments only, with explicit constants.

\par\smallskip\noindent\textbf{Notation.}\enspace
$\mathrm{Sym}^4$ denotes the space of symmetric $4$-tensors $A\in(\R^n)^{\ot4}$ ($A_{ijkl}$ invariant under permutations of
$(i,j,k,l)$); it is a finite-dimensional real vector space with the Frobenius inner product $\inner{\cdot}{\cdot}$. A $4$-linear form
$\Lambda$ on $\R^n$ is symmetric if $\Lambda(a_{\pi(1)},\dots,a_{\pi(4)})=\Lambda(a_1,\dots,a_4)$ for every permutation $\pi$. Each
$A\in\mathrm{Sym}^4$ defines the symmetric $4$-linear form $\Lambda_A(a,b,c,d)=\inner{A}{a\ot b\ot c\ot d}=\sum_{ijkl}A_{ijkl}a_ib_jc_kd_l$,
and $A_{ijkl}=\Lambda_A(e_i,e_j,e_k,e_l)$. We write $\Lambda(u^4)=\Lambda(u,u,u,u)$,
$M(\Lambda)=\sup_{\norm{u}=1}\abs{\Lambda(u^4)}$ and $M_{\mathrm{off}}(\Lambda)=\sup_{\norm a=\norm b=\norm c=\norm d=1}\abs{\Lambda(a,b,c,d)}$; both
are finite because a multilinear form on $\R^n$ is continuous and the (product of) unit spheres is compact. By multilinearity,
$\abs{\Lambda(a,b,c,d)}\le M_{\mathrm{off}}(\Lambda)\norm a\norm b\norm c\norm d$ for all $a,b,c,d$ (if one vector is $0$ both sides
vanish; otherwise rescale each to unit length). Finally $L\defeq\log(1/\delta)>0$.

\begin{proof}
\par\smallskip\noindent\textbf{Step 1 (polarization; ingredient (i)).}\enspace
Let $\Lambda$ be a symmetric $4$-linear form and $a_1,\dots,a_4\in\R^n$. For $\theta\in\{\pm1\}^4$ put
$s_\theta=\sum_{r=1}^4\theta_ra_r$. By multilinearity,
\[
  \Lambda(s_\theta^4)=\sum_{(i,j,k,l)\in[4]^4}\theta_i\theta_j\theta_k\theta_l\,\Lambda(a_i,a_j,a_k,a_l).
\]
Multiply by $\theta_1\theta_2\theta_3\theta_4$ and sum over $\theta$. For a fixed tuple $(i,j,k,l)$ let $c_r$ be the number of
occurrences of $r$ in it; the coefficient becomes $\sum_\theta\prod_{r=1}^4\theta_r^{1+c_r}=\prod_{r=1}^4(1+(-1)^{1+c_r})$, which equals
$16$ if every $c_r$ is odd and $0$ otherwise. Since $c_1+c_2+c_3+c_4=4$ and an odd $c_r$ is at least $1$, every $c_r$ odd forces
$c_r=1$ for all $r$, i.e.\ $(i,j,k,l)$ is a permutation of $(1,2,3,4)$. There are $4!=24$ such tuples, and by symmetry each
contributes $\Lambda(a_1,a_2,a_3,a_4)$. Hence
\begin{equation}\label{eq:L07-polar}
  \Lambda(a_1,a_2,a_3,a_4)=\frac1{4!\cdot2^4}\sum_{\theta\in\{\pm1\}^4}\theta_1\theta_2\theta_3\theta_4\,\Lambda(s_\theta^4)
\end{equation}
($4!\cdot2^4=384$; the identity was also checked numerically on a random symmetric tensor with $n=4$). By homogeneity,
$\abs{\Lambda(s^4)}\le M(\Lambda)\norm{s}^4$ for every $s$. If $\norm{a_r}=1$ for all $r$, then $\norm{s_\theta}\le4$ by the triangle
inequality, so
\[
  \abs{\Lambda(a_1,\dots,a_4)}\le\frac1{384}\cdot16\cdot4^4\cdot M(\Lambda)=\frac{4^4}{4!}M(\Lambda)=\frac{32}3M(\Lambda).
\]
Taking the supremum: $M_{\mathrm{off}}(\Lambda)\le\frac{32}3M(\Lambda)$. This is (i).

\par\smallskip\noindent\textbf{Step 2 (net lemma; ingredient (ii)).}\enspace
Let $u,v$ be unit vectors and $h=u-v$. By telescoping and symmetry,
\[
  \Lambda(u^4)-\Lambda(v^4)=\Lambda(h,u,u,u)+\Lambda(v,h,u,u)+\Lambda(v,v,h,u)+\Lambda(v,v,v,h),
\]
and each term is at most $M_{\mathrm{off}}(\Lambda)\norm h$ in absolute value (the other three arguments are unit vectors). With
Step~1, $\abs{\Lambda(u^4)-\Lambda(v^4)}\le4\norm{u-v}M_{\mathrm{off}}(\Lambda)\le\frac{128}3\norm{u-v}M(\Lambda)$.
Let $\mathcal N\subset\Sphere$ be an $\eps$-net of $\Sphere$ (a set of unit vectors such that every unit $u$ has some
$v\in\mathcal N$ with $\norm{u-v}\le\eps$), $\eps=3/256$. For a unit $u$ pick such a $v$; then
\[
  \abs{\Lambda(u^4)}\le\abs{\Lambda(v^4)}+\frac{128}3\cdot\frac3{256}M(\Lambda)=\abs{\Lambda(v^4)}+\frac{M(\Lambda)}2\le\max_{z\in\mathcal N}\abs{\Lambda(z^4)}+\frac{M(\Lambda)}2 .
\]
Taking the supremum over $u$: $M(\Lambda)\le\max_{\mathcal N}\abs{\Lambda(z^4)}+M(\Lambda)/2$, and since $M(\Lambda)<\infty$,
$M(\Lambda)\le2\max_{z\in\mathcal N}\abs{\Lambda(z^4)}$. This is (ii).

\par\smallskip\noindent\textbf{Step 3 (a net of size $(1+2/\eps)^n$).}\enspace
Let $\eps\in(0,1]$. If $\mathcal P\subset\Sphere$ is $\eps$-separated ($\norm{p-q}>\eps$ for distinct $p,q\in\mathcal P$),
the open balls $B(p,\eps/2)$, $p\in\mathcal P$, are pairwise disjoint and contained in $B(0,1+\eps/2)$, so comparing Lebesgue
volumes gives $\abs{\mathcal P}(\eps/2)^n\le(1+\eps/2)^n$, i.e.\ $\abs{\mathcal P}\le(1+2/\eps)^n$. Hence $\eps$-separated
subsets have bounded cardinality, and one of maximal cardinality, $\mathcal N$, exists. By maximality every unit $u$ has some
$p\in\mathcal N$ with $\norm{u-p}\le\eps$ (otherwise $\mathcal N\cup\{u\}$ would be a larger separated set), so $\mathcal N$ is an
$\eps$-net with $\abs{\mathcal N}\le(1+2/\eps)^n$. (This is the standard volumetric argument;
see \citealp[Corollary~4.2.13]{vershynin2018hdp}.) For $\eps=3/256$: $\abs{\mathcal N}\le(1+512/3)^n=(515/3)^n$. The net $\mathcal N$ is fixed before
the data are seen (it depends on $n$ only).

\par\smallskip\noindent\textbf{Step 4 (finite moments; the tensor $\K$).}\enspace
For a unit $u$, $\E\inner{u}{x}^8\le\mu_8^*<\infty$ by definition. With $u=e_i$, $\E x_i^8\le\mu_8^*$, so
$\E x_i^4\le(\E x_i^8)^{1/2}<\infty$ (Cauchy--Schwarz). Since $\abs{x_ix_jx_kx_l}\le(x_i^4+x_j^4+x_k^4+x_l^4)/4$ (AM--GM), every
entry of $\K\defeq\E[x^{\ot4}]$ is finite, $\K$ is symmetric, i.e.\ $\K\in\mathrm{Sym}^4$, and by linearity of expectation
$\mfour(u)=\E\sum_{ijkl}u_iu_ju_ku_lx_ix_jx_kx_l=\inner{\K}{u^{\ot4}}$.

\par\smallskip\noindent\textbf{Step 5 (median of means on the net).}\enspace
Fix $\delta\in(0,1)$, set
\[
  k=\ceil*{8\bigl(n\log(515/3)+L\bigr)},
\]
assume $T\ge k$, and let $m=\floor{T/k}\ge1$. Split $\{1,\dots,T\}$ into blocks $I_1,\dots,I_k$ of size $m$ (discarding the rest).
For $u\in\mathcal N$ and $j=1,\dots,k$ let $Z_j(u)=\frac1m\sum_{t\in I_j}\inner{u}{x_t}^4$, and let $\widehat\mu(u)$ be the lower
median $Z_{(\ceil{k/2})}(u)$ (the $\ceil{k/2}$-th smallest of $Z_1(u),\dots,Z_k(u)$); it is a measurable function of the sample.

Fix $u\in\mathcal N$. $W_t=\inner{u}{x_t}^4$ has $\E W_t=\mfour(u)$ and $\Var W_t\le\E W_t^2=\E\inner{u}{x}^8\le\mu_8^*\eqqcolon\sigma^2$.
The $Z_j(u)$ are independent (disjoint blocks of i.i.d.\ observations) with mean $\mfour(u)$ and variance at most $\sigma^2/m$. Let
$r=2\sigma/\sqrt m$. If $\sigma>0$, Chebyshev's inequality gives $p_j\defeq\P(\abs{Z_j(u)-\mfour(u)}>r)\le(\sigma^2/m)/r^2=1/4$; if
$\sigma=0$, then $Z_j(u)=\mfour(u)$ almost surely and $p_j=0$. For the lower median $\widehat\mu(u)=Z_{(\ceil{k/2})}(u)$: at least
$k-\ceil{k/2}+1\ge k/2$ of the $Z_j(u)$ are $\ge\widehat\mu(u)$ and $\ceil{k/2}\ge k/2$ are $\le\widehat\mu(u)$. So
$\widehat\mu(u)>\mfour(u)+r$ forces at least $k/2$ of the $Z_j(u)$ above $\mfour(u)+r$, and $\widehat\mu(u)<\mfour(u)-r$ forces at least
$k/2$ of them below $\mfour(u)-r$; thus $\{\abs{\widehat\mu(u)-\mfour(u)}>r\}\subset\{N_u\ge k/2\}$, where
$N_u=\#\{j:\abs{Z_j(u)-\mfour(u)}>r\}$ is a sum of $k$ independent $\{0,1\}$-valued variables with $\E N_u\le k/4$. By Hoeffding's
inequality for sums of independent $[0,1]$-valued variables \citep{hoeffding1963},
\[
  \P\bigl(\abs{\widehat\mu(u)-\mfour(u)}>r\bigr)\le\P(N_u-\E N_u\ge k/4)\le\exp\bigl(-2(k/4)^2/k\bigr)=\exp(-k/8).
\]
By a union bound over $\mathcal N$ (Step~3), the good event
\[
  \mathcal G\defeq\Bigl\{\max_{u\in\mathcal N}\abs{\widehat\mu(u)-\mfour(u)}\le\eta\Bigr\},\qquad\eta\defeq2\sqrt{\mu_8^*/m},
\]
has $\P(\mathcal G^c)\le(515/3)^n\exp(-k/8)\le(515/3)^n\exp(-n\log(515/3)-L)=\delta$.

\par\smallskip\noindent\textbf{Step 6 (the estimator: existence and measurability).}\enspace
Let $z=(\widehat\mu(u))_{u\in\mathcal N}\in\R^{\mathcal N}$ and $F(A;z)=\max_{u\in\mathcal N}\abs{\inner{A}{u^{\ot4}}-z_u}$ for
$A\in\mathrm{Sym}^4$. Let $\Phi:\mathrm{Sym}^4\to\R^{\mathcal N}$, $\Phi(A)=(\inner{A}{u^{\ot4}})_{u\in\mathcal N}$ (a linear map).
\begin{itemize}
  \item[(6a)] $\Phi$ is injective: if $\Phi(A)=0$, then $\Lambda_A(u^4)=\inner{A}{u^{\ot4}}=0$ on $\mathcal N$, so $M(\Lambda_A)=0$ by
  Step~2 and $M_{\mathrm{off}}(\Lambda_A)=0$ by Step~1; hence $A_{ijkl}=\Lambda_A(e_i,e_j,e_k,e_l)=0$.
  \item[(6b)] $\mathcal R\defeq\Phi(\mathrm{Sym}^4)$ is a linear subspace of $\R^{\mathcal N}$, hence closed, and
  $\Psi\defeq(\Phi^*\Phi)^{-1}\Phi^*$ ($\Phi^*$ the adjoint for the Frobenius and Euclidean inner products; $\Phi^*\Phi$ is invertible
  by (6a)) is a linear left inverse of $\Phi$.
  \item[(6c)] $F^*(z)\defeq\inf_{A\in\mathrm{Sym}^4}F(A;z)=\inf_{y\in\mathcal R}\norm{z-y}_\infty$ (the sup-norm distance to $\mathcal R$), which is $1$-Lipschitz in
  $z$, hence continuous and Borel. Let $\mathcal D=\{A_1,A_2,\dots\}$ enumerate the (countable) set of symmetric tensors with
  rational entries; $\mathcal D$ is dense in $\mathrm{Sym}^4$ and $A\mapsto F(A;z)$ is continuous, so $\inf_jF(A_j;z)=F^*(z)$.
\end{itemize}
\emph{Definition.} If $z\in\mathcal R$, let $\widehat A\defeq\Psi(z)$ (then $F(\widehat A;z)=0=F^*(z)$). If $z\notin\mathcal R$, then $F^*(z)>0$
($\mathcal R$ is closed), so $J(z)\defeq\min\{j:F(A_j;z)\le2F^*(z)\}$ is finite (by density some $A_j$ has $F(A_j;z)<2F^*(z)$), and
$\widehat A\defeq A_{J(z)}$. In both cases
\begin{equation}\label{eq:L07-approx}
  F(\widehat A;z)\le2F^*(z).
\end{equation}
\emph{Measurability.} $\{z\in\mathcal R\}$ is Borel ($\mathcal R$ is closed); on its complement,
$\{J=j\}=\{F(A_j;z)\le2F^*(z)\}\cap\bigcap_{i<j}\{F(A_i;z)>2F^*(z)\}$ is Borel because $z\mapsto F(A_i;z)$ and $F^*$ are continuous;
so $z\mapsto\widehat A$ is Borel, and $\widehat A$ and $\mhat(u)=\inner{\widehat A}{u^{\ot4}}$ are measurable functions of the sample
(compositions with $z$). $\widehat A$ is symmetric by construction.
(A $2$-approximate minimizer replaces an exact minimizer to avoid a measurable-selection theorem; this costs a factor $3/2$ in $C$.
With an exact minimizer and a measurable selection, the factor $6$ below would become $4$.)

\par\smallskip\noindent\textbf{Step 7 (error on the good event).}\enspace
On $\mathcal G$, $F(\K;z)=\max_{\mathcal N}\abs{\mfour(u)-\widehat\mu(u)}\le\eta$ (Step~4: $\K\in\mathrm{Sym}^4$ and
$\inner{\K}{u^{\ot4}}=\mfour(u)$), so $F^*(z)\le\eta$ and by \eqref{eq:L07-approx} $F(\widehat A;z)\le2\eta$. Let
$\Lambda\defeq\Lambda_{\widehat A-\K}$, a symmetric $4$-linear form with $\Lambda(u^4)=\mhat(u)-\mfour(u)$. For $u\in\mathcal N$,
\[
  \abs{\Lambda(u^4)}\le\abs{\inner{\widehat A}{u^{\ot4}}-z_u}+\abs{z_u-\inner{\K}{u^{\ot4}}}\le2\eta+\eta=3\eta .
\]
By Step~2, $\sup_{\norm u=1}\abs{\mhat(u)-\mfour(u)}=M(\Lambda)\le6\eta$ on $\mathcal G$.

\par\smallskip\noindent\textbf{Step 8 (constants).}\enspace
Put $C'=43$ and $C=112$. Since $\log(515/3)=5.14555\ldots$ and $n\ge1$,
\[
  k\le8n\log(515/3)+8L+1\le41.17\,n+1+8L\le42.17\,n+8L\le43(n+L).
\]
So $T\ge C'(n+L)$ implies $T\ge k$, Steps~5--7 apply, and $T/k\ge1$ gives $m=\floor{T/k}\ge T/(2k)$ ($\floor y\ge y/2$ for $y\ge1$).
Hence on $\mathcal G$ (probability at least $1-\delta$)
\[
  \sup_{\norm u=1}\abs{\mhat(u)-\mfour(u)}\le6\eta=12\sqrt{\mu_8^*/m}\le12\sqrt{2k\mu_8^*/T}\le12\sqrt{86}\,\sqrt{\mu_8^*(n+L)/T},
\]
and $12\sqrt{86}=111.28\ldots\le112$. The event $\{\sup_{\norm u=1}\abs{\mhat(u)-\mfour(u)}\le C\sqrt{\mu_8^*(n+L)/T}\}$ is measurable
(the supremum of a function continuous in $u$ equals the supremum over a countable dense subset of the sphere) and contains
$\mathcal G$, so its probability is at least $1-\delta$. This proves the claim with $C=112$, $C'=43$; ingredients (i) and (ii) are
Steps~1 and~2. The estimator uses only the sample, $n$ and $\delta$ (not $\mu_8^*$, not $\K$).
\end{proof}

\par\smallskip\noindent\textbf{Checks.}\enspace
For $n=1$ the argument reduces to scalar median of means for $\E x^4$, with rate $\sqrt{\mu_8^*(1+L)/T}$; as $\delta\to0$ it needs
$T$ of order $\log(1/\delta)$. Under $x\mapsto cx$, $\mfour$ and $\sqrt{\mu_8^*}$ are both multiplied by $c^4$. The only
hypothesis, $\mu_8^*<\infty$, is used in Step~4 (finite $\K$) and Step~5 (variance bound); the i.i.d.\ assumption is used in
Step~5 (independence of the blocks, Hoeffding's inequality). If $x=0$ almost surely, the branch $\sigma=0$ of Step~5 applies and
the error is $0$. Arithmetic: $4\cdot\frac{32}3\cdot\frac3{256}=\frac12$ and $384=4!\cdot2^4$.

\subsection{A hidden kurtosis direction}\label{app:L08}

\begin{proposition}[A hidden kurtosis direction: low-degree bound and a degree-4 test]\label{prop:lowdegree}
Let $n\ge2$, $T\ge1$ and $0 < d\le2$. Let $\varphi$ be the $N(0,1)$ density, $\He_4(t) = t^4 - 6t^2 + 3$, and
$p_d(t) = \varphi(t)(1 + (d/24)\He_4(t))$, a probability density on $\R$. For a unit vector $u\in\R^n$ let $Q_u$ be the
law of $x = (I - uu\T)g + \xi u$, where $g\sim N(0,I_n)$ and $\xi\sim p_d$ are independent; $Q_0$ denotes $N(0,I_n)$ (a
name: $0$ is not a unit vector and $Q_0$ is not one of the laws $Q_u$). Let $\mathbb{Q} = Q_0^{\ot T}$ (the null: $T$
i.i.d.\ Gaussian observations) and $\mathbb{P} = \int Q_u^{\ot T}\,d\sigma(u)$ (the planted law: $u$ is drawn once
from the uniform distribution $\sigma$ on $\Sphere$, then $T$ i.i.d.\ observations from $Q_u$).
\begin{enumerate}
  \item[(o)] \emph{Each planted component $Q_u$ changes the estimand by $d$.} For every unit $u$ and every
  $w\in\R^n$: $\E_{Q_u}[x] = 0$, $\E_{Q_u}[xx\T] = I_n$ and $\E_{Q_u}\inner{w}{x}^4 = 3\norm{w}^4 + d\inner{w}{u}^4$;
  so $\sup_{\norm{w}=1}\abs{\E_{Q_u}\inner{w}{x}^4 - \E_{Q_0}\inner{w}{x}^4} = d$.
  \item[(a)] \emph{Low-degree lower bound.} Let $L = d\mathbb{P}/d\mathbb{Q}$ and, for an integer $D\ge0$, let
  $L^{\le D}$ be the orthogonal projection of $L$ in $L^2(\mathbb{Q})$ onto the space $V_D$ of polynomials of degree at
  most $D$ in the $nT$ coordinates of $(x_1,\dots,x_T)$. Then
  \[
    \norm{L^{\le D}}_{L^2(\mathbb{Q})}^2 = \sum_{k=0}^{\floor{D/4}}\binom Tk\Bigl(\frac{d^2}{24}\Bigr)^k
    \frac{(4k-1)!!}{\prod_{i=0}^{2k-1}(n+2i)}
  \]
  (the $k = 0$ term is $1$; $(-1)!! = 1$). Consequently, let $D\ge1$ be an integer with $T\le3n^2/(eDd^2)$. Then
  $\norm{L^{\le D}}^2 - 1\le eDTd^2/(3n^2)\le1$, and for every polynomial $f$ of degree at most $D$ in
  $(x_1,\dots,x_T)$, $\abs{\E_{\mathbb{P}}f - \E_{\mathbb{Q}}f}\le\sqrt{\frac{eDTd^2}{3n^2}}\cdot\sqrt{\Var_{\mathbb{Q}}(f)}$.
  \item[(b)] \emph{A degree-4 test that succeeds at $T$ of order $n^2/d^2$.} Let
  $\psi(\varrho) = \varrho^2 - 2(n+2)\varrho + n(n+2)$ and $S = \frac1T\sum_{t=1}^T\psi(\norm{x_t}^2)$, a polynomial of
  degree $4$ computable in $O(nT)$ operations. Then $\E_{\mathbb{Q}}S = 0$ and $\Var_{\mathbb{Q}}S = 8n(n+2)/T$; and
  for every unit $u$, under $Q_u^{\ot T}$, $\E S = d$ and $\Var S = (8n(n+2) + 8d(n+8) - d^2)/T$, which is at most
  $16n(n+2)/T$ when $n\ge4$. Hence the test ``reject the null iff $S > d/2$'' has type-I error at most
  $32n(n+2)/(Td^2)$ under $\mathbb{Q}$ and --- if $n\ge4$ --- type-II error at most $64n(n+2)/(Td^2)$ under every
  $Q_u^{\ot T}$ (hence also under $\mathbb{P}$).
\end{enumerate}
\end{proposition}

By (a), whenever $T = o(n^2/(Dd^2))$, every polynomial of degree at most $D$ shifts by $o(1)$ null standard deviations
between $\mathbb{Q}$ and $\mathbb{P}$. Under the low-degree heuristic \citep[Proposition~1.15 and Conjecture~1.16]{kunisky2022notes},
this provides evidence of computational hardness for detection below $T\asymp n^2/d^2$ (while not directly ruling out
non-polynomial tests or proving an estimation lower bound). The statistic $S$ of~(b) depends only on the norms
$\norm{x_t}$, detecting non-Gaussianity rather than recovering the planted direction $u$. This mirrors
\citet{szekely2024higher} and \citet[Lemma~1 and Theorem~7]{tang2026cumulant}, with part~(o) linking detection to
$\mfour$.

Throughout, $\epsilon\defeq d/24$; subsets of the sample indices $[T]$ are denoted by $I,I'$ (the letter $S$ is reserved for the
statistic of part~(b)). We use the Gaussian moments $\E Z^2=1$, $\E Z^4=3$, $\E Z^6=15$, $\E Z^8=105$, $\E Z^{10}=945$,
$\E Z^{12}=10395$ for $Z\sim N(0,1)$ ($\E Z^{2m}=(2m-1)!!$).

\begin{proof}
\par\smallskip\noindent\textbf{Step 0 (the density $p_d$).}\enspace
$\He_4(t)=(t^2-3)^2-6\ge-6$, so $p_d\ge\varphi(1-d/4)\ge\varphi/2>0$. From the moments above, $\E\He_4(Z)=3-6+3=0$,
$\E Z^2\He_4(Z)=15-18+3=0$, $\E Z^4\He_4(Z)=105-90+9=24$, $\E Z^6\He_4(Z)=945-630+45=360$,
$\E Z^8\He_4(Z)=10395-5670+315=5040$, and $\He_4$ is even. Hence $p_d$ integrates to $1$, is symmetric, and $\xi\sim p_d$ has
$\E\xi=0$, $\E\xi^2=1$, $\E\xi^4=3+d$, $\E\xi^6=15+15d$, $\E\xi^8=105+210d$.

\par\smallskip\noindent\textbf{Step 1 (part (o)).}\enspace
Under $Q_u$, $x=g_\perp+\xi u$ with $g_\perp=(I-uu\T)g\sim N(0,I-uu\T)$ independent of $\xi$. Then $\E x=0$ and
$\E[xx\T]=(I-uu\T)+\E[\xi^2]uu\T=I$. For $w\in\R^n$ put $a=\inner wu$ and $b^2=\norm w^2-a^2=w\T(I-uu\T)w$. Then
$\inner wx=a\xi+G$ with $G=\inner w{g_\perp}\sim N(0,b^2)$ independent of $\xi$, and
\begin{align*}
  \E(a\xi+G)^4&=a^4\E\xi^4+6a^2\E[\xi^2]\E[G^2]+\E G^4\quad\text{(odd cross moments vanish by symmetry of $G$)}\\
  &=a^4(3+d)+6a^2b^2+3b^4=3(a^2+b^2)^2+da^4=3\norm w^4+d\inner wu^4 .
\end{align*}
Under $Q_0$ it is $3\norm w^4$. For $\norm w=1$ the difference is $d\inner wu^4\in[0,d]$, equal to $d$ at $w=u$.

\par\smallskip\noindent\textbf{Step 2 (the likelihood ratio).}\enspace
$\mathbb P$ is well defined: $Q_u$ has Lebesgue density $\varphi_n(x)\,(1+\epsilon\,\He_4(\inner{u}{x}))$ ($\varphi_n$ the
$N(0,I_n)$ density), jointly continuous in $(u,x)$, so $u\mapsto Q_u^{\ot T}(A)$ is measurable for every Borel set $A$.
In orthonormal coordinates whose first axis is $u$, $Q_0$ is the product of $N(0,1)$ (coordinate $\inner ux$) and
$N(0,I_{n-1})$, and $Q_u$ is the product of $p_d$ (same coordinate) and $N(0,I_{n-1})$. Hence
$\frac{dQ_u}{dQ_0}(x)=p_d(\inner ux)/\varphi(\inner ux)=1+\epsilon\He_4(\inner ux)$, and by Fubini's theorem (the integrand is
nonnegative)
\[
  L(x_1,\dots,x_T)=\int\prod_{t=1}^T\bigl(1+\epsilon\He_4(\inner u{x_t})\bigr)\,d\sigma(u)=\sum_{I\subseteq[T]}\epsilon^{\abs I}h_I,
  \qquad h_I\defeq\int F_{I,u}\,d\sigma(u),
\]
where $F_{I,u}(x_1,\dots,x_T)\defeq\prod_{t\in I}\He_4(\inner u{x_t})$ ($h_\emptyset=1$). Each $F_{I,u}$ is a polynomial of degree
$4\abs I$ in $(x_1,\dots,x_T)$ whose coefficients are polynomials in $u$, so $h_I$ is a polynomial of degree at most $4\abs I$; in
particular $L$ is a polynomial and belongs to $L^2(\mathbb Q)$.

\par\smallskip\noindent\textbf{Step 3 (two Hermite facts).}\enspace
(H1) \emph{For unit vectors $u,u'$ and $x\sim N(0,I_n)$,}
\[
  \E\bigl[\He_4(\inner ux)\He_4(\inner{u'}x)\bigr]=24\inner u{u'}^4 .
\]
Proof: $(Z,Z')=(\inner ux,\inner{u'}x)$ is centred Gaussian with unit variances and covariance $\rho=\inner u{u'}$. For real
$s,t$, $\E\exp(sZ-s^2/2+tZ'-t^2/2)=\exp(st\rho)$ (the variable $sZ+tZ'$ is $N(0,s^2+t^2+2st\rho)$). Using the generating function
$\exp(sz-s^2/2)=\sum_{j\ge0}s^j\He_j(z)/j!$ and comparing the coefficients of $s^4t^4$ on both sides gives
$\E[\He_4(Z)\He_4(Z')]/(4!)^2=\rho^4/4!$, i.e.\ the claim. The exchange of expectation and the double series is legitimate because
$\sum_j\abs s^j\abs{\He_j(z)}/j!\le\exp(\abs s\abs z+s^2/2)$: $\abs{\He_j(z)}$ is at most the polynomial obtained from $\He_j$ by taking
absolute values of its coefficients, evaluated at $\abs z$, and that polynomial has generating function $\exp(s\abs z+s^2/2)$.
Independently of any series, (H1) can be checked by direct expansion: with $Z'=\rho Z+\sqrt{1-\rho^2}\,W$, $W$ an independent
standard normal, $\He_4(Z)\He_4(Z')$ is a polynomial whose Gaussian expectation is exactly $24\rho^4$ (a computer-algebra
computation).

(H2) \emph{For a unit vector $u$, $\He_4(\inner ux)$ is orthogonal in $L^2(N(0,I_n))$ to every polynomial in $x$ of degree at most
$3$.} Proof: by rotation invariance take $u=e_1$. For a monomial $x^\alpha$ with $\abs\alpha\le3$,
$\E[\He_4(x_1)x^\alpha]=\E[\He_4(x_1)x_1^{\alpha_1}]\prod_{i\ge2}\E[x_i^{\alpha_i}]$, and $\E[\He_4(Z)Z^m]=0$ for $m=0,1,2,3$ ($m=0,2$
by Step~0; $m=1,3$ because $\He_4$ is even).

\par\smallskip\noindent\textbf{Step 4 (the projection).}\enspace
Let $I$ have $k$ elements and let $\mathsf M=\prod_{t=1}^Tx_t^{\alpha_t}$ be a monomial of total degree $\sum_t\abs{\alpha_t}\le D$.
Under $\mathbb Q$ the blocks $x_1,\dots,x_T$ are independent, so
\[
  \E_{\mathbb Q}[F_{I,u}\mathsf M]=\prod_{t\in I}\E\bigl[\He_4(\inner u{x_t})x_t^{\alpha_t}\bigr]\cdot\prod_{t\notin I}\E\bigl[x_t^{\alpha_t}\bigr].
\]
If $4k>D$, then $\sum_{t\in I}\abs{\alpha_t}\le D<4k$, so some $t\in I$ has $\abs{\alpha_t}\le3$ and the corresponding factor vanishes by
(H2). Thus $F_{I,u}$ is orthogonal to $V_D$ for every $u$, and so is $h_I$ (Fubini; all functions involved are polynomials in $x$
with coefficients bounded in $u$). If $4k\le D$, then $h_I\in V_D$ by Step~2. Therefore
\[
  L^{\le D}=\sum_{I:\,4\abs I\le D}\epsilon^{\abs I}h_I .
\]

\par\smallskip\noindent\textbf{Step 5 (the norm).}\enspace
For $I\neq I'$, pick $t$ in the symmetric difference, say $t\in I\setminus I'$. Then $\E_{\mathbb Q}[F_{I,u}F_{I',u'}]$ contains the
factor $\E[\He_4(\inner u{x_t})]=0$, so $\E_{\mathbb Q}[h_Ih_{I'}]=0$. For $I=I'$ with $\abs I=k$, by independence of the blocks and
(H1), $\E_{\mathbb Q}[F_{I,u}F_{I,u'}]=(24\inner u{u'}^4)^k$, hence
\[
  \E_{\mathbb Q}[h_I^2]=24^k\iint\inner u{u'}^{4k}\,d\sigma(u)\,d\sigma(u')=24^km_{4k},
\]
where, by rotation invariance of $\sigma$, $m_{2j}\defeq\int u_1^{2j}\,d\sigma(u)$. For $g\sim N(0,I_n)$, $g=\norm g\cdot(g/\norm g)$ with
$\norm g$ independent of $g/\norm g\sim\sigma$, so $(2j-1)!!=\E g_1^{2j}=\E\norm g^{2j}\cdot m_{2j}$, and
$\E\norm g^{2j}=\prod_{i=0}^{j-1}(n+2i)$ (moments of the chi-square law with $n$ degrees of freedom); thus
$m_{4k}=(4k-1)!!/\prod_{i=0}^{2k-1}(n+2i)$. There are $\binom Tk$ sets of size $k$, and $24^k\epsilon^{2k}=(d^2/24)^k$, which gives
the displayed formula for $\norm{L^{\le D}}_{L^2(\mathbb Q)}^2$.

\par\smallskip\noindent\textbf{Step 6 (the bound).}\enspace
For $k\ge1$: $\binom Tk\le T^k/k!\le(eT/k)^k$ (since $k!\ge(k/e)^k$); $(4k-1)!!$ is a product of $2k$ odd numbers each at most $4k$, so
it is at most $(4k)^{2k}$; and $\prod_{i=0}^{2k-1}(n+2i)\ge n^{2k}$. Hence the $k$-th term is at most
\[
  \Bigl(\frac{eT}k\Bigr)^k\Bigl(\frac{d^2}{24}\Bigr)^k\frac{(16k^2)^k}{n^{2k}}=\Bigl(\frac{2ekTd^2}{3n^2}\Bigr)^k .
\]
For $k\le\floor{D/4}\le D/4$ this is at most $\tau^k$ with $\tau\defeq eDTd^2/(6n^2)$, and $\tau\le1/2$ under the hypothesis
$T\le3n^2/(eDd^2)$. So
\[
  \norm{L^{\le D}}^2-1\le\sum_{k\ge1}\tau^k=\frac\tau{1-\tau}\le2\tau=\frac{eDTd^2}{3n^2}\le1 .
\]

\par\smallskip\noindent\textbf{Step 7 (the advantage of a polynomial).}\enspace
Let $f\in V_D$; $f$ is integrable under $\mathbb P$ and $\E_{\mathbb P}f=\E_{\mathbb Q}[Lf]$ ($L$ and $f$ are polynomials, hence in
$L^2(\mathbb Q)$). Since $\E_{\mathbb Q}L=1$, $\E_{\mathbb P}f-\E_{\mathbb Q}f=\E_{\mathbb Q}[(L-1)(f-\E_{\mathbb Q}f)]$. As
$f-\E_{\mathbb Q}f\in V_D$ and $L-L^{\le D}$ is orthogonal to $V_D$, this equals $\E_{\mathbb Q}[(L^{\le D}-1)(f-\E_{\mathbb Q}f)]$, which by
the Cauchy--Schwarz inequality is at most $\norm{L^{\le D}-1}\sqrt{\Var_{\mathbb Q}f}$ in absolute value. Finally $1=h_\emptyset$ is
the $k=0$ summand of $L^{\le D}$ and is orthogonal to the other summands (Step~5), so $\norm{L^{\le D}-1}^2=\norm{L^{\le D}}^2-1$,
and Step~6 gives (a).

\par\smallskip\noindent\textbf{Step 8 (part (b)).}\enspace
Write $\varrho=\norm x^2$ and $z=\varrho-n$; then, expanding, $\psi(\varrho)=z^2-4z-2n$. Under $Q_u$, $\varrho=R+s$ with
$R=\norm{g_\perp}^2$ chi-square with $n-1$ degrees of freedom, independent of $s=\xi^2$; under $Q_0$ the same holds with $\xi$
replaced by a standard normal, i.e.\ with $d=0$ in the moment formulas of Step~0 (they hold at $d=0$ because
$\varphi(1+0\cdot\He_4)=\varphi$). Let $a=R-(n-1)$ and $b=s-1$, independent and centred, with $\E a^2=2(n-1)$ and
$\E b^2=\E\xi^4-1=2+d$; $z=a+b$. Then $\E\psi=\E a^2+\E b^2-2n=2(n-1)+2+d-2n=d$. The variance of $\psi(R+s)$ is a polynomial in the
moments of $R$ up to order $4$ ($\E R^m=\prod_{i=0}^{m-1}(n-1+2i)$) and of $s$ up to order $4$ ($\E s=1$, $\E s^2=3+d$,
$\E s^3=15+15d$, $\E s^4=105+210d$, from Step~0); expanding it with a computer algebra system gives
\[
  \Var\psi(R+s)=8n^2+16n+8dn+64d-d^2=8n(n+2)+8d(n+8)-d^2
\]
(at $d=0$ this is $8n(n+2)$). The expansion was cross-checked independently, through the central moments of $a$ and $b$, by
symbolic integration at $n=4,5,6,9$, and by Monte Carlo simulation. For $0<d\le2$ and $n\ge4$:
$8d(n+8)-d^2\le16(n+8)\le8n(n+2)$ (the last inequality is $n^2\ge16$), so the variance is at most $16n(n+2)$. $S$ is an average of $T$
i.i.d.\ copies of $\psi(\norm x^2)$ under $\mathbb Q$ and under each $Q_u^{\ot T}$, so its mean is $0$ (resp.\ $d$) and its variance
is the single-sample variance divided by $T$. By Chebyshev's inequality,
\[
  \mathbb Q(S>d/2)\le\frac{\Var_{\mathbb Q}(S)}{(d/2)^2}=\frac{32n(n+2)}{Td^2},\qquad
  Q_u^{\ot T}(S\le d/2)\le Q_u^{\ot T}(\abs{S-d}\ge d/2)\le\frac{64n(n+2)}{Td^2};
\]
averaging the latter over $u$ gives the same bound under $\mathbb P$. Computing $S$ needs the $T$ squared norms: $O(nT)$ operations.
\end{proof}

\section{Experiments on daily industry returns}
\label{app:realdata}

This appendix reports two empirical experiments on daily U.S.\ industry returns. The first evaluates rolling
out-of-sample fourth-moment forecasting, where volatility non-stationarity and noisy realized targets play a central
role. The second resamples independently with replacement from the empirical return distribution (both raw and
volatility-normalized), isolating pure finite-sample estimation error against an exact population ground truth. In both
studies the primary protocols were fixed prior to running the experiments, with targeted follow-up diagnostics noted
where used.

\subsection{Out-of-sample forecasting}
\label{sec:realdata}

\paragraph{Data and protocol.}
We use daily returns of the $49$ value-weighted industry portfolios from \citet{french2026datalibrary} ($n = 49$) from
1970-01-02 through 2026-09-30, comprising $14{,}307$ trading days after removing one day with a missing value. Evaluation
uses $123$ consecutive non-overlapping out-of-sample windows of $100$ trading days (1977-12-02 to 2026-09-21), each
preceded by an in-sample estimation window of length $T_{\mathrm{in}}\in\set{100,500,2000}$ days. Within every window,
returns are centred and standardized using in-sample means and standard deviations only (overlapping in-sample windows
for $T_{\mathrm{in}} > 100$ mean that win fractions across the $123$ blocks are descriptive summaries).

\paragraph{Estimators and evaluation metrics.}
We compare nine procedures: the raw sample form; the Gaussian plug-in $3(w\T Sw)^2$ (where $S$ is the in-sample
second-moment matrix, ignoring excess kurtosis); a one-parameter elliptical benchmark $\hat\kappa(w\T Sw)^2$ (where
$\hat\kappa$ is the cross-sectional average kurtosis of the $49$ assets); and six even-core estimators from
\cref{sec:exp-learned}---PCA split with plain-mean and median-of-means cores (the latter defined for
$T_{\mathrm{in}}\ge500$, since $T_{\mathrm{in}}/2 < k = 81$ at $T_{\mathrm{in}} = 100$), tensor split, cross-validated
with PCA or tensor bases, and uncalibrated PCA.

We report two evaluation criteria, under both of which the zero forecast scores $1$:
\begin{enumerate}[label=(\roman*)]
  \item \emph{Portfolio relative forecast error:} $\abs{\mhat(w) - m_{\mathrm{out}}(w)}/m_{\mathrm{out}}(w)$ against the
  realized $100$-day out-of-sample fourth moment $m_{\mathrm{out}}(w)$, summarized per window by the median over $200$
  fixed long-only portfolios of the standardized returns and by the maximum across the $49$ single industries.
  \item \emph{Relative Frobenius tensor error:} the squared Frobenius distance to the realized out-of-sample
  fourth-moment tensor divided by its squared norm, matching \citet{ruelloux2026nonlinear}.
\end{enumerate}
Because the target is a noisy $100$-day realized fourth moment rather than a population parameter, this benchmark
measures forecasting accuracy under regime shifts rather than i.i.d.\ estimation error.

\begin{figure}[t]
  \centering
  \includegraphics[width=\linewidth]{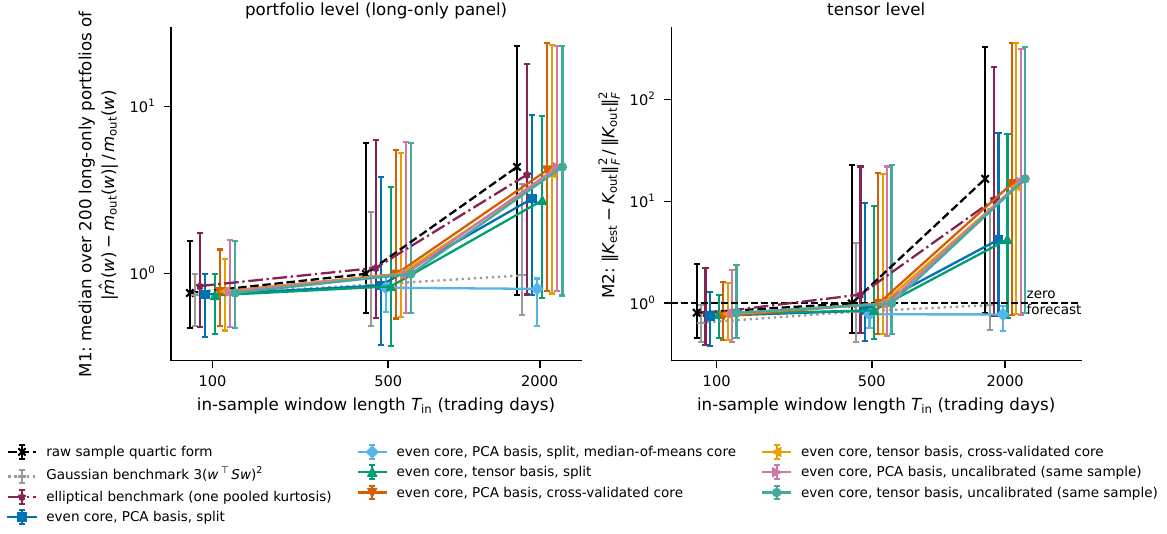}
  \caption{Out-of-sample forecasting benchmark on $49$ daily industry portfolios versus in-sample window length
  $T_{\mathrm{in}}$; medians and interquartile bars across $123$ out-of-sample windows of $100$ days (log scales).
  Left: per-window median over $200$ fixed long-only portfolios of relative error against the realized out-of-sample
  fourth moment. Right: relative squared Frobenius tensor error of \citet{ruelloux2026nonlinear}; dashed line: the zero
  forecast.}
  \label{fig:real_data}
\end{figure}

\paragraph{Empirical findings.}
\Cref{fig:real_data} reveals a clear empirical pattern dominated by volatility non-stationarity:
\begin{enumerate}[label=(\roman*)]
  \item \emph{Regime shifts cause forecast errors to rise with window length.} For all plain-mean estimators, errors
  climb sharply as $T_{\mathrm{in}}$ increases from $100$ to $2000$ days (long-only medians: $0.76, 0.99, 4.3$ for the
  raw form and $0.78, 0.99, 4.2$ for cross-validated PCA). Following an in-sample window that includes a market crisis,
  realized out-of-sample variance drops sharply below the in-sample level, causing unshrunk fourth-moment forecasts to
  overpredict severely. A follow-up diagnostic confirms this mechanism: for $T_{\mathrm{in}}\ge 500$, the
  out-of-sample-to-in-sample variance ratio exhibits a Spearman rank correlation of $-0.64$ to $-0.72$ with the
  long-only forecast error of both the raw and cross-validated estimators.

  \item \emph{Parsimonious baselines are hard to beat.} The Gaussian plug-in $3(w\T Sw)^2$ and the one-parameter
  elliptical benchmark perform at least as well as the cross-validated even-core estimator across long-only portfolios
  and in the tensor metric: cross-validated PCA beats the Gaussian plug-in in only $27\%$--$46\%$ of windows on those
  two metrics ($7\%$--$33\%$ on the worst industry, declining with $T_{\mathrm{in}}$) and beats the elliptical benchmark
  in $38\%$--$50\%$ of windows. In the tensor metric, every estimator beats the zero forecast at $T_{\mathrm{in}} = 100$
  ($64\%$--$78\%$ of windows), raw and even-core estimators sit near $1$ at $T_{\mathrm{in}} = 500$, and at
  $T_{\mathrm{in}} = 2000$ only median-of-means ($0.78$) and the Gaussian plug-in ($0.96$) stay below $1$, whereas the
  remaining estimators reach medians of $4.2$--$16.7$.

  \item \emph{Where even-core regularization helps---and where it ties.} Against the raw sample form, even-core
  estimators are roughly even on the long-only panel ($46\%$--$59\%$ win rates), and cross-validated and uncalibrated
  PCA perform identically ($46\%$--$52\%$; $41\%$--$59\%$ against single-split PCA). However, on the \emph{worst single
  industry}---precisely where our theory predicts the raw form is most vulnerable---the even-core estimators outperform
  the raw form consistently (cross-validated win rates $80\%, 85\%, 88\%$; median maximal errors $3.3, 6.8, 24.4$ versus
  $6.5, 12.1, 37.9$), though the Gaussian plug-in remains lower still. In the tensor metric, uncalibrated PCA also beats
  the raw form in $77\%$--$89\%$ of windows.

  \item \emph{Downward bias of short-block median-of-means.} Although the median-of-means core beats the plain-mean core
  in $86\%$--$94\%$ of windows on the worst industry, this gain is an artefact of its strong downward bias: its long-only
  and tensor-metric errors cluster just below $1$ (the score of shrinking toward zero), because relative error penalizes
  underprediction by at most $1$ while overprediction is unbounded. Consistent with this, its error correlates
  \emph{positively} with the out-of-sample variance ratio, opposite to every other estimator.
\end{enumerate}

\subsection{Stationary resampling}
\label{sec:resampled}

\paragraph{Design.}
To remove non-stationarity and evaluate pure estimation accuracy against a known population quartic form $\mfour^*(w)$,
we treat the empirical distribution of the $49$ daily industry returns as an exact population and draw i.i.d.\ samples
with replacement. We examine two populations: $P_A$, consisting of all $14{,}307$ daily return vectors centred and
scaled coordinatewise to unit variance; and $P_B$, obtained by first dividing each day's return vector by a lagged
exponentially weighted volatility of the equal-weight portfolio (decay $0.94$, discarding the first $250$ days to
initialize the recursion, leaving $14{,}057$ days) and then centring and standardizing coordinatewise.

We draw independent samples of sizes $T\in\set{250,1000,4000,16000}$ ($200$ replicates per size; $100$ at
$T = 16000$). The estimators are those of \cref{sec:realdata}, supplemented by an oracle even-core estimator using the
exact population PCA basis (with both plain-mean and median-of-means cores). Outcomes are the relative squared Frobenius
tensor error and the relative error $\abs{\mhat(w) - \mfour^*(w)}/\mfour^*(w)$ evaluated by its maximum over the $49$
single industries and its median over $200$ fixed long-only portfolios. In paired comparisons across replicates, we
classify a win rate of at least $0.60$ as a win, at most $0.40$ as a loss, and intermediate rates as a tie.

\paragraph{Exact population bias floors.}
Because neither $P_A$ nor $P_B$ is strictly sign-symmetric in its PCA or tensor basis, every structured estimator
converges to a positive bias floor, computable directly from the population moments without sampling. In the tensor
metric, the population floors ($P_A$ / $P_B$) are $0.026$ / $0.022$ for the PCA even core, $2.5\cdot10^{-4}$ /
$1.1\cdot10^{-3}$ for the tensor even core, $0.070$ / $0.077$ for the elliptical benchmark (using the population mean
asset kurtosis; the optimal scalar multiple of the Gaussian tensor achieves $0.028$ / $0.024$, matching the PCA even
core with a single parameter), and $0.70$ / $0.31$ for the Gaussian plug-in. On the long-only median, the floors are
$0.031$ / $0.030$ (PCA even core), $0.20$ / $0.24$ (elliptical), and $0.83$ / $0.54$ (Gaussian). On the worst single
industry, however, the even-core floors are substantial: $0.53$ / $0.76$ in the PCA basis and $0.68$ / $0.72$ in the
tensor basis. Both populations remain heavily concentrated in extreme days: the mean coordinate kurtosis is $14.1$ in
$P_A$ and $8.1$ in $P_B$, with the ten largest days contributing $56\%$ ($P_A$) and $41\%$ ($P_B$) of the equal-weight
portfolio's fourth moment (and the single largest day, 19~October 1987, contributing $27\%$ and $17\%$).

\begin{figure}[tbp]
  \centering
  \includegraphics[width=\linewidth]{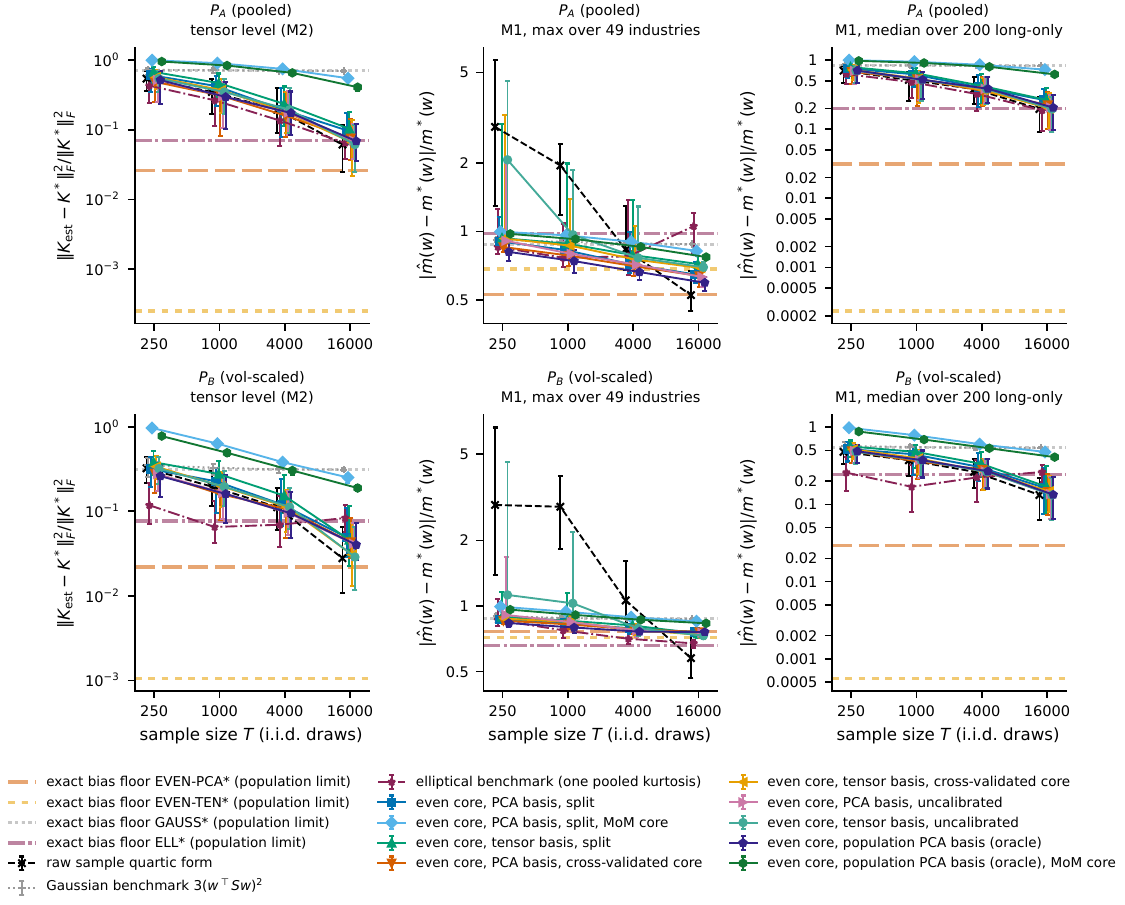}
  \caption{Stationary resampling from the empirical law of $49$ daily industry portfolios versus sample size $T$. Rows:
  $P_A$ (pooled) and $P_B$ (volatility-normalized). Columns: relative squared Frobenius tensor error; worst single
  industry and median over $200$ long-only portfolios of the relative error against the exact population fourth moment.
  Medians and interquartile bars across replicates (log scales); horizontal lines indicate the exact population bias
  floors.}
  \label{fig:resampled}
\end{figure}

\paragraph{Empirical findings.}
\Cref{fig:resampled} reveals a nuanced balance between variance reduction and structural bias across sample sizes:
\begin{enumerate}[label=(\roman*)]
  \item \emph{Even core versus the one-parameter elliptical benchmark.} At moderate sample sizes ($T\le 1000$), the
  one-parameter elliptical benchmark outperforms cross-validated PCA across every primary outcome in both populations
  (cross-validated win rates $16\%$--$33.5\%$, with tied medians on the worst industry at $T = 250$). The two methods
  largely tie at $T = 4000$ (one elliptical win on the worst industry in $P_B$, $18.5\%$), and cross-validated PCA
  overtakes the elliptical benchmark at $T = 16000$ in $4$ of $6$ cells (one tie; one loss on the worst industry in
  $P_B$, $10\%$). Across all $24$ cells, cross-validated PCA records $4$ wins, $6$ ties, and $14$ losses against the
  elliptical benchmark; by median error, the elliptical benchmark ranks first among all ten non-oracle estimators in
  $16$ of $24$ cells (compared with $4$ each for even-core and raw estimators, three of those eight by margins under
  $0.3\%$).

  \item \emph{Even core versus the raw sample form.} Cross-validated PCA outperforms the raw sample form on the worst
  single industry for $T\le 4000$ (win rates $67.5\%$--$92\%$) and in the tensor metric at $T = 1000$ ($62.5\%$ /
  $65\%$) and $P_B$ at $T = 250$ ($62\%$), while tying on the long-only panel for $T\le 4000$ ($40.5\%$--$52\%$). At
  $T = 16000$, the raw sample form wins every cell ($23\%$--$40\%$ cross-validated win rates, with tensor-metric medians
  reaching $0.061$ / $0.028$ for raw versus $0.075$ / $0.043$ for cross-validated, down from $0.54$ / $0.32$ and
  $0.49$ / $0.28$ at $T = 250$). Notably, the oracle-basis estimator also trails the raw form at $T = 16000$, even while
  the bias floors remain below the raw medians, indicating that finite-sample variance--bias interactions beyond basis
  error drive the crossover. Note also that on the worst industry at $T\le 1000$, the raw form's relative error exceeds
  $1$ in $80.5\%$--$88\%$ of replicates (medians $1.9$--$2.9$, against $0.78$--$0.86$ for cross-validated and
  $0.88$--$0.92$ for Gaussian), so the asymmetric cap of $1$ on underprediction amplifies the apparent win rate
  ($90\%$--$92\%$). Across all $24$ cells against the raw form, the tally is $9$ wins, $9$ ties, and $6$ losses.

  \item \emph{Against the Gaussian plug-in.} Because both $P_A$ and $P_B$ have substantial excess kurtosis,
  cross-validated PCA beats the Gaussian plug-in in all $24$ cells ($76\%$--$100\%$ win rates), bringing the combined
  primary tally across all $72$ comparisons to $37$ wins, $15$ ties, and $20$ losses ($13$ wins, $15$ ties, $20$ losses
  excluding the Gaussian baseline).

  \item \emph{Basis error, median-of-means, and extreme-day sensitivity.} Comparing cross-validated PCA with the
  oracle-basis estimator shows that the cost of learning the basis is modest in the tensor metric and on long-only
  portfolios (oracle wins $49\%$--$70\%$ of replicates) and clearest on the worst single industry ($66\%$--$83\%$).
  Consistent with \cref{sec:experiments}, the median-of-means core loses to the plain-mean core across all cells
  ($0\%$--$28\%$ win rates), with severe downward bias at $T = 250$ in $P_A$ (median relative errors $0.975$--$0.997$).
  In the tensor metric, the PCA basis outperforms the tensor basis for $T\le 4000$ before the tensor basis's lower bias
  floor takes over at $T = 16000$. Finally, while the summaries above use medians, \emph{mean} tensor errors at
  $T = 250$ in $P_A$ illustrate extreme-day sensitivity starkly: Gaussian $0.68$, elliptical $2.97$, cross-validated
  $5.59$, and raw $9.66$, driven by the $6$ of $200$ draws containing 19~October 1987 (each yielding raw tensor error
  above $260$, versus a mean of $1.5$ on the remaining $194$ draws).
\end{enumerate}

Taken together, the resampling experiment isolates the finite-sample trade-off cleanly: even after volatility scaling
and i.i.d.\ sampling remove regime shifts (with the caveat that $P_A$ and $P_B$ are discrete empirical laws truncated at
the historical extreme, and that $T = 16000$ oversamples the $14{,}307$-day pool by about $40\%$), heavy extreme-day
concentration makes parsimonious elliptical shrinkage highly competitive with even-core regularization up to
$T\approx 1000$--$4000$.

\end{document}